\documentclass[aop,preprint]{imsart}
\RequirePackage{amsthm,amsmath,amsfonts,amssymb}
\RequirePackage[numbers,sort&compress]{natbib}
\RequirePackage{mathtools,enumitem,aliascnt}
\RequirePackage[hidelinks]{hyperref}
\RequirePackage[nameinlink,noabbrev,capitalise]{cleveref}

\startlocaldefs
\numberwithin{equation}{section}
\allowdisplaybreaks[2]
\theoremstyle{plain}
\newtheorem{theorem}{Theorem}[section]
\newaliascnt{proposition}{theorem}
\newtheorem{proposition}[proposition]{Proposition}
\aliascntresetthe{proposition}
\newaliascnt{lemma}{theorem}
\newtheorem{lemma}[lemma]{Lemma}
\aliascntresetthe{lemma}
\newaliascnt{corollary}{theorem}
\newtheorem{corollary}[corollary]{Corollary}
\aliascntresetthe{corollary}
\theoremstyle{definition}
\newtheorem{assumption}{Assumption}
\newaliascnt{definition}{theorem}
\newtheorem{definition}[definition]{Definition}
\aliascntresetthe{definition}
\newaliascnt{example}{theorem}
\newtheorem{example}[example]{Example}
\aliascntresetthe{example}
\newaliascnt{remark}{theorem}
\newtheorem{remark}[remark]{Remark}
\aliascntresetthe{remark}
\crefname{assumption}{Assumption}{Assumptions}
\crefname{definition}{Definition}{Definitions}
\newcommand{\E}{\mathbb E}
\newcommand{\Pp}{\mathbb P}
\newcommand{\R}{\mathbb R}
\newcommand{\Cov}{\operatorname{Cov}}
\newcommand{\Var}{\operatorname{Var}}
\newcommand{\tr}{\operatorname{tr}}

\newcommand{\ind}{\mathbf1}
\newcommand{\as}{\mathrm{a.s.}}
\newcommand{\TV}{d_{\rm TV}}

\endlocaldefs
\begin{document}
\begin{frontmatter}
\title{Sharp dependence conditions for Koml\'os--Major--Tusn\'ady approximation of stationary processes}
\runtitle{Sharp dependence for KMT approximation}

\begin{aug}
\author[A]{\fnms{Xiaoli}~\snm{Li}\ead[label=e1]{xiaolil@uchicago.edu}}
\author[A]{\fnms{Wei Biao}~\snm{Wu}\ead[label=e2]{wbwu@uchicago.edu}}
\address[A]{Department of Statistics, University of Chicago\printead[presep={,\ }]{e1,e2}}
\end{aug}

\dedicated{Dedicated to Magda Peligrad}

\begin{abstract}
Let $(X_i)$ be a stationary sequence of centered random vectors in $\R^d$ that are functions of
two-sided iid innovations and have finite moments of order $p>2$. We show that if the physical
dependence measure satisfies $\sum_j|j|^{1/2-1/p}\delta_{j,p}<\infty$, in particular if its tails
are $O(k^{-\chi})$ with $\chi>1/2-1/p$, then the partial sums can be approximated by a single
Brownian motion with the long-run covariance matrix, which may be singular, with error
$o(n^{1/p})$ almost surely. This error is optimal under a $p$th moment. The exponent $1/2-1/p$
cannot be lowered, since for every smaller exponent a bounded process whose partial sums have
exactly the covariances of Brownian motion violates the rate under every coupling. The proof
uses a recursive Gaussian transport. For H\"older observables of hyperbolic dynamical systems
with exponential tails we obtain vector-valued almost sure invariance principles with error
$o(n^\epsilon)$ for every $\epsilon>0$. A transfer theorem extends such approximations to
physical time, including suspension flows and the displacement of a particle in the periodic
Lorentz gas. For causal linear processes with a nonsingular covariance the critical exponent
drops to $(p-2)/[2(p+2)]$. Uniform approximation over classes of laws is characterized by
uniform integrability, and series tests describe the error scales
attainable for linear processes.
\end{abstract}


\end{frontmatter}
\section{Introduction}\label{intro}
A strong approximation places a partial-sum process and a Gaussian process on a common
probability space so that their paths stay uniformly close. The benchmark is the
Koml\'os--Major--Tusn\'ady (KMT) approximation. For centered independent and identically
distributed (iid) random vectors $X_i$ in $\R^d$ with covariance matrix $\Sigma$ and
$\E\|X_0\|^p<\infty$ for some $p>2$, the KMT approximation and its multivariate version
provide, on a suitable probability space, a standard Brownian motion $B$ such that
\begin{equation}\label{target}
 R_n=\max_{0\le k\le n}\bigl\|S_k-\Sigma^{1/2}B(k)\bigr\|=o(n^{1/p})
 \qquad\text{almost surely},
\end{equation}
where $S_0=0$ and $S_k=X_1+\dots+X_k$
\cite{KMT1975,KMT1976,Major1976,Einmahl1987,Einmahl1989}. Under a $p$th moment
assumption alone the exponent $1/p$ cannot be improved. We refer to~\cite{Zaitsev2013}
for a survey of the multivariate theory, and to~\cite{Chatterjee2012,BhattacharjeeGoldstein2016}
for constructions based on ideas from Stein's method.

The approximation \eqref{target} uses one Brownian motion for all horizons $n$, and this
is what allows pathwise statements to be transferred from $B$ to the partial sums. When
the error is smaller than the fluctuations that a limit theorem is designed to detect,
almost sure and distributional results for Brownian motion, such as the law of the
iterated logarithm, Strassen's functional law and results on increments, transfer directly
to the partial sums~\cite{Strassen1964,CsorgoRevesz1981}. Almost sure invariance principles
are also a central topic in the statistical theory of hyperbolic dynamical
systems~\cite{MelbourneNicol2009,gouezel2010Spectral,Korepanov2018}, and in statistics
they control change-point and sequential procedures at all times
simultaneously~\cite{CsorgoHorvath1997,WuZhao2007}.

This paper studies how much decay of dependence is needed for \eqref{target} to remain
valid for stationary sequences of random vectors, when $\Sigma$ is the long-run
covariance matrix $\sum_{j\in\mathbb Z}\Cov(X_0,X_j)$. Besides the moment obstruction,
which is already present for iid sequences, dependence creates an obstruction of its
own. Even for a scalar stationary Gaussian sequence with absolutely summable
covariances, $\Var(S_L)/L$ may converge to its limit so slowly that no coupling achieves
\eqref{target}.

For stationary processes driven by iid innovations we show that the critical decay
exponent is $u_p=1/2-1/p$ in every fixed dimension, including $d=1$. The rate
\eqref{target} holds when the physical dependence measure $\delta_{j,p}$ satisfies $\sum_j|j|^{u_p}\delta_{j,p}<\infty$, and for every $\chi<u_p$ it
fails under every coupling for some bounded process with tails $\Theta_{k,p}=O(k^{-\chi})$
(see \eqref{dep} below). The exponent $u_p$ is the decay at which the part of $S_n$ not determined by
the innovations within distance $n$ becomes negligible at the scale $n^{1/p}$. Earlier
sufficient conditions in terms of the physical dependence measure, such as those of Liu and Lin~\cite{LiuLin2009} and Berkes, Liu and
Wu~\cite{BerkesLiuWu2014}, are considerably stronger. At $p=4$, for instance, the condition
in~\cite{BerkesLiuWu2014} requires decay
like $k^{-1}$ up to a logarithm, whereas $u_4=1/4$.

Combined with a construction of Korepanov~\cite{Korepanov2018}, our main theorem yields almost sure
invariance principles with error $o(n^\epsilon)$, for every $\epsilon>0$, for
$\R^d$-valued H\"older observables of hyperbolic dynamical systems with exponential tails,
such as dispersing billiard maps. A transfer theorem extends the approximation to physical
time. It covers maps with polynomial return tails and suspension flows, and it
approximates the displacement of a particle in the periodic Lorentz gas with error
$o(t^\epsilon)$. We also show that linear processes with a nonsingular covariance need
strictly less decay than nonlinear ones, and we characterize uniformity over classes of
laws.

\paragraph*{Strong approximation for dependent sequences}
The invariance principle in distribution for weakly dependent sequences has a long
history, see~\cite{Peligrad1982,Peligrad1985,MerlevedePeligrad2000,PeligradUtev2005}
and the survey and monograph of Merlev\`ede, Peligrad and
Utev~\cite{MerlevedePeligradUtev2006,MerlevedePeligradUtev2019}. Almost sure approximations
started with the martingale embedding of Strassen~\cite{Strassen1967}, which, combined with
blocking, gives errors $O(n^{1/2-\epsilon})$ for some $\epsilon>0$~\cite{PhilippStout1975},
see also~\cite{Shao1993}.

Rates close to the optimal exponent $1/p$ became available much later. For causal
processes driven by iid innovations, Wu~\cite{Wu2005} introduced the physical dependence
measure, and scalar errors of order $n^{1/p}$ up to logarithmic factors were obtained
in~\cite{Wu2007} for $2<p\le4$ through martingale approximation and the Skorokhod
embedding.
Embedding arguments do not give errors below $n^{1/4}$, and
Berkes, H\"ormann and Schauer~\cite{BerkesHormannSchauer2011} went beyond this barrier with
a split invariance principle. Berkes, Liu and Wu~\cite{BerkesLiuWu2014} reached the optimal
rate in \eqref{target} for scalar
stationary processes driven by iid innovations by combining finite-memory approximation, blocks that are independent
given their boundary innovations, and the coupling of Sakhanenko~\cite{Sakhanenko1985,Sakhanenko2006} for
independent, non-identically distributed variables. This method has been adapted to
random iterates and to coupling coefficients that replace the entire past~\cite{cuny2018Iterates,cuny2018Alternative}.

In parallel, projective, mixing and Markovian conditions lead to scalar rates at or close to $n^{1/p}$
\cite{MerlevedeRio2012,DedeckerDoukhanMerlevede2012,MerlevedeRio2015},
see also~\cite{Rio2017}. Berry--Esseen bounds and Edgeworth expansions under physical
dependence were obtained in~\cite{Jirak2016,JirakWuZhao2021}, and strong approximations for
dynamical systems
in~\cite{Korepanov2018,CunyDedeckerKorepanovMerlevede2020,CunyDedeckerKorepanovMerlevede2024}.
For scalar nonstationary sequences, Bonnerjee, Karmakar and Wu~\cite{BonnerjeeKarmakarWu2024}
use the variance of the partial sums as the clock of the Brownian motion at each horizon,
and Ge and Liu~\cite{GeLiu2026} obtain an almost sure invariance principle for nonstationary time series.

For random vectors the picture is less complete. Vector-valued and Banach-valued invariance
principles with errors $O(n^{1/2-\epsilon})$ were obtained by Berkes and
Philipp~\cite{BerkesPhilipp1979}, Kuelbs and Philipp~\cite{KuelbsPhilipp1980}, Morrow and
Philipp~\cite{MorrowPhilipp1982} and Eberlein~\cite{Eberlein1986}.
Under physical dependence, Liu and Lin~\cite{LiuLin2009} reached the rate in \eqref{target} for stationary causal
processes in $\R^d$ with $2<p<4$, under a short-block condition and a nonsingular
covariance, and Karmakar and Wu~\cite{KarmakarWu2020} constructed, separately for each horizon $n$, a Gaussian process
with independent increments within $o_{\Pp}(n^{1/p})$ of the partial sums of nonstationary
vector sequences.

Other vector-valued results concern more specialized settings or have slower rates. For
vector martingale differences with $2<p\le3$, Cuny, Dedecker and
Merlev\`ede~\cite{cuny2021Martingale} obtained the rate $n^{1/p}$ up to logarithmic factors,
Dedecker, Merlev\`ede and Peligrad~\cite{DedeckerMerlevedePeligrad2025} obtained rates in the
central limit theorem for random projections of vector martingales, and Cattaneo, Masini
and Underwood~\cite{CMU2025} extended the coupling of Yurinskii~\cite{Yurinskii1978} to
vector martingales. Optimal rates are known for regenerative vector
processes~\cite{bashtova2022Cumulative}. Vector-valued invariance principles with other
rates are available for dynamical systems~\cite{MelbourneNicol2009,gouezel2010Spectral},
for $\beta$-mixing sequences in Hilbert spaces~\cite{LuWuXiaoXu2026} and for Markov chain
Monte Carlo~\cite{BanerjeeVats2024}, and further constructions allow nonstationarity or a
growing dimension~\cite{WuZhou2011,MiesSteland2023}. Korepanov~\cite[Remark~1.2]{Korepanov2018}
describes good rates for $\R^d$-valued processes with dependent increments as an
important open problem.

Two features of the scalar theory have no counterpart for random vectors. First,
vector-valued martingales cannot in general be embedded in a Gaussian process in Strassen's manner~\cite{MonradPhilipp1990}. Second, in blocking constructions such as the one in~\cite{BerkesLiuWu2014}, the blocks are
independent
only conditionally on the innovations near their endpoints, so their conditional
covariances are random matrices. Sakhanenko's coupling absorbs random variances through a
time change of one Brownian motion, but no time change of a $d$-dimensional Brownian
motion absorbs a covariance matrix that varies from block to block, and the multivariate
couplings of Einmahl~\cite{Einmahl1989}, Zaitsev~\cite{Zaitsev1998} and G\"otze and
Zaitsev~\cite{GoetzeZaitsev2009}
require covariances comparable with a fixed matrix.

In addition, one Brownian motion with
the fixed covariance $\Sigma$ has to serve every horizon, so the covariance of the block sums has to be matched to $\Sigma$ at all dyadic scales simultaneously,
including the directions in which $\Sigma$ is degenerate.

\paragraph*{Main results}
Let $X_i=G((\varepsilon_{i-j})_{j\in\mathbb Z})$ be a measurable function of iid
innovations $(\varepsilon_i)_{i\in\mathbb Z}$, which we call a stationary shift (it is also known as a Bernoulli shift), and let $X_j^*$ be obtained from $X_j$ by
replacing $\varepsilon_0$ with an independent copy. The physical dependence measure and
its tails are
\begin{equation}\label{dep}
 \delta_{j,p}=\|X_j-X_j^*\|_p,\qquad
 \Theta_{k,p}=\sum_{|j|\ge k}\delta_{j,p}.
\end{equation}
Stationary shifts include linear processes, contracting iterated random functions such as
nonlinear autoregressive models~\cite{WuShao2004} and, up to a bounded coboundary and in
distribution, observations of many hyperbolic dynamical systems (\cref{sec:dynamics}).

Our first result, \cref{general}, establishes \eqref{target} in every fixed dimension under
the weighted summability condition
\[
 \sum_{j\in\mathbb Z}|j|^{1/2-1/p}\delta_{j,p}<\infty .
\]
In particular, $\Theta_{k,p}=O(k^{-\chi})$ with $\chi>u_p=1/2-1/p$ suffices, and so does
$\Theta_{k,p}=O(k^{-1/2})$ for every $p>2$. The long-run covariance may be singular, and
$G$ may depend on future innovations.

\Cref{optimal} shows that the exponent $u_p$ cannot be lowered. For every $\chi<u_p$ a
bounded nonlinear process with $\Theta_{k,p}=O(k^{-\chi})$ and a nonsingular long-run
covariance violates \eqref{target} under every coupling. This obstruction cannot be
detected from second moments, since \cref{exact-cov} gives such examples whose partial sums
have exactly the covariances of standard Brownian motion and whose observations are
independent on every window of a prescribed length. At the critical exponent, write
$\Theta_{k,p}=O(k^{-u_p}(\log k)^{-\tau})$. Then \cref{general} covers $\tau>1$ for every rank
of $\Sigma$, \cref{optimal}(b) gives a Gaussian linear process with a singular covariance for
which $\tau=0$ fails, and the remaining cases, $0<\tau\le1$ for arbitrary rank and
$0\le\tau\le1$ when $\Sigma\succ0$, are open (\cref{discussion}).

Below the critical exponent, \cref{rates} gives the rate $o(n^{1/2-u})$ under $\sum_j|j|^u\delta_{j,p}<\infty$
with $u<u_p$, and \cref{rates-exact} shows that this rate is exact down to every
deterministic scale when the covariance may be singular. For $\Sigma\succ0$,
\cref{rem:rates-positive} places the best exponent between $1/[2(1+pu)]$ and $1/2-u$.

Earlier sufficient conditions of this kind are considerably stronger. Liu and Lin~\cite{LiuLin2009} require
$\chi>(p-2)/[2(4-p)]$ for $2<p<4$, together with a short-block condition and a nonsingular
covariance, and the approximation in~\cite{KarmakarWu2020}, which holds at one horizon at a time,
requires $\chi>\chi_0(p)$, where
\begin{equation}\label{chi0}
 \chi_0(p)=\frac{p^2-4+(p-2)\sqrt{p^2+20p+4}}{8p} .
\end{equation}
For $d=1$, Berkes, Liu and Wu~\cite[Corollary~2.1]{BerkesLiuWu2014} require
\begin{gather*}
 \Theta_{k,p}=O(k^{-1}(\log k)^{-A})\quad(2<p\le4),\\
 \Theta_{k,p}=O(k^{-\chi_0(p)}(\log k)^{-A})\quad(p>4),
\end{gather*}
with an explicit $A=A(p)$. In
particular $\chi_0(4)=1$, whereas $u_4=1/4$, and $\chi_0(p)$ grows like $p/4$, whereas
$u_p<1/2$ for every $p$.

Already for $d=1$, \cref{general} weakens these conditions for every $p>2$. For $d\ge2$ and
$p\ge4$ we are not aware of an earlier approximation of the form \eqref{target} with a
single Brownian motion for nonlinear stationary shifts under polynomial decay of the
physical dependence measure. The results of
Cuny, Dedecker and Merlev\`ede~\cite{cuny2018Alternative} concern real-valued causal
sequences, and their whole-past
coupling coefficients are not directly comparable with $\Theta_{k,p}$. When their
coefficient is of the same order as $\delta_{k,p}$, as for some Markov chains, their
condition is weaker than ours exactly when $2<p<(7+\sqrt{13})/3$. This comparison is consistent with
\cref{optimal}(a), since the process constructed there has a whole-past coefficient of
larger order than $\delta_{k,p}$. For Lipschitz functions
of linear processes their coefficient decays half a power more slowly than
$\delta_{k,p}$, and ours is weaker for every $p>2$ (\cref{rem:examples}).

A first consequence concerns hyperbolic dynamics. For H\"older observables of
nonuniformly expanding maps with exponential tails, and of nonuniformly hyperbolic maps
with exponential tails and uniform contraction along stable leaves, such as Axiom A
attractors and dispersing billiard maps, a construction of Korepanov~\cite{Korepanov2018}
shows that the observations have, up to a bounded coboundary, the law of a stationary
shift with exponentially decaying physical dependence. \Cref{dynamics} then gives the
almost sure invariance principle for $\R^d$-valued observables with error $o(n^\epsilon)$
for every $\epsilon>0$, together with rates in Wasserstein distance for the path laws.
For vector-valued observables the rates known to us were of order $n^{1/4+\epsilon}$ or
larger~\cite{MelbourneNicol2009,gouezel2010Spectral}, so \cref{dynamics} addresses, for
maps with exponential tails, the problem raised by Korepanov that is mentioned above.

In physical time the number of completed excursions is random. \Cref{transfer} couples
the excursion sums and the durations jointly with a Brownian motion in dimension $d+1$ and
matches the ends of the excursions with first-passage times. For maps coded by towers with
return times in $L^p$ and for suspension flows over them, \cref{flows-cor} gives the rate
$o(n^{1/p})$, which cannot be improved in general. For the periodic Lorentz gas with
finite horizon, a basic model of deterministic diffusion in statistical physics,
\cref{lorentz} approximates the displacement of the particle by a planar Brownian motion
with error $o(t^\epsilon)$ for every $\epsilon>0$. The best error known to us for this model
was $O(t^{7/15+\epsilon})$, due to Melbourne and Nicol~\cite{MelbourneNicol2009}.

The second result, \cref{uniform}, concerns classes of laws with a common bound on the
$p$th moment, a common bound $\Theta_{k,p}=O(k^{-\chi})$ with $\chi>u_p$ and a common lower
bound on the positive eigenvalues of $\Sigma$. For such classes, there are couplings under
which the probability that $R_n/n^{1/p}$ exceeds a fixed level at some time $n\ge n_0$ tends
to zero as $n_0\to\infty$, uniformly over the class, if and only if the $p$th moments are
uniformly integrable. \Cref{uniform-tails} replaces the power gap by uniformly vanishing
tails of the weighted dependence series, and \cref{path-laws} bounds the Wasserstein
distance between the laws of the normalized partial-sum paths and the Brownian law by
$O(n^{-u_p})$, uniformly over the class.

The third group of results asks whether linear structure lowers the critical exponent. For
causal linear processes $X_i=\sum_{j\ge0}A_j\varepsilon_{i-j}$ with
$\sum_{j>k}\|A_j\|=O(k^{-\chi}(\log k)^{-\tau})$, \cref{lin:cor} gives exact thresholds. If
the rank of $\Sigma$ is arbitrary, the critical exponent is again $u_p$, and at $\chi=u_p$ the
rate holds for every process in the class exactly when $\tau>0$. If $\Sigma\succ0$, the
critical exponent drops to $\chi_*(p)=(p-2)/[2(p+2)]<u_p$, and at $\chi=\chi_*(p)$ it holds
for every process in the class exactly when $\tau>1/(p+2)$. Together with \cref{optimal}(a),
this drop separates linear from nonlinear processes in the nonsingular case (\cref{lin:nonlin}).

More generally, \cref{lin:series} characterizes
by series tests the deterministic error scales attainable by one Brownian path, and
\cref{separation} shows that already for a Gaussian process a rate attainable at each fixed
horizon can fail along a single path.

For $\beta$-mixing Markov chains~\cite[Theorem~2.2]{DedeckerMerlevedeRio2014} and for
nonuniformly expanding maps~\cite[Proposition~1.4]{CunyDedeckerKorepanovMerlevede2020},
lower bounds driven by dependence are known. The critical exponent for
stationary shifts, the exact thresholds for linear processes, the series tests and the two
separations appear to be new even for scalar processes.

\paragraph*{Ideas of the proofs}
The exponent $u_p$ has a simple source. The part of $S_n$ that is not determined by the
innovations within distance $H$ of the observations has $L^p$ norm at most of order
$\sqrt n\,\Theta_{H,p}$, and for $H=n$ this is $o(n^{1/p})$ when
$\Theta_{n,p}=o(n^{-u_p})$. \Cref{general} shows that this scale suffices in the summable
form \eqref{weighted}, and \cref{optimal} shows that the exponent $u_p$ cannot be lowered.

Blocking constructions usually discard the memory at a much shorter distance. Approximating $X_i$ by
its conditional expectation given the innovations within distance $H\asymp n^\beta$ of $i$
leaves partial sums of order $\sqrt n\,H^{-\chi}$, which is $o(n^{1/p})$ only if
$\beta>u_p/\chi$. If the target is then filled in by Brownian bridges,
given the sums over blocks of length proportional to $H$, the fluctuations inside a block,
of order $\sqrt H$, require $\beta<2/p$. Both requirements can be met only when
$\chi>(p-2)/4$, and \cref{rem:cutoff} shows that this limitation is intrinsic to
constructions with a single memory cutoff. We therefore keep the memory up to the length
of each dyadic stretch $(2^r,2^{r+1}]$, and Brownian bridges are filled in only inside the
short blocks at the start of the recursion described next.

The construction works with local paths of blocks, which contain the clipped sums of the
memory layers over the dyadic cells whose innovation windows lie inside the block. Local
paths of disjoint blocks are independent without any conditioning, so their covariances
are deterministic and the random covariance matrices described above do not
arise. We couple short blocks with Gaussian vectors by the
grouped coupling of G\"otze and Zaitsev~\cite{GoetzeZaitsev2009} and then merge $K$ adjacent blocks at a time.
At a merger, the errors of the block totals of the first $K-1$ children, which we call
endpoint errors, are moved into the Gaussian increments of the last child. Gaussian
smoothing by the other children shows that the normalized total stays close to a Gaussian
vector, with an error comparable to that of a single child and a constant that does not
depend on $K$ (\cref{join}).

Given the total, the remaining coordinates are restored by a transport bound that does not
depend on the dimension (\cref{dens}). The cells that straddle the internal cuts enter at
the merger and are absorbed at the next level. Since the constant does not depend on $K$,
the normalized endpoint errors contract from one level to the next, and the path errors
add up with summable weights. To reach \eqref{weighted} rather than a power gap, the cell
sums are clipped at levels $n^{1/p}w_h$ with a summable weight sequence $(w_h)$. The recursive
Gaussian transport described above is the main new ingredient of the proof. It uses
neither couplings conditional on boundary innovations nor a time change, the two devices
of the scalar method that do not extend to random vectors, and \cref{discussion} indicates
further settings in which it may apply.

The obstruction in \cref{optimal}(a) superposes, over dyadic scales $h$, nonlinear
responses to moving averages of length $h$ that are switched on only above a high level.
A rare activation persists over an interval of length close to $h$ and produces an
increment that the Brownian motion cannot follow.

For flows, the random number of completed excursions cannot be substituted into a Brownian
path, since the clock fluctuates at the scale $\sqrt t$ and the substitution costs
$t^{1/4}$. \Cref{transfer} treats the excursion sum and the duration as one vector in
$\R^{d+1}$, whose long-run covariance is singular when the durations are constant.
\Cref{general} couples this process with a Brownian motion, and the Brownian motion sampled
at the first-passage times of its time coordinate, with a drift added, has iid increments
with the same covariance. The two couplings are glued along a common Gaussian walk. For the
Lorentz gas, the free flight changes abruptly near tangential collisions, and the
invariant measure of the collision map makes such collisions rare enough for an
exponential bound on the physical dependence of the excursions.

For linear processes we use a separate Gaussian construction. We start from the
synchronous approximation $X_i\approx A\varepsilon_i$, $A=\sum_jA_j$, in which the Brownian
motion is driven by the innovations themselves, and correct its large errors in Haar
coordinates by a smooth change of variables. The size and the derivative of this change of
variables bound the total variation distance to the product Gaussian law
(\cref{lin:entropy}). For the lower bounds, quadratic variations over disjoint intervals of
increasing length accumulate the variance deficit $L\Sigma-\Var(S_L)$, and each quadratic
form is controlled through its own marginal law, so that the bounds hold for every
coupling.

\paragraph*{Notation and organization}
Vector norms are Euclidean, $\|Y\|_r=(\E\|Y\|^r)^{1/r}$ for random vectors, and matrix
norms are operator norms unless marked with a subscript $F$ for the Frobenius norm. We
write $o_{\as}$ for little-oh almost surely, $\mathcal D=\{1,2,4,\ldots\}$ for the dyadic
integers and $\ell(x)=\log(e+x)$. For positive sequences, $a_n\asymp b_n$ means that
$a_n/b_n$ is bounded above and below by positive constants. The letters $C$ and $c$
denote positive constants whose dependence is indicated in each section and whose values
may change from line to line. Maxima over $k\le n$ range over $1\le k\le n$ unless
indicated otherwise, and symbols introduced inside a proof are local to that proof.

\Cref{results} states the assumptions and the main results. \Cref{bands,transport,proof-general}
prove \cref{general} and the upper bound in \cref{uniform}. \Cref{bands} introduces the
memory layers, the weights and the local paths, \cref{transport} provides the Gaussian
transport used to merge blocks, and \cref{proof-general} carries out the recursion and
proves \cref{uniform-tails,path-laws,dynamics}. \Cref{lower} proves \cref{optimal},
\cref{exact-cov,rates-exact}, the lower bound in \cref{rem:rates-positive} and the lower
bound in \cref{uniform},
\cref{sec:examples} proves the results on linear processes, \cref{sec:flows-proof}
proves the results on flows and the Lorentz gas, and \cref{discussion} discusses open
problems. Auxiliary results on Gaussian couplings, dyadic decompositions and
single large values are collected in Appendix~\ref{app:aux}.

\section{Assumptions and main results}\label{results}

\subsection{Assumptions and notation}\label{setting}
Throughout, $d\ge1$ and $p>2$ are fixed.

\begin{assumption}[Stationary shift]\label{A:shift}
The innovations $(\varepsilon_i)_{i\in\mathbb Z}$ are iid random elements of a standard
Borel space, and
\[
 X_i=G((\varepsilon_{i-j})_{j\in\mathbb Z}),\qquad i\in\mathbb Z,
\]
for a measurable function $G$ with values in $\R^d$ such that $\E X_0=0$ and
$\E\|X_0\|^p<\infty$.
\end{assumption}

We call a process satisfying \cref{A:shift} a stationary shift. Its physical dependence
measure $\delta_{j,p}$ and the tails $\Theta_{k,p}$ are defined by \eqref{dep} and refer
to the given representation by $G$. If $\Theta_{0,p}<\infty$, the long-run covariance
matrix
\[
 \Sigma=\sum_{j\in\mathbb Z}\Cov(X_0,X_j)
\]
is defined by an absolutely convergent series and is positive semidefinite, see
\eqref{proj}.

\begin{assumption}[Polynomial decay]\label{A:decay}
There are constants $\chi>0$ and $C_\Theta<\infty$ such that
$\Theta_{k,p}\le C_\Theta(1+k)^{-\chi}$ for all $k\ge0$.
\end{assumption}

An \emph{extension} of the underlying probability space $(\Omega,\mathcal F,\Pp)$ is a
probability space $(\Omega\times\Omega',\mathcal F\otimes\mathcal F',\widetilde\Pp)$ whose
marginal on $\Omega$ is $\Pp$, and we denote $\widetilde\Pp$ again by $\Pp$. Random
variables on $\Omega$, in particular the innovations and the observations, are regarded as
random variables on the extension. A \emph{coupling} with a standard Brownian motion is an
extension that carries a standard $d$-dimensional Brownian motion $B$, which need not be
adapted to the innovations. Given a coupling, $R_n$ denotes the maximal error in
\eqref{target}.

Since $R_n$ involves $B$ only at integer times, our constructions produce
iid standard Gaussian vectors that serve as the increments $B(k)-B(k-1)$. These are
completed to a Brownian motion by independent Brownian bridges on the intervals
$[k-1,k]$, on a further extension. The lower bounds below depend only on the marginal laws
of the process and of $B$, and they hold for every joint law of the two.

\subsection{The critical exponent for stationary shifts}\label{sec:shifts}
The following exponents appear throughout.
\begin{equation}\label{critical}
 u_p=\frac12-\frac1p,\qquad
 \chi_*(p)=\frac{p-2}{2(p+2)},\qquad
 \chi_*(p)<u_p<\frac12 .
\end{equation}

\begin{theorem}\label{general}
Let \cref{A:shift} hold and suppose that
\begin{equation}\label{weighted}
 \sum_{j\in\mathbb Z}|j|^{u_p}\delta_{j,p}<\infty .
\end{equation}
Then some extension carries a standard $d$-dimensional Brownian motion $B$ such that
$\max_{k\le n}\|S_k-\Sigma^{1/2}B(k)\|=o(n^{1/p})$ almost surely, where $\Sigma$ is the
long-run covariance matrix.
\end{theorem}

Interchanging the sums shows that \eqref{weighted} is equivalent to
$\sum_{j\ge0}2^{ju_p}\Theta_{2^j,p}<\infty$. Condition \eqref{weighted} holds under \cref{A:decay} with
$\chi>u_p$, and also if $\Theta_{k,p}=O(k^{-u_p}(\log k)^{-\tau})$ for some $\tau>1$. Since
$u_p<1/2$ for every $p$, the bound $\Theta_{k,p}=O(k^{-1/2})$ suffices for every $p>2$. The
long-run covariance may be singular. The next theorem shows that the exponent $u_p$ cannot
be lowered.

\begin{theorem}\label{optimal}
\begin{enumerate}[label=\textup{(\alph*)}]
\item For every $0<\chi<u_p$ there is a bounded scalar causal stationary shift that
satisfies \cref{A:decay} and has $\Sigma\ge1$, such that $\limsup_nR_n/n^{1/p}=\infty$
almost surely under every coupling. Moreover, there are integers $n_j\to\infty$ such that
$\inf\Pp\{R_{n_j}>Cn_j^{1/p}\}\to1$ for every $C>0$, where the infimum is over all
couplings.
\item There is a scalar Gaussian causal linear process that satisfies \cref{A:decay} with
$\chi=u_p$ and has $\Sigma=0$, such that, under every coupling,
$\limsup_nR_n/n^{1/p}=\infty$ almost surely and $\Pp\{R_n\ge n^{1/p}/2\}\ge1/2$ for all
$n$.
\end{enumerate}
\end{theorem}

Adding independent coordinates embeds both examples in every dimension, with
$\Sigma\succ0$ in part~(a). Among stationary shifts satisfying \cref{A:decay}, the exponent
$u_p$ is therefore critical. If the rank of $\Sigma$ is arbitrary, $\chi>u_p$ is necessary
and sufficient for a guarantee over the class. If $\Sigma\succ0$ is required, every $\chi>u_p$
suffices and no $\chi<u_p$ does, and the case $\chi=u_p$ is open. The example in part~(a)
is nonlinear, and \cref{sec:linear-results} shows that linear processes with
$\Sigma\succ0$ need less decay.

The obstruction in part~(a) cannot be detected from the covariances or from the law of any
window of fixed length. For each prescribed length $m$, the following example has exactly
the covariances of Brownian motion and independent observations on every window of length
$m$.

\begin{proposition}\label{exact-cov}
For every $p>2$ and $0<\chi<u_p$ there is a bounded centered law $\nu$ on $\R$ with
variance one such that, for every integer $m\ge1$, some scalar causal stationary shift has
the following properties. Every $m$ consecutive observations are independent with law
$\nu$,
\[
 \Cov(S_j,S_k)=\min(j,k)\quad(j,k\ge0),\qquad
 \sum_{r\ge1}r^\chi\delta_{r,p}<\infty ,
\]
and $\limsup_nR_n/n^{1/p}=\infty$ almost surely under every coupling. Moreover, there are
integers $N_h\to\infty$ such that $\inf\Pp\{R_{N_h}>KN_h^{1/p}\}\to1$ for every $K>0$, where
the infimum is over all couplings.
\end{proposition}

The weighted series implies $\Theta_{k,p}=o(k^{-\chi})$, so \cref{A:decay} holds with
exponent $\chi$, and $\Sigma=1$. The process and its dependence constants depend on $m$,
whereas the marginal law $\nu$ does not. An iid sequence with law $\nu$ admits a coupling
with error $O(\log n)$~\cite{KMT1975,KMT1976}. The proof is given in \cref{sec:exact-cov}.
For $\chi<u_p$ a polynomial rate remains available.

\begin{corollary}\label{rates}
Let \cref{A:shift} hold and suppose that
\begin{equation}\label{weighted-sub}
 \sum_{j\in\mathbb Z}|j|^u\delta_{j,p}<\infty\qquad\text{for some }0<u<u_p .
\end{equation}
Then some extension carries a standard $d$-dimensional Brownian motion $B$ such that
$R_n=o(n^{1/2-u})$ almost surely. In particular, if \cref{A:decay} holds with some
$\chi>0$, then for every $\gamma>\max\{1/p,1/2-\chi\}$ some extension carries a standard
Brownian motion $B$, which may depend on $\gamma$, such that $R_n=o(n^\gamma)$ almost surely.
\end{corollary}

\begin{proof}
Put $q=2/(1-2u)$, so that $2<q<p$ and $u_q=1/2-1/q=u$. Since $\|X_0\|_q\le\|X_0\|_p$ and
$\delta_{j,q}\le\delta_{j,p}$, \cref{A:shift} holds with $q$ in place of $p$, and
$\sum_j|j|^{u_q}\delta_{j,q}\le\sum_j|j|^u\delta_{j,p}<\infty$. This is \eqref{weighted}
with $q$ in place of $p$, so \cref{general} gives $R_n=o(n^{1/q})=o(n^{1/2-u})$ with the same
covariance matrix. For the last statement choose $u<\min\{\chi,u_p\}$ with $1/2-u<\gamma$.
Interchanging the sums as after \cref{general} shows that $\Theta_{k,p}=O(k^{-\chi})$
implies \eqref{weighted-sub}.
\end{proof}

Under \eqref{weighted-sub} the exponent $1/2-u$ itself is attained, whereas the tail bound
$\Theta_{k,p}=O(k^{-u})$ gives only the exponents above it. For $p=4$ and $u=1/8$, for
instance, the error is $o(n^{3/8})$. When the covariance may be singular, this rate is exact
down to every deterministic scale.

\begin{proposition}\label{rates-exact}
Let $0<u<u_p$, put $\alpha=1/2-u$, and let $(b_n)$ be positive numbers. Every stationary
shift that satisfies \cref{A:shift} and \eqref{weighted-sub} admits a coupling with
$R_n=o(b_n)$ almost surely if and only if
\[
 \liminf_{n\to\infty}b_n/n^\alpha>0 .
\]
If this fails, some scalar causal Gaussian linear process with $\Sigma=0$ that satisfies
\eqref{weighted-sub} has $\limsup_nR_n/b_n=\infty$ almost surely under every coupling.
\end{proposition}

\begin{remark}[Positive long-run variance]\label{rem:rates-positive}
The example in \cref{rates-exact} has $\Sigma=0$, and for processes with $\Sigma\succ0$ the
exact exponent is unknown. \Cref{exact-cov} with $\chi=u$ gives bounded scalar processes
with $\Sigma=1$ that satisfy \eqref{weighted-sub} and violate $R_n=o(n^{1/p})$ under every
coupling. The process of \cref{sec:obstruction} gives more. For every
$\gamma<1/[2(1+pu)]$ it can be chosen, in every dimension by adjoining independent
coordinates, to satisfy \eqref{weighted-sub} with $\Sigma\succ0$ and
$\limsup_nR_n/n^\gamma=\infty$ almost surely under every coupling. Let $\gamma_*$ be the
infimum of the exponents $\gamma$ such that every stationary shift with $\Sigma\succ0$ that
satisfies \cref{A:shift} and \eqref{weighted-sub} admits a coupling with $R_n=o(n^\gamma)$.
Since $1/p<1/[2(1+pu)]<1/2-u$, \cref{rates} and this construction give
\[
 \frac{1}{2(1+pu)}\le\gamma_*\le\frac12-u .
\]
\end{remark}

\begin{remark}[Sharpness of the rate]\label{rem:scope}
The exponent $1/p$ in \cref{general} cannot be improved, even for iid vectors
$X_i=\varepsilon_i$, for which $\Theta_{k,p}=0$ for $k\ge1$ and \cref{general} is the
multivariate KMT approximation~\cite{Einmahl1987,Einmahl1989,Zaitsev2013}. For every
$\gamma<1/p$, \cref{lin:sparse} with $h_n=n^\gamma$ gives an iid sequence with a finite
$p$th moment and $\limsup_nR_n/n^\gamma=\infty$ almost surely under every coupling.
\end{remark}

\begin{remark}[Examples]\label{rem:examples}
(a) Let $f\colon\R^m\to\R^d$ be Lipschitz, let $Z_i=\sum_{j\in\mathbb Z}A_j\varepsilon_{i-j}$
be a two-sided linear process with iid innovations in $L^p$ and
$\|A_j\|\le C(1+|j|)^{-1-\chi}$, and put $X_i=f(Z_i)-\E f(Z_i)$. Then
$\delta_{j,p}\le C'\|A_j\|$, so \cref{general} applies whenever $\chi>u_p$. For $d=1$, $p=4$
and causal coefficients $|A_j|\asymp(1+j)^{-1-\chi}$, this means $\chi>1/4$, whereas
the condition in~\cite[Corollary~2.1]{BerkesLiuWu2014} requires $\chi>1$. The whole-past
coupling coefficient of Cuny, Dedecker and Merlev\`ede~\cite{cuny2018Alternative} is of the
order of
\[
 \Bigl(\sum_{j\ge k}|A_j|^2\Bigr)^{1/2}\asymp k^{-1/2-\chi},
\]
and their Eq.~(3) and Theorem~1 then apply for $\chi>(3+\sqrt{17})/8\approx0.89$. If $f$ is linear, the coefficients are causal and
$\Sigma\succ0$, \cref{lin:cor} shows that $\chi>1/6$ suffices and cannot be relaxed over
the class $\mathcal L^4_{\succ0}$.

(b) Let $\varepsilon_i$ be iid Bernoulli$(1/2)$ and put
\[
 U_i=\sum_{j\ge0}2^{-j-1}\varepsilon_{i-j},\qquad
 X_i=\bigl(U_i-1/2,(U_i-1/2)^2-1/12\bigr)^\top .
\]
Replacing $\varepsilon_0$ changes
$U_j$ by at most $2^{-j-1}$, so $\Theta_{k,p}\le C_p2^{-k}$, as for other contracting
iterated random functions~\cite{WuShao2004}. Hence \cref{general} applies for every
$p>2$, and a direct computation gives $\Sigma=\operatorname{diag}(1/4,1/108)$. The sequence
$(U_i)$ is not strongly mixing. Indeed, $U_0=\{2^kU_k\}$ almost surely, where braces
denote the fractional part. Hence the event $\{U_0\le1/2\}$ belongs to the past
$\sigma$-field at time $0$ and to the future $\sigma$-field at time $k$, and the
strong-mixing coefficient equals $1/4$ at every lag~\cite{Andrews1984,wu2011Stationary}.
\end{remark}

\begin{remark}[Increments]\label{rem:increments}
Let $\Sigma\succ0$, and let $(a_n)_{n\ge3}$ satisfy $1\le a_n\le n$ and be such that $a_n$
and $n/a_n$ are nondecreasing. For $n\ge3$ put
\begin{gather*}
 \upsilon_n=\big\{2a_n\big(\log(n/a_n)+\log\log n\big)\big\}^{1/2},\\
 \mathcal I_n=\max_{0\le k\le n-\lfloor a_n\rfloor}
 \big\|\Sigma^{-1/2}(S_{k+\lfloor a_n\rfloor}-S_k)\big\| .
\end{gather*}
If \cref{A:shift} and \eqref{weighted} hold and
\[
 n^{2/p}=O\bigl(a_n\{\log(n/a_n)+\log\log n\}\bigr),
\]
then $\limsup_n\mathcal I_n/\upsilon_n=1$ almost surely, and $\lim_n\mathcal I_n/\upsilon_n=1$ almost surely if moreover
$\log(n/a_n)/\log\log n\to\infty$. For example, $a_n=n^{2/p}/\log n$ is admissible for
large $n$, and then $\upsilon_n\sim\sqrt{2(1-2/p)}\,n^{1/p}$.

To verify these claims, note that by \cref{general} the increments of
$\Sigma^{-1/2}S$ and $B$ over windows of length $\lfloor a_n\rfloor$ differ by at most
$2\lambda_{\min}(\Sigma)^{-1/2}R_n=o(\upsilon_n)$. For $B$ the claims follow from~\cite[Theorem~1.2.1 and Remark~1.2.1]{CsorgoRevesz1981} after linear interpolation of
$(a_n)$. For the lower bounds this result is applied to the first coordinate of $B$, and
for the upper bound to $\langle u,B\rangle$ for the vectors $u$ of a finite
$\epsilon$-net of the unit sphere. The passage from integer to real windows costs
$O(\sqrt{\log n})=o(\upsilon_n)$ almost surely. For related results on vector Gaussian
processes see~\cite{LinHwang2005}.
\end{remark}

\subsection{Uniform approximation over classes of laws}\label{sec:uniform}
Let $\mathcal P$ be a class of models $P=(\mu,G)$, where $\mu$ is the law of
$\varepsilon_0$ on a standard Borel space and $G$ is a measurable function as in
\cref{A:shift}. We write $\E_P$, $\Theta_{k,p}(P)$ and $\Sigma_P$ for the expectation, the
dependence coefficients and the long-run covariance of the process determined by $P$.

\begin{assumption}[Uniform bounds]\label{A:class}
There are constants $M,C_\Theta,\lambda,\chi>0$ such that every $P\in\mathcal P$ satisfies
\cref{A:shift} and, for all integers $k\ge0$,
\begin{equation}\label{class}
 \|X_0\|_{L^p(P)}\le M,\qquad
 \Theta_{k,p}(P)\le C_\Theta(1+k)^{-\chi},\qquad
 \operatorname{spec}(\Sigma_P)\subset\{0\}\cup[\lambda,\infty).
\end{equation}
\end{assumption}

The rank of $\Sigma_P$ may vary with $P$. Large values of the observations are measured,
for $V=\|X_0\|$, $y>0$ and $q>p$, by
\begin{equation}\label{U-functions}
 \mathcal U(y)=\sup_{P\in\mathcal P}\E_P[V^p\ind_{\{V>y\}}],\qquad
 \bar{\mathcal U}_q(y)=\sup_{P\in\mathcal P}\E_P[V^p\min\{1,(V/y)^{q-p}\}].
\end{equation}
Thus $\mathcal U(y)\to0$ as $y\to\infty$ precisely when $V^p$ is uniformly integrable over
$\mathcal P$, and $\bar{\mathcal U}_q(y)\le\mathcal U(y/L)+M^pL^{p-q}$ for every $L\ge1$. A
\emph{family of couplings} assigns to each $P\in\mathcal P$ a coupling with a standard
Brownian motion. We write $\Pp_P$ for the probability of the coupling assigned to $P$,
$R_P(n)$ for the maximal error in \eqref{target} with covariance $\Sigma_P$, and
\begin{equation}\label{exceed}
 \mathcal E(n_0,t)=\sup_{P\in\mathcal P}\Pp_P
 \Bigl\{\sup_{n\ge n_0}R_P(n)/n^{1/p}>t\Bigr\},\qquad n_0\ge2,\ t>0 .
\end{equation}

\begin{theorem}\label{uniform}
Let $\mathcal P$ satisfy \cref{A:class} with $\chi>u_p$.
\begin{enumerate}[label=\textup{(\alph*)}]
\item There exist $q>p$ and $C,c,\theta>0$, depending only on $d,p,\chi,M,C_\Theta,\lambda$,
and a family of couplings such that for all $n_0\ge2$ and $0<t\le1$,
\begin{equation}\label{uniform-bound}
 \mathcal E(n_0,t)\le Ct^{-q}\bigl\{n_0^{-c}+\bar{\mathcal U}_q(n_0^{1/p})^\theta\bigr\}.
\end{equation}
\item For every family of couplings, every $n_0\ge2$ and every $t>0$,
\begin{equation}\label{uniform-lower}
 \mathcal E(n_0,t)\ge
 c_t\mathcal U\bigl(4t(2n_0)^{1/p}\bigr)^{1+\varsigma}-C_t\exp(-c_tn_0^{2/p}),\qquad
 \varsigma=\frac{2}{p(1+2\chi)},
\end{equation}
where $c_t,C_t>0$ depend only on $d,p,\chi,M,C_\Theta,t$.
\item There exists a family of couplings with $\lim_{n_0\to\infty}\mathcal E(n_0,t)=0$ for
every $t>0$ if and only if $\mathcal U(y)\to0$ as $y\to\infty$. Moreover, if
$\mathcal E(n_0,t)\to0$ for a single $t>0$ and some family of couplings, then
$\mathcal U(y)\to0$.
\end{enumerate}
\end{theorem}

\begin{remark}\label{rem:uniform}
(a) For centered iid real variables with variances bounded above and away from zero, the
equivalence in \cref{uniform}(c) is due to
Waudby-Smith, Larsson and Ramdas~\cite[Theorem~3.2]{WaudbySmithLarssonRamdas2025}. \Cref{uniform} extends this
characterization to dependent vector sequences. A new difficulty in the lower bound is that
large observations of a dependent sequence can occur in clusters.

(b) The spectral bound in \eqref{class} is used only in \cref{uniform}(a), and through it in
the sufficiency part of \cref{uniform}(c), to whiten the range of $\Sigma_P$ by maps with
uniformly bounded norms (\cref{initial}). The lower bound \eqref{uniform-lower} does not
involve $\lambda$, and it holds with $\varsigma=2/p$ under a common bound on
$\Theta_{0,p}$ and on the moments alone.

(c) Uniform integrability is needed in \cref{uniform}(c) only at the critical scale
$n^{1/p}$. If $\sup_{P\in\mathcal P}\E_PV^{p+\epsilon}<\infty$ for some $\epsilon>0$, then
the bound \eqref{uniform-bound} decays polynomially in $n_0$. Even without uniform
integrability, the couplings of \cref{uniform}(a) satisfy, for $0<\nu\le\nu_0$ with
$\nu_0>0$ depending only on $d,p,\chi,M,C_\Theta,\lambda$,
\begin{equation}\label{slack}
 \sup_{P\in\mathcal P}\Pp_P\Bigl\{\sup_{n\ge n_0}
 \frac{R_P(n)}{n^{1/p+\nu}}>1\Bigr\}\le C_\nu n_0^{-p\nu}.
\end{equation}
There is a class of scalar iid laws satisfying \cref{A:class} with every $\chi>0$ for which
the left-hand side of \eqref{slack} is at least $cn_0^{-p\nu}$ for every family of
couplings and all large $n_0$ (\cref{sec:uniform-upper,sec:uniform-lower}).
\end{remark}

\Cref{uniform}(c) remains valid when the power gap in \cref{A:class} is replaced by
uniformly vanishing tails of the weighted series in \eqref{weighted}.

\begin{theorem}\label{uniform-tails}
Let $\mathcal P$ be a class of models as above with common bounds
$\|X_0\|_{L^p(P)}\le M$ and $\Theta_{0,p}(P)\le C_\Theta$, with
$\operatorname{spec}(\Sigma_P)\subset\{0\}\cup[\lambda,\infty)$ for every $P$, and with
\begin{equation}\label{uniw}
 \lim_{H\to\infty}\sup_{P\in\mathcal P}\sum_{|j|\ge H}|j|^{u_p}\delta_{j,p}(P)=0 .
\end{equation}
Then the conclusions of \cref{uniform}(c) hold.
\end{theorem}

The supremum in \eqref{uniw} is taken after the summation, so the dependence may be
concentrated at different lags for different laws. For instance, let $\varepsilon_i$ be
iid Rademacher variables and, for $l\ge2$, let $P_l$ be the law of
$X_i=\varepsilon_i+l^{-u_p}\ell(l)^{-1}\varepsilon_{i-l}$. The long-run variances are at
least one, the observations are bounded, and the left-hand side of \eqref{uniw} is
$O(1/\log H)$. No common bound $\Theta_{k,p}\le C(1+k)^{-\chi}$ with $\chi>u_p$ holds,
since $\Theta_{l,p}(P_l)\asymp l^{-u_p}/\ell(l)$. The proof of \cref{uniform-tails} is
given in \cref{sec:uniform-tails}.

The couplings of \cref{uniform}(a) also give rates for the distance between the laws of
the partial-sum paths. Let $W_{P,n}$ be the polygonal path on $[0,1]$ through the points
$(k/n,S_k/\sqrt n)$, $0\le k\le n$, let $G_P$ be the restriction of $\Sigma_P^{1/2}B$ to
$[0,1]$, and let $\mathsf W_2$ denote the Wasserstein distance of order two between laws on
$C([0,1],\R^d)$ with the uniform norm.

\begin{corollary}\label{path-laws}
Let $\mathcal P$ satisfy \cref{A:class} with $\chi>u_p$. The couplings constructed in the
proof of \cref{uniform}(a) satisfy $\sup_P\E_PR_P(n)^2\le Cn^{2/p}$, and consequently
\[
 \sup_{P\in\mathcal P}\mathsf W_2(W_{P,n},G_P)\le Cn^{-u_p}\qquad(n\ge1).
\]
If $\mathcal U(y)\to0$ as $y\to\infty$, then
\[
 \sup_{P\in\mathcal P}\E_PR_P(n)^2=o(n^{2/p}),\qquad
 \sup_{P\in\mathcal P}\mathsf W_2(W_{P,n},G_P)=o(n^{-u_p}).
\]
\end{corollary}

In particular $|\E f(W_{P,n})-\E f(G_P)|\le L\,\mathsf W_2(W_{P,n},G_P)$ for every
functional $f$ that is $L$-Lipschitz for the uniform norm. The proof is given at the end
of \cref{sec:uniform-upper}.

\subsection{Dynamical systems}\label{sec:dynamics}
For H\"older observables of many hyperbolic maps, the observation sequences have, up to a
bounded coboundary, the law of a stationary shift of iid innovations with exponentially
decaying physical dependence, by a construction of Korepanov~\cite{Korepanov2018}. Let
$T\colon M\to M$ be a nonuniformly expanding map with exponential return-time tails, as
in~\cite[Section~2]{Korepanov2018} and~\cite{Young1999}, or a nonuniformly hyperbolic map
with exponential tails and uniform contraction along stable leaves, as in~\cite{Young1998},
and let $\nu$ be its unique ergodic physical measure. Examples include Axiom A attractors,
dispersing billiard maps, H\'enon maps with Benedicks--Carleson parameters and Lozi
maps~\cite[Remark~2.3]{Korepanov2018}.

\begin{corollary}\label{dynamics}
Let $T$ and $\nu$ be as above, let $v\colon M\to\R^d$ be H\"older continuous with
$\int v\,d\nu=0$, and put $S_n=\sum_{k=0}^{n-1}v\circ T^k$. The series
\[
 \Sigma=\int vv^\top d\nu+\sum_{j\ge1}\int\bigl\{v\,(v\circ T^j)^\top
 +(v\circ T^j)\,v^\top\bigr\}\,d\nu
\]
converges absolutely. For every $\epsilon>0$ some extension of $(M,\nu)$ carries a
standard $d$-dimensional Brownian motion $B$, which may depend on $\epsilon$, such that
\[
 \max_{k\le n}\|S_k-\Sigma^{1/2}B(k)\|=o(n^\epsilon)\qquad\text{almost surely}.
\] Moreover, if $W_n$ is the
polygonal path through $(k/n,S_k/\sqrt n)$ and $G$ is the restriction of $\Sigma^{1/2}B$ to
$[0,1]$, then $\mathsf W_2(W_n,G)=o(n^{-1/2+\epsilon})$ for every $\epsilon>0$.
\end{corollary}

The matrix $\Sigma$ may be singular, as it is for observables that are coboundaries in some
direction. For real-valued observables Korepanov~\cite{Korepanov2018} obtained the rate
$o(n^\epsilon)$ for every $\epsilon>0$, and Cuny, Dedecker, Korepanov and Merlev\`ede
obtained logarithmic rates~\cite{CDKMquick2020,CunyDedeckerKorepanovMerlevede2024}. For
$\R^d$-valued observables the rates known to us are of order $n^{1/4+\epsilon}$ or
larger~\cite{MelbourneNicol2009,gouezel2010Spectral}, and logarithmic rates remain open. In
the Wasserstein $p$-metric for every $p<\infty$, Fleming-V\'azquez~\cite{FlemingVazquez2026}
obtained the rate $n^{-\kappa}$ for every $\kappa<1/4$ for $\R^d$-valued observables of maps
modelled by Young towers with superpolynomial tails, a larger class of systems. For the
systems above and the metric $\mathsf W_2$, \cref{dynamics} gives every exponent below
$1/2$.
The proof in \cref{sec:dynamics-proof} combines Korepanov's representation with
\cref{general,path-laws}. Polynomial tails, flows and physical time are treated in
\cref{sec:flows}.

\subsection{Flows and physical time}\label{sec:flows}
For maps with polynomial return tails, for suspension flows and for the Lorentz gas in
physical time, the observations accumulate along excursions of random length, and the
number of excursions completed by time $t$ is random. Substituting this number into a
Brownian path costs an error of order $t^{1/4}$, which exceeds $t^{1/p}$ when $p>4$. We
therefore approximate the excursion sums and the durations jointly.

Let $(\varepsilon_i)_{i\in\mathbb Z}$ be random elements of a standard Borel space that are
iid under a probability $\Pp$. Excursion $i$ consists of a duration $\varrho_i>0$ and a continuous path
$\mathcal C_i\colon[0,\varrho_i]\to\R^d$ with $\mathcal C_i(0)=0$, and $(\varrho_i,\mathcal C_i)$
is obtained by applying a fixed measurable map to $(\varepsilon_{i-j})_{j\in\mathbb Z}$. Here
a path is encoded by its duration and its rescaling to $[0,1]$. Assume $\E\varrho_0<\infty$
and put
\begin{equation}\label{excursions}
 \mu=\E\varrho_0,\qquad
 Z_i=\bigl(\mathcal C_i(\varrho_i),\varrho_i-\mu\bigr)\in\R^{d+1},\qquad
 \varrho_i^\star=\varrho_i+\sup_{0\le u\le\varrho_i}\|\mathcal C_i(u)\|,
\end{equation}
let $\mathcal T_0=0$ and $\mathcal T_k=\varrho_1+\dots+\varrho_k$, and let $\mathcal A_0$ be
the concatenated path,
\[
 \mathcal A_0(\mathcal T_k+u)=\sum_{i=1}^k\mathcal C_i(\varrho_i)+\mathcal C_{k+1}(u)
 \qquad(0\le u\le\varrho_{k+1},\ k\ge0).
\]

We use two starting laws. Under the \emph{base start} the innovations have law $\Pp$ and
$\vartheta=0$. Under the \emph{stationary start} they have the law $\widetilde\Pp$ with density
$\varrho_1/\mu$ with respect to $\Pp$, and given the innovations, $\vartheta$ is uniform on
$[0,\varrho_1)$. In both cases put
\begin{equation}\label{flow-process}
 \mathcal A(t)=\mathcal A_0(t+\vartheta)-\mathcal A_0(\vartheta),\qquad
 \mathcal K(t)=\max\{k\ge0:\mathcal T_k\le t+\vartheta\}\qquad(t\ge0).
\end{equation}
Thus $\mathcal K(t)$ counts the excursions completed in the time interval $(0,t]$, and
$t-\mu\mathcal K(t)$ measures the deviation of the clock from its mean. For maps the
durations are integers, the paths are linear between integer times, and under the
stationary start $\vartheta$ is instead uniform on $\{0,\ldots,\varrho_1-1\}$. \Cref{transfer}
holds for both choices of $\vartheta$. For the flows below, the stationary start produces
the invariant law.

\begin{theorem}\label{transfer}
Suppose that $\E\mathcal C_0(\varrho_0)=0$ and $\E(\varrho_0^\star)^p<\infty$, and that the
physical dependence measure $\delta_{j,p}(Z)$ of $(Z_i)$ satisfies
$\sum_j|j|^{u_p}\delta_{j,p}(Z)<\infty$. Let $\Sigma_Z$ be the long-run covariance matrix of
$(Z_i)$ and $\Sigma_{\mathcal C}$ its upper left $d\times d$ block. For either starting law,
some extension of the probability space of the innovations and $\vartheta$ carries a
standard $(d+1)$-dimensional Brownian motion $B$ such that
\begin{equation}\label{transfer-bound}
 \sup_{0\le t\le n}\Bigl\|\bigl(\mathcal A(t),\,t-\mu\mathcal K(t)\bigr)
 -(\Sigma_Z/\mu)^{1/2}B(t)\Bigr\|=o(n^{1/p})\qquad\text{almost surely}.
\end{equation}
In particular, some extension carries a standard $d$-dimensional Brownian motion $B'$ with
\[
 \sup_{0\le t\le n}\bigl\|\mathcal A(t)-(\Sigma_{\mathcal C}/\mu)^{1/2}B'(t)\bigr\|=o(n^{1/p})
 \qquad\text{almost surely}.
\]
\end{theorem}

The matrix $\Sigma_Z$ may be singular, for instance when the durations are constant, and
\cref{general} is applied in dimension $d+1$ in exactly this generality. The hypotheses
concern the excursion sequence, and the dependence between individual observation times
may decay much more slowly. The exponent $u_p$ cannot be lowered. Indeed, let
$\varrho_i=1$ and $\mathcal C_i(u)=uX_i$ for the process $X$ of \cref{optimal}(a). Then
$\Theta_{k,p}(Z)=\Theta_{k,p}(X)=O(k^{-\chi})$ for a given $\chi<u_p$, so
$\sum_j|j|^{\chi'}\delta_{j,p}(Z)<\infty$ for every $\chi'<\chi$. Since
$\|\mathcal A(k)-S_k\|\le2\sup|X_0|$ under either start, the conclusion of \cref{transfer}
fails under every coupling. The proof in \cref{sec:transfer-proof}
matches the excursion ends with first-passage times of a Brownian motion with drift.

Many hyperbolic maps are coded by towers over a two-sided sequence of iid letters. Let
$(a_i)_{i\in\mathbb Z}$ be iid with values in a countable set $\mathbb A$, and let
$h\colon\mathbb A\to\{1,2,\ldots\}$ satisfy $\E h(a_0)<\infty$. For sequences
$x=(x_i)_{i\in\mathbb Z}$ in $\mathbb A^{\mathbb Z}$ let $\sigma$ be the left shift and
$\Delta=\{(x,l):0\le l<h(x_0)\}$. The tower map $f$ sends $(x,l)$ to $(x,l+1)$ if
$l+1<h(x_0)$ and to $(\sigma x,0)$ otherwise. It preserves the probability $P_\Delta$ under
which $x$ has density $h(x_0)/\E h(a_0)$ with respect to the law of $(a_i)$ and, given $x$,
the level $l$ is uniform. For $i\in\mathbb Z$ the points $(\sigma^ix,l)$, $0\le l<h(x_i)$,
form the $i$th column. Points on different levels are at distance one, and $(x,l)$ and
$(y,l)$ are at distance $\xi^{s(x,y)}$, where $0<\xi<1$ and $s(x,y)=\min\{|i|:x_i\ne y_i\}$.

A map $T\colon M\to M$ of a metric space with an invariant probability $\nu$ is
\emph{modelled by a two-sided tower} if there is a map $\pi$, defined $P_\Delta$-almost
everywhere on $\Delta$ with values in $M$ and Lipschitz on its domain, such that
$T\circ\pi=\pi\circ f$ and $\pi_*P_\Delta=\nu$. By~\cite[Theorem~2.4]{CunyDedeckerKorepanovMerlevede2024}, the nonuniformly hyperbolic maps
of~\cite[Section~2.1.1]{CunyDedeckerKorepanovMerlevede2024} are modelled in this way, and
finite or exponential moments of their return times carry over to $h$. Examples treated
there include Bunimovich flowers and intermittent baker's maps, whose return times have
polynomial tails.

\begin{corollary}\label{flows-cor}
Let $T\colon M\to M$ be modelled by a two-sided tower, and suppose that
$\E h(a_0)^p<\infty$.
\begin{enumerate}[label=\textup{(\alph*)}]
\item Let $g\colon M\to\R^d$ be H\"older continuous with $\int g\,d\nu=0$, and put
$S_n=\sum_{k=0}^{n-1}g\circ T^k$. Some extension of $(M,\nu)$ carries a standard Brownian
motion $B$ such that
\[
 \max_{k\le n}\|S_k-\Sigma_*^{1/2}B(k)\|=o(n^{1/p})\qquad\text{almost surely},
\]
where $\Sigma_*$ is the covariance matrix of the Gaussian limit of $S_n/\sqrt n$.
\item Let $r\colon M\to[r_-,r_+]$ be H\"older continuous, where $0<r_-\le r_+<\infty$, let
$\Phi_t$ be the suspension flow under $r$ on $M^r=\{(y,u):y\in M,\ 0\le u<r(y)\}$ with its
invariant probability $\nu^r$, and let $J\colon M^r\to\R^d$ be bounded and measurable with
$\int J\,d\nu^r=0$ and $y\mapsto\int_0^{r(y)}J(y,u)\,du$ H\"older continuous. For
$\mathcal A(t)=\int_0^tJ\circ\Phi_s\,ds$, some extension of $(M^r,\nu^r)$ carries a standard
Brownian motion $B$ such that
\[
 \sup_{0\le t\le n}\|\mathcal A(t)-\Sigma_*^{1/2}B(t)\|=o(n^{1/p})\qquad\text{almost surely},
\]
where $\Sigma_*$ is the covariance matrix of the Gaussian limit of $\mathcal A(t)/\sqrt t$.
\end{enumerate}
If $\E e^{ch(a_0)}<\infty$ for some $c>0$, then both conclusions hold with $o(n^\epsilon)$
for every $\epsilon>0$, with a Brownian motion that may depend on $\epsilon$.
\end{corollary}

\begin{remark}\label{rem:flows}
(a) The exponent $1/p$ in \cref{flows-cor}(a) cannot be lowered, even for bounded
Lipschitz observables. On the tower itself, let $\Pp\{h(a_0)=k\}$ be proportional to
$k^{-p-1}(\log(k+1))^{-2}$, and let the observable equal an independent symmetric sign on
each column. Then, for every $\gamma<1/p$, the error is not $O(n^\gamma)$ almost surely under
any coupling (\cref{sec:flows-cor-proof}). The return-time moment, and not the regularity of
the observable, determines the attainable power.

(b) For real-valued H\"older observables, Cuny, Dedecker, Korepanov and
Merlev\`ede~\cite{CunyDedeckerKorepanovMerlevede2024} obtained rates expressed through the
tails of the return time, Melbourne and T\"or\"ok~\cite{MelbourneTorok2004} transferred
almost sure invariance principles from maps to suspension flows, and Melbourne and
Nicol~\cite{MelbourneNicol2009} treated vector-valued observables with larger errors.
\Cref{flows-cor} gives vector-valued counterparts with the rate $o(n^{1/p})$, and with
exponential tails it yields the rate of \cref{dynamics} also for suspension flows.
\end{remark}

Consider the planar periodic Lorentz gas with finite horizon. The scatterers are the
translates by $\mathbb Z^2$ of finitely many compact convex sets whose boundaries are $C^3$
curves of positive curvature, all translates are pairwise disjoint, and the free paths
between scatterers have bounded length. A particle moves with unit speed between the
scatterers and is reflected elastically at their boundaries. Let $\mu_{\rm L}$ be the
normalized Liouville measure on the phase space of positions modulo $\mathbb Z^2$ and unit
velocities, and let $q(t)\in\R^2$ be the position at time $t$, lifted to the plane. Under
$\mu_{\rm L}$ the displacement $(q(t)-q(0))/\sqrt t$ converges in law to a centered Gaussian
vector~\cite{BunimovichSinai1981,BunimovichSinaiChernov1991}, whose covariance matrix we
denote by $D$, the diffusion matrix of the gas.

\begin{theorem}\label{lorentz}
For every $\epsilon>0$ some extension of the phase space with the measure $\mu_{\rm L}$
carries a standard planar Brownian motion $B$, which may depend on $\epsilon$, such that
\[
 \sup_{0\le s\le t}\|q(s)-q(0)-D^{1/2}B(s)\|=o(t^\epsilon)\qquad\text{almost surely}.
\]
\end{theorem}

Melbourne and Nicol~\cite{MelbourneNicol2009} obtained the error $O(t^{7/15+\epsilon})$ for
this model, so \cref{lorentz} lowers the best exponent known to us from $7/15$ to every
positive number. In particular, results on the increments of Brownian motion over windows
of length $t^\beta$, such as those in~\cite{CsorgoRevesz1981}, transfer to the particle for
every $\beta>0$, whereas the bound $O(t^{7/15+\epsilon})$ gives them only for $\beta>14/15$.
The free flight time is discontinuous at tangential collisions, so \cref{flows-cor}(b)
does not apply directly. The proof in \cref{sec:lorentz-proof} codes the collision map by a two-sided tower
and controls the free flights near tangential collisions. In the infinite-horizon Lorentz
gas the displacement is superdiffusive and is not covered.

\subsection{Linear processes}\label{sec:linear-results}
\Cref{general,optimal} determine the critical exponent for general stationary shifts. We
now ask whether linear structure lowers it. For causal linear processes the answer
depends on the rank of the long-run covariance, and the error scales attainable by one
Brownian path can be described completely.

\begin{assumption}[Linear filter]\label{A:linear}
The process is
\begin{equation}\label{lin:proc}
 X_i=\sum_{j\ge0}A_j\varepsilon_{i-j},\qquad
 A_j\in\R^{d\times m},\qquad A=\sum_{j\ge0} A_j ,
\end{equation}
where the innovations $\varepsilon_i\in\R^m$ are centered, iid and have covariance $I_m$,
and there are constants $\chi>0$, $\tau\ge0$ and $C_A<\infty$ such that
\begin{equation}\label{lin:ass}
 \bar A_v=\sum_{j>v}\|A_j\|\le C_A(1+v)^{-\chi}\ell(v)^{-\tau},\qquad v\ge0 .
\end{equation}
\end{assumption}

Under \cref{A:linear}, $\Sigma=AA^\top$, and for $q\ge2$ with $\varepsilon_0\in L^q$ and an
independent copy $\varepsilon_0^*$ of $\varepsilon_0$,
\[
 \sqrt2\,\bar A_v\le \Theta_{v+1,q}\le\|\varepsilon_0-\varepsilon_0^*\|_q\,\bar A_v ,
\]
since $\|A_j(\varepsilon_0-\varepsilon_0^*)\|_2=\sqrt2\|A_j\|_F$. Hence \eqref{lin:ass} is the
analogue of \cref{A:decay} for linear processes. We write $A_{>v}=\sum_{j>v}A_j$ for the
signed tails. The proofs of the upper bounds use the causal form of \eqref{lin:proc}, for
instance in \eqref{lin:sync-id} and in \cref{lin:transfer-lemma}. The counterexamples
below are causal, so the lower bounds also apply to classes of two-sided filters.

\begin{definition}\label{def:classes}
Fix $\chi>0$ and $\tau\ge0$. Let $\mathcal L^{\rm G}_{\succ0}$ and $\mathcal L^{\rm G}$ be
the classes of processes satisfying \cref{A:linear} with standard Gaussian innovations
and with $\Sigma\succ0$ or with $\Sigma$ of arbitrary rank, respectively, where $m$ and
$C_A$ may vary within each class. Let $\mathcal L^p_{\succ0}$ and $\mathcal L^p$ be defined
in the same way, with centered iid innovations of covariance $I_m$ and finite $p$th
moment. A class \emph{admits} a deterministic sequence $(h_n)$ of positive numbers if
every member of the class has a coupling with $R_n=o_{\as}(h_n)$, where the coupling may
depend on the process and on $(h_n)$.
\end{definition}

\begin{theorem}[Exact thresholds]\label{lin:cor}
Let $\chi>0$ and $\tau\ge0$, and consider the classes of \cref{def:classes}.
\begin{enumerate}[label=\textup{(\alph*)}]
\item $\mathcal L^p_{\succ0}$ admits $(n^{1/p})$ if and only if
\begin{equation}\label{lin:cond-full}
 \chi>\chi_*(p),\qquad\text{or}\qquad\chi=\chi_*(p)\ \text{ and }\ \tau>1/(p+2).
\end{equation}
\item $\mathcal L^p$ admits $(n^{1/p})$ if and only if
\begin{equation}\label{lin:cond-any}
 \chi>u_p,\qquad\text{or}\qquad\chi=u_p\ \text{ and }\ \tau>0.
\end{equation}
\end{enumerate}
If \eqref{lin:cond-full} or \eqref{lin:cond-any} fails, then $\mathcal L^p_{\succ0}$ or
$\mathcal L^p$, respectively, contains a Gaussian process with
$\limsup_nR_n/n^{1/p}=\infty$ almost surely under every coupling.
\end{theorem}

On the polynomial scale, part~(b) agrees with \cref{general,optimal}, and the null
direction of \cref{optimal}(b) is the only obstruction. At the critical exponent, however,
linear processes need only a logarithmic gain $\tau>0$, whereas \eqref{weighted} amounts to
$\tau>1$ for these classes. Part~(a) shows that a nonsingular covariance lowers the
critical exponent to $\chi_*(p)$. The following Gaussian process gives the lower bounds for
the nonsingular classes. Its first coordinate has positive, regularly decaying
coefficients, so that the variance deficit $L\Sigma_{11}-\Var(S_L^{(1)})$ is as large as
\eqref{lin:ass} allows.

\begin{example}\label{shp:ex}
Fix $0<\chi<1/2$ and $\tau\ge0$. Let $\varepsilon_i$ be iid $N(0,I_d)$ and put
\[
 a_j=(1+j)^{-1-\chi}\ell(j)^{-\tau},\qquad
 Y_i=\sum_{j\ge0}a_j\varepsilon^{(1)}_{i-j},\qquad
 X_i=(Y_i,\varepsilon_i^{(2)},\ldots,\varepsilon_i^{(d)})^\top .
\]
Then $\bar A_v\asymp v^{-\chi}\ell(v)^{-\tau}$ for $v\ge1$, and
$\Sigma=\operatorname{diag}(\sigma^2,I_{d-1})$ with $\sigma=\sum_j a_j$. Since the
coefficients decrease, the autocovariance $\gamma(k)=\sum_{j\ge0}a_ja_{j+k}$ of $Y$
satisfies $a_k\le\gamma(k)\le\sigma a_k$ for $k\ge0$.
\end{example}

\begin{corollary}[Linear versus nonlinear processes]\label{lin:nonlin}
Let \eqref{lin:cond-full} hold and $\chi<u_p$. Then $\mathcal L^p_{\succ0}$ admits
$(n^{1/p})$, whereas some bounded stationary shift in $\R^d$ with $\Sigma\succ0$ satisfies
\cref{A:decay} with the same $\chi$ and $\limsup_nR_n/n^{1/p}=\infty$ almost surely under
every coupling.
\end{corollary}

\Cref{lin:nonlin} follows from \cref{lin:cor}(a) and \cref{optimal}(a).

\begin{remark}[Two mechanisms]\label{rem:mechanism}
The interval $(\chi_*(p),u_p)$ has length $(p-2)/[p(p+2)]$, so the separation in
\cref{lin:nonlin} is small in size but differs in mechanism. A linear Gaussian process can
fail only through its covariance structure, and the lower bound in \cref{lin:cor}(a)
detects the variance deficit through quadratic variations. Under \cref{A:decay} with
$0<\chi<1$, \eqref{cov-bound} gives
\begin{align*}
 \|L\Sigma-\Var(S_L)\|
 &\le\sum_{k\in\mathbb Z}\min(|k|,L)\,\|\Cov(X_0,X_k)\|\\
 &\le2\Theta_{0,p}\sum_{m\in\mathbb Z}\min(|m|,L)\,\delta_{m,p}\le CL^{1-\chi},
\end{align*}
where we used
\[
 \min(|k|,L)\le\min(|j|,L)+\min(|k-j|,L),\qquad
 \sum_m\min(|m|,L)\delta_{m,p}=\sum_{t=1}^L\Theta_{t,p}.
\]
With $\tau=0$ and $0<\chi<1/2$,
the process of \cref{shp:ex} attains this order. Hence an argument based on the variance
deficit alone cannot give a lower threshold above $\chi_*(p)$ for nonsingular covariances.
The process in \cref{optimal}(a) fails instead through rare but persistent activations
of a nonlinear response, which the maxima over long intervals detect
(\cref{sec:obstruction}).
\end{remark}

For $0<\chi<1/2$, \cref{lin:cor} is the case $h_n=n^{1/p}$ of a criterion for arbitrary
error scales. For such $\chi$ and a deterministic sequence $(h_n)$ of positive numbers put
\begin{gather}
 \alpha=\tfrac12-\chi,\qquad
 \zeta=(1+2\chi)^{-1},\qquad
 \rho=\alpha\zeta=\zeta-\tfrac12,\qquad
 s_L=L^{-\chi}\ell(L)^{-\tau},\label{lin:exponents}\\
 \underline h_r=\min_{2^r\le n<2^{r+1}}h_n,\qquad
 f_r=2^{r\rho}r^{-2\zeta\tau},\qquad
 t_r=2^{r\alpha}r^{-\tau}\qquad(r\ge1).\label{lin:scales}
\end{gather}
The tests involve $\underline h_r$ because $R_n$ is nondecreasing, so a small value of
$h_n$ anywhere in a dyadic interval constrains the error up to the beginning of that
interval.

\begin{theorem}[Error scales for one path]\label{lin:series}
Let $0<\chi<1/2$ and $\tau\ge0$, consider the classes of \cref{def:classes}, and let
$(h_n)$ be a deterministic sequence of positive numbers.
\begin{enumerate}[label=\textup{(\alph*)}]
\item $\mathcal L^{\rm G}_{\succ0}$ admits $(h_n)$ if and only if
\begin{equation}\label{lin:full}
 \sum_{r\ge1}(f_r/\underline h_r)^{1/\rho}<\infty .
\end{equation}
If the series diverges, some process in $\mathcal L^{\rm G}_{\succ0}$ satisfies
$\limsup_nR_n/h_n=\infty$ almost surely under every coupling.
\item $\mathcal L^{\rm G}$ admits $(h_n)$ if and only if
\begin{equation}\label{lin:any}
 \sum_{r\ge1}\exp\{-c(\underline h_r/t_r)^2\}<\infty
 \qquad\text{for every }c>0 .
\end{equation}
If \eqref{lin:any} fails, some process in $\mathcal L^{\rm G}$ with a null direction
satisfies, under every coupling, $\limsup_nR_n/h_n>0$ almost surely, and
$\limsup_nR_n/h_n=\infty$ if the series diverges for every $c>0$.
\item $\mathcal L^p_{\succ0}$ admits $(h_n)$ if and only if \eqref{lin:full} holds and
\begin{equation}\label{lin:moment}
 \liminf_{n\to\infty} h_n/n^{1/p}>0 ,
\end{equation}
and $\mathcal L^p$ admits $(h_n)$ if and only if \eqref{lin:any} and \eqref{lin:moment}
hold.
\end{enumerate}
\end{theorem}

For nondecreasing $(h_n)$, the series in \eqref{lin:full} converges if and only if
\[
 \sum_{n\ge2}h_n^{-1/\rho}\ell(n)^{-2\zeta\tau/\rho}<\infty .
\]
The process of \cref{shp:ex} also shows that, already for a Gaussian process, a rate
attainable at each fixed horizon can fail along a single path.

\begin{corollary}[Fixed horizons and one path]\label{separation}
Let $\chi=\chi_*(p)$ and $0<\tau\le1/(p+2)$, and let $X$ be the process of
\cref{shp:ex}, which belongs to $\mathcal L^{\rm G}_{\succ0}$.
\begin{enumerate}[label=\textup{(\alph*)}]
\item There are couplings, one for each $n$, such that
$\Pp\{R_n>\epsilon n^{1/p}\}\to0$ as $n\to\infty$ for every $\epsilon>0$.
\item Every coupling with a single Brownian motion satisfies
\[
 \limsup_{n\to\infty}R_n/n^{1/p}=\infty\qquad\text{almost surely}.
\]
\end{enumerate}
\end{corollary}

\begin{remark}\label{rem:linear}
(a) The proof of \cref{lin:series} identifies two scales. At a fixed horizon and a fixed
quantile, the optimal order of the error over $\mathcal L^{\rm G}_{\succ0}$ is
$n^\rho\ell(n)^{-2\zeta\tau}$ (\cref{lin:horizon}), and \eqref{lin:full} measures the cost
of attaining this order at all horizons with one path. Driving the process and the
Brownian motion by the same innovations gives the larger error $O_{\Pp}(\sqrt n\,s_n)$
(\cref{lin:sync-lemma}), which governs the classes with a null direction. In mean square,
by contrast, the synchronous coupling is optimal up to constants. For the process of
\cref{shp:ex}, the infimum of $\|R_n\|_2$ over all couplings is of order
$n^\alpha\ell(n)^{-\tau}$. The upper bound follows by integrating \eqref{lin:sync-tail}. For
the lower bound, the reverse triangle inequality at time $n$ and the variance deficit
$\Delta_n=n\sigma^2-\Var(S_n^{(1)})\asymp ns_n$ of \eqref{shp:deficit} give
\[
 \|R_n\|_2\ge\sigma\sqrt n-(n\sigma^2-\Delta_n)^{1/2}\asymp n^\alpha\ell(n)^{-\tau}.
\]

(b) The thresholds of \cref{lin:cor} are guarantees over classes. For an individual filter,
cancellation in the signed tails can give the rate $o(n^{1/p})$ below these thresholds. If
the series $A=\sum_jA_j$ converges and $\sum_{j\ge0}\|A_{>j}\|^2<\infty$, then for centered
iid innovations with any covariance $\Gamma$ and a finite $p$th moment there is a coupling
with
\begin{equation}\label{lin:signed}
 \max_{k\le n}\|S_k-(A\Gamma A^\top)^{1/2}B(k)\|=o_{\as}(n^{1/p}).
\end{equation}
The bound \eqref{lin:signed} is proved at the end of \cref{lin:sync} and is a rectangular
version of a sufficient
condition in~\cite[Proposition~2]{Wu2007}. For \cref{shp:ex} with $\tau=0$,
condition~(21) in~\cite[Proposition~2]{Wu2007} with $q=p$ holds precisely for $\chi>u_p$,
and the discussion of sharpness in~\cite[Remark~3.3]{LiuLin2009} concerns that condition.
The smaller threshold $\chi_*(p)$ results from optimizing over all couplings. Strong
approximations for linear processes with long memory, whose coefficients are not summable,
were studied in~\cite{WangLinGulati2003}.
\end{remark}

\section{Memory layers and truncation at the critical exponent}\label{bands}
\Cref{bands,transport,proof-general} prove \cref{general}, the upper bound in
\cref{uniform} and \cref{uniform-tails,path-laws,dynamics}. Throughout these sections \cref{A:shift} holds and we write $u=u_p$.
Constants may depend on $d$, on $p$, on the parameters fixed in \cref{scales} and on the
weight sequence introduced there, but not on the time indices.

The construction follows the ideas sketched in \cref{intro} and works on the dyadic
stretches $(2^r,2^{r+1}]$ of length $n=2^r$ with the normalization $a=n^{1/p}$. This section
provides the parameters, the memory layers and the truncation functionals, and
\cref{local} defines the local paths of blocks, which are merged in
\cref{transport,proof-general}.

\subsection{Parameters and weights}\label{scales}
We fix exponents
\begin{equation}\label{parameters}
 0<\beta_0<\frac2p<\beta_1<1,\qquad \frac{\beta_1}2-\beta_0u<\frac1p ,
\end{equation}
which is possible by taking $\beta_0$ and $\beta_1$ close to $2/p$, since $u>0$. We then
fix $q>p$ so large that
\begin{equation}\label{parameters-q}
 \frac{\beta_0}2+\frac{1-\beta_0}q<\frac1p,\qquad
 \frac{\beta_1}2-\beta_0u+\frac{1-\beta_1}q<\frac1p,\qquad
 \frac q2\Bigl(\frac{\beta_1}2-\frac1p\Bigr)>u .
\end{equation}
Only the clipped cell sums are required to have $q$th moments, and no moment of $X_0$
beyond the $p$th is used.

Fix $0<\omega<\min\{u,1/p-1/q\}$. For $h\in\mathcal D$ put
\[
 v_1=1+\|X_0\|_p+\Theta_{0,p},\qquad v_h=h^u\Theta_{h/2,p}\quad(h\ge2),\qquad
 w_{2^j}=\sum_{i\ge0}2^{-\omega|j-i|}v_{2^i}.
\]
Under \eqref{weighted} the sequence $(v_h)$ is summable over $\mathcal D$, and hence so is
$(w_h)$. Moreover $v_h\le w_h$, $w_h\ge h^{-\omega}$, and
$w_h\le w_m\max\{h/m,m/h\}^\omega$ for $h,m\in\mathcal D$. Consequently, for every
$s>\omega$,
\begin{equation}\label{weights}
 \sum_{h\le m}(h/m)^sw_h+\sum_{h>m}(m/h)^sw_h\le C_sw_m ,
\end{equation}
where the sums run over $\mathcal D$. Since $\Theta_{H,p}\le\Theta_{H/2,p}$, we also have
$\Theta_{h/2,p}\le h^{-u}w_h$ and $\Theta_{H,p}\le H^{-u}w_H$ for $h,H\ge2$.

\subsection{Memory layers}\label{layers-sec}
For $h\in\mathcal D$ let $P_{i,h}$ be the conditional mean of $X_i$ given the
innovations within distance $h-1$ of $i$, and let $D_{i,h}$ be the increment of these
conditional means from radius $h/2$ to radius $h$,
\[
 \begin{aligned}
 P_{i,h}&=\E[X_i\mid\varepsilon_{i-h+1},\ldots,\varepsilon_{i+h-1}]
                      &&(h\in\mathcal D),\\
 D_{i,1}&=P_{i,1},\qquad D_{i,h}=P_{i,h}-P_{i,h/2}
                      &&(h\in\mathcal D,\ h>1).
 \end{aligned}
\]
By martingale convergence, $X_i=\sum_{h\in\mathcal D}D_{i,h}$ in $L^p$. The size of the
layer $D_{\cdot,h}$ is governed by the physical dependence coefficients at the offsets
$h/2\le|j|<h$ that are added at this layer. Orthogonal projections do not increase
$\delta_{j,p}$, so the following lemma also applies to every orthogonal projection of the
process.

\begin{lemma}\label{layers}
Let \cref{A:shift} hold. For $s\in\mathbb Z$, $l\ge1$ and $h,H\in\mathcal D$ with $H\ge2$,
\begin{align}
 \left\|\max_{1\le k\le l}\left\|\sum_{i=s+1}^{s+k}D_{i,h}\right\|\right\|_p
 &\le C_p\sqrt l\,\bar\Theta_h,\label{layer}\\
 \left\|\max_{1\le k\le l}\left\|\sum_{i=s+1}^{s+k}(X_i-P_{i,H})\right\|\right\|_p
 &\le C_p\sqrt l\,\Theta_{H,p},\label{mem}
\end{align}
where $\bar\Theta_1=\|X_0\|_p$ and $\bar\Theta_h=\Theta_{h/2,p}$ for $h\ge2$.
\end{lemma}

\begin{proof}
We enlarge the conditioning window one coordinate at a time, each time adding an
endpoint of the current window, in the same order at every site $i$. Consider a step at
which the innovation $\varepsilon_{i-j}$ is added. Let $\mathcal H_i$ be the
$\sigma$-field of the enlarged window, and let $X_i'$ be obtained from $X_i$ by replacing
$\varepsilon_{i-j}$ with an independent copy. Integrating out the new coordinate gives the
previous conditional mean, so the conditional mean changes at this step by
$d_i=\E[X_i-X_i'\mid\mathcal H_i]$, and $\|d_i\|_p\le\delta_{j,p}$.

If the step adds a left endpoint, then $d_i$ is measurable with respect to
$\sigma(\varepsilon_t:t\ge i-j)$ and has conditional mean zero given
$\sigma(\varepsilon_t:t>i-j)$, so the variables $d_i$ form a sequence of reverse
martingale differences. If the step adds a right endpoint, the analogous filtration is
$\sigma(\varepsilon_t:t\le i-j)$, and the differences are forward martingale
differences. In both cases Burkholder's inequality~\cite{Burkholder1973} and Doob's
inequality bound the $L^p$ norm of the largest partial sum, taken in the order of the
filtration, by $C_p(\sum_{i=s+1}^{s+l}\|d_i\|_p^2)^{1/2}\le C_p\sqrt l\,\delta_{j,p}$. In
the reverse case we write a prefix sum as the total sum minus a suffix sum. Adding these
bounds over the offsets $h/2\le|j|<h$ proves \eqref{layer} for $h\ge2$, and adding them
over all offsets $|j|\ge H$ proves \eqref{mem}, by martingale convergence. For $h=1$ the
vectors $P_{i,1}$ are centered and iid. Related maximal and moment inequalities can be
found in~\cite{PeligradUtevWu2007,LiuXiaoWu2013}.
\end{proof}

For the long-run covariance we use the projections onto the innovations. Let
$\mathcal F_j=\sigma(\varepsilon_i:i\le j)$ and
$\mathsf P_j=\E[\cdot\mid\mathcal F_j]-\E[\cdot\mid\mathcal F_{j-1}]$. Replacing
$\varepsilon_j$ shows that $\|\mathsf P_j X_i\|_p\le\delta_{i-j,p}$. Since the remote
past is trivial, martingale convergence gives $X_i=\sum_{j\in\mathbb Z}\mathsf P_j X_i$
in $L^p$, and the orthogonality of the projections yields
\begin{equation}\label{cov-bound}
 \|\Cov(X_0,X_k)\|\le\sum_{j\in\mathbb Z}\delta_{-j,p}\delta_{k-j,p}.
\end{equation}
The sum of the right-hand side over $k$ equals $\Theta_{0,p}^2$. Hence the covariance
series converges absolutely and $\Var(S_l)/l\to\Sigma$. Moving the common projection in
each covariance to time zero and summing, we obtain
\begin{equation}\label{proj}
 \Sigma=\E M_0M_0^\top,\qquad M_j=\sum_{i\in\mathbb Z}\mathsf P_j X_i .
\end{equation}
The vectors $M_j$ are stationary martingale differences. For every interval $B$ of
dyadic length $m$,
\begin{equation}\label{residual}
 \Bigl\|\sum_{i\in B}(X_i-M_i)\Bigr\|_p
 \le C_p\sum_{k\in\mathbb Z}\min(m,|k|)^{1/2}\delta_{k,p}
 \le Cm^{1/p}w_m .
\end{equation}
To see this, fix $k$. The terms $\mathsf P_jX_{j+k}$ are martingale differences with $L^p$
norms at most $\delta_{k,p}$, and in the two sums they range over two index sets whose
symmetric difference has at most $2\min(m,|k|)$ elements. Burkholder's inequality gives
the first bound. The lags $h/2\le|k|<h$ contribute at most $C\min(m,h)^{1/2}h^{-u}w_h$, and
\eqref{weights} with $s=1/p$ and $s=u$ gives the second bound.

\subsection{Truncation functionals}\label{truncation}
Let $Y=(Y_h)_{h\in\mathcal D}$ be nonnegative random variables with
$\|Y_h\|_p\le C_Yh^{1/p}w_h$. For dyadic $n$ and $a=n^{1/p}$ put, with all sums over
$h\in\mathcal D$,
\begin{equation}\label{functionals}
 \begin{aligned}
 \mathsf L_n(Y)&=\sum_h\Bigl(\frac nh\Bigr)^{1/q}\frac{\|Y_h\wedge(aw_h)\|_q}a,\qquad
 \mathsf Q_n(Y)=\sum_h\Bigl(\frac nh\Bigr)^{1/2}\frac{\|Y_h\ind_{\{Y_h>aw_h\}}\|_2}a,\\
 \mathsf J_n(Y)&=\sum_h\frac nh\,\frac{\E[Y_h\ind_{\{Y_h>aw_h\}}]}a .
 \end{aligned}
\end{equation}
We write $\mathsf f_{n,h}(Y)$ for the summand of $\mathsf L_n(Y)$. With sequence norms over
dyadic $n$,
\begin{equation}\label{functionals-sum}
 \|\mathsf L(Y)\|_{\ell^q}+\|\mathsf Q(Y)\|_{\ell^2}+\|\mathsf J(Y)\|_{\ell^1}
 \le C_{p,q}(C_Y^p+C_Y^{p/q}+C_Y^{p/2})\sum_hw_h<\infty .
\end{equation}
For $x\ge0$ and $w>0$, splitting the geometric grid $a=2^{r/p}$ at $a=x/w$ gives
\begin{gather*}
 \sum_{n\in\mathcal D}a^{p-q}(x\wedge aw)^q\le C_{p,q}x^pw^{q-p},\\
 \sum_{n\in\mathcal D}a^{p-s}x^s\ind_{\{x>aw\}}\le C_px^pw^{s-p}\qquad(s=1,2).
\end{gather*}
Take $x=Y_h$ and $w=w_h$, integrate and divide by $h$. For instance,
$\sum_n\mathsf f_{n,h}(Y)^q\le C_{p,q}h^{-1}w_h^{q-p}\E Y_h^p\le C_{p,q}C_Y^pw_h^q$. The
same computation bounds the squared summands of $\mathsf Q_n$ and the summands of
$\mathsf J_n$, and Minkowski's inequality in the index $n$ proves \eqref{functionals-sum}.
In particular $\mathsf L_n(Y)$, $\mathsf Q_n(Y)$ and $\mathsf J_n(Y)$ are bounded and tend to
zero as $n\to\infty$.

The functionals control maxima of many copies. For $h\le n$ let $Y_{h,1},Y_{h,2},\ldots$ be
at most $3n/h$ random variables, each distributed as $Y_h$, with arbitrary dependence.
Then for every $t>0$,
\begin{equation}\label{maxima}
 \Pp\Bigl\{\sum_{h\le n}\max_iY_{h,i}>ta\Bigr\}\le C_q\bigl\{t^{-q}\mathsf L_n(Y)^q
 +t^{-1}\mathsf J_n(Y)\bigr\}.
\end{equation}
Indeed, the sum of the clipped maxima $\max_i(Y_{h,i}\wedge aw_h)$ divided by $a$ has $L^q$
norm at most $3\mathsf L_n(Y)$, since the $q$th power of a maximum is bounded by the sum of
the $q$th powers. The sum over $h$ and $i$ of the discarded parts
$Y_{h,i}\ind_{\{Y_{h,i}>aw_h\}}$ divided by $a$ has expectation at most $3\mathsf J_n(Y)$.

\subsection{Local paths}\label{local}
For a cell $I=(ih,(i+1)h]\cap\mathbb Z$ of length $h\in\mathcal D$ put
\[
 U_I=\sum_{i\in I}D_{i,h},\qquad
 W_I=\max_{k\in I}\Bigl\|\sum_{i\in I,\,i\le k}D_{i,h}\Bigr\|,
\]
and
\[
 I^+=\{\min I-h+1,\ldots,\max I+h-1\}.
\]
The variables $U_I$ and $W_I$ depend only on the innovations with indices in $I^+$, and
cells of the same length whose indices differ by at least three have disjoint windows.
By stationarity the law of $W_I$ depends only on $h$, and we write $W_h$ for a variable
with this law. By \eqref{layer} and the bounds of \cref{scales},
$\|W_h\|_p\le C_ph^{1/p}w_h$.

The following moment bound is used for several families of cell variables.

\begin{lemma}\label{cellsums}
Let $s\ge2$ and $h\in\mathcal D$, and let $(V_I)$ be centered random vectors indexed by
a set of $N$ cells of length $h$, such that each $V_I$ is a function of the innovations
with indices in $I^+$. Then
\[
 \Bigl\|\max_{k}\Bigl\|\sum_{I:\,\max I\le k}V_I\Bigr\|\Bigr\|_s
 \le C_s\Bigl\{N^{1/2}\max_I\|V_I\|_2+N^{1/s}\max_I\|V_I\|_s\Bigr\}.
\]
\end{lemma}

\begin{proof}
Split the cells into three residue classes of their indices modulo three. Within each
class the vectors $V_I$ are independent, so Doob's inequality and Rosenthal's inequality~\cite{Rosenthal1970}, applied coordinatewise, bound the maximal partial sum of each class
by the right-hand side.
\end{proof}

From now until the end of \cref{proof-general} we fix a stretch of length $n=2^r$ and
put $a=n^{1/p}$. Let $\mathrm{cl}_y$ denote the radial projection of $\R^d$ onto the closed
ball of radius $y$, and put
\[
 \widetilde U_I=\mathrm{cl}_{aw_h}(U_I)-\E\,\mathrm{cl}_{aw_h}(U_I)\qquad(|I|=h).
\]
A \emph{block} is an interval $B$ of consecutive integers of dyadic length $m\le n$,
aligned with the dyadic grid of the stretch. Its \emph{local path} collects the clipped
cells of length at most $m$ whose windows lie in $B$ and which have been completed,
\begin{equation}\label{localpath}
 T_B(k)=\sum_{h\le m}\ \sum_{|I|=h,\ I^+\subseteq B,\ \max I\le\min B+k-1}\widetilde U_I
 \quad(0\le k\le m),\quad T_B=T_B(m).
\end{equation}
Disjoint blocks have independent local paths, and blocks of the same length have local
paths with the same law. Put $T_B^*=\max_{k\le m}\|T_B(k)\|$. For blocks $b\le m$, both
dyadic, let $C_{B,b}(k)$ denote $T_B(k)$ minus the concatenation of the local paths of the
$m/b$ consecutive sub-blocks of length $b$, where completed sub-block totals are added.
Write $\mathsf L_n=\mathsf L_n(W)$ and similarly $\mathsf Q_n$, $\mathsf J_n$, and put
\[
 \eta_n=n^{-u}\mathsf Q_n,\qquad
 \Psi_n(b,m)=\sum_{h\le m}\min\{1,(h/b)^{1/q}\}\mathsf f_{n,h}(W).
\]

\begin{lemma}\label{local-lemma}
Suppose in addition that $\Sigma=I_d$. For blocks $b\le m\le n$,
\begin{align}
 \|T_B^*\|_q&\le C\bigl\{\sqrt m+a(m/n)^{1/q}\mathsf L_n\bigr\},\label{localmom}\\
 \|\Cov(T_B)/m-I_d\|&\le C\bigl(m^{-u}w_m+\eta_n\bigr),\label{localcov}\\
 \Bigl\|\max_{k\le m}\|C_{B,b}(k)\|\Bigr\|_q
   &\le C\bigl\{\sqrt m\,b^{-u}w_b+a(m/n)^{1/q}\Psi_n(b,m)\bigr\}.\label{localcross}
\end{align}
\end{lemma}

\begin{proof}
At a fixed scale $h$ we apply \cref{cellsums} to the cells that contribute, with
$\|\widetilde U_I\|_2\le2\|W_h\|_2\le Ch^{1/p}w_h$ and
$\|\widetilde U_I\|_q\le2\|W_h\wedge aw_h\|_q$. For \eqref{localmom} there are at most $m/h$
cells, and summation over $h\le m$ gives
$C\sqrt m\sum_hh^{-u}w_h+2a(m/n)^{1/q}\mathsf L_n$.

For \eqref{localcross}, the cells of length $h\le b$ that enter at the parent level are
those whose windows meet two sub-blocks, at most $Cm/b$ of them, and all cells of
length $b<h\le m$ enter, at most $m/h$ of them. The $L^2$ terms therefore sum to at most
\[
 C\sqrt{m/b}\sum_{h\le b}h^{1/p}w_h+C\sqrt m\sum_{h>b}h^{-u}w_h\le C\sqrt m\,b^{-u}w_b
\]
by \eqref{weights}, and substituting the two counts in the $q$th moment terms gives the
second term in \eqref{localcross}.

For \eqref{localcov} we bound the $L^2$ distance from $T_B$ to $\sum_{i\in B}M_i$. The
difference between $\sum_{i\in B}X_i$ and $\sum_{i\in B}M_i$ costs $Cm^{1/p}w_m$ by
\eqref{residual}. The layers beyond $m$ cost $C\sqrt m\,\Theta_{m,p}\le Cm^{1/p}w_m$ by
\eqref{mem}. At each scale at most a bounded number of cells near the endpoints of $B$
are omitted, and they cost $C\sum_{h\le m}h^{1/p}w_h\le Cm^{1/p}w_m$ by \eqref{weights}.
The centered clipping errors $U_I-\widetilde U_I$ are independent within the residue
classes, with $\|U_I-\widetilde U_I\|_2\le2\|W_h\ind_{\{W_h>aw_h\}}\|_2$, and they cost at
most $C\sqrt m\,a\,n^{-1/2}\mathsf Q_n=C\sqrt m\,\eta_n$. The martingale sum has covariance
$mI_d$, and the Cauchy--Schwarz inequality proves \eqref{localcov}.
\end{proof}

The local path of the whole stretch differs from the observed partial sums by terms that
are small in probability.

\begin{lemma}\label{local-observed}
Let $B$ be a stretch of length $n$ with left endpoint $l$. For $0<t\le1$,
\[
 \Pp\Bigl\{\max_{k\le n}\|S_{l+k}-S_l-T_B(k)\|>3ta\Bigr\}
 \le C\bigl\{t^{-p}w_n^p+t^{-q}\mathsf L_n^q+t^{-1}\mathsf J_n\bigr\}.
\]
Moreover the left-hand maximum has $L^p$ norm at most $Ca\sum_hw_h$.
\end{lemma}

\begin{proof}
The layers beyond $n$ cost $C\sqrt n\,\Theta_{n,p}\le Caw_n$ in maximal $L^p$ norm by
\eqref{mem}. The omitted cells near the two endpoints and the incomplete cell at each
scale in each prefix contribute at most a constant times $\sum_{h\le n}\max_IW_I$, where
the maximum runs over the at most $3n/h$ cells of length $h$ meeting $B$, and
\eqref{maxima} applies. Finally, since $\E U_I=0$, the clipping error of a cell satisfies
$\|U_I-\widetilde U_I\|\le W_I\ind_{\{W_I>aw_h\}}+\E[W_I\ind_{\{W_I>aw_h\}}]$, and the
sum of these errors over all cells has expectation at most $6a\mathsf J_n$. For the $L^p$
bound we use $\|\sum_{h}\max_IW_I\|_p\le\sum_h(3n/h)^{1/p}\|W_h\|_p\le Ca\sum_hw_h$, and,
within each residue class, Rosenthal's inequality for the sum of the nonnegative
variables $W_I\ind_{\{W_I>aw_h\}}$. Their means, second moments and $p$th moments are at
most $(aw_h)^{1-p}\E W_h^p$, $(aw_h)^{2-p}\E W_h^p$ and $\E W_h^p$, which gives the bound
$Caw_h$ at scale $h$.
\end{proof}

\begin{remark}[Single memory cutoffs]\label{rem:cutoff}
Constructions that discard the memory beyond a single cutoff $H=H_n$ and couple only the
sums over blocks of length $b\ge cH$ cannot reach below the exponent $(p-2)/4$, even for
Gaussian linear processes. Consider the scalar filter
$X_i=\sum_{j\ge0}(1+j)^{-1-\chi}\varepsilon_{i-j}$ with iid standard normal innovations, and
a coupling with the following three properties.
\begin{enumerate}[label=(\roman*)]
 \item The discarded part satisfies $\sum_{i=1}^n(X_i-P_{i,H})=o_{\Pp}(n^{1/p})$, where
 $P_{i,H}$ is defined as in \cref{layers-sec} for every integer $H$.
 \item On some block of even length $b\ge cH$ contained in $(0,n]$, the target
 $\Sigma^{1/2}B$ is a Brownian bridge given the data and its values at the endpoints of
 the block.
 \item The error satisfies $R_n=o_{\Pp}(n^{1/p})$.
\end{enumerate}
Property (i) is a feature of the construction and does not follow from (iii).

The midpoint of the bridge
minus the average of its endpoint values is centered normal with variance $\Sigma b/4$
given the data and the endpoints, while the same second difference of the approximation
errors is at most $2R_n$ in absolute value. Since a centered normal law gives the largest
mass to a symmetric interval, (ii) and (iii) force $b=o(n^{2/p})$, so that $H=o(n^{2/p})$
and $2H\le n/4$ for large $n$. The coefficient of each innovation at times $1,\ldots,\lfloor n/2\rfloor$ in the discarded sum is at least
$\sum_{H\le j\le2H}(1+j)^{-1-\chi}\ge cH^{-\chi}$, so (i) forces $n^{u}H^{-\chi}\to0$.
Together, $\chi>u/(2/p)=(p-2)/4$.
\end{remark}

\section{Gaussian transport}\label{transport}
This section provides the two couplings used when blocks are merged. We write
$\gamma_D$ for the standard Gaussian measure on $\R^D$ and $\mathsf W_q$ for the Wasserstein
distance of order $q$ with the Euclidean cost, that is, the infimum of the $L^q$ distance
over all couplings. We use the same symbol for the distance between the laws of two
random vectors.

\begin{lemma}\label{dens}
Let $q\ge2$ and let $f$ be a probability density with respect to $\gamma_D$. Then
\[
 \mathsf W_q(f\gamma_D,\gamma_D)\le\frac{\pi q}{2}\,\|f-1\|_{L^q(\gamma_D)} .
\]
\end{lemma}

\begin{proof}
Assume that the right-hand side is finite, put $g=f-1$ and let $P_tg(x)=\E g(e^{-t}x+
\sqrt{1-e^{-2t}}\,Z)$, $Z\sim\gamma_D$, be the Ornstein--Uhlenbeck semigroup. Gaussian
integration by parts in a unit direction $e$ and H\"older's inequality give
\begin{align*}
 |e\cdot\nabla P_tg(x)|&\le\frac{e^{-t}}{\sqrt{1-e^{-2t}}}\,
 (P_t|g|^q(x))^{1/q}\,\|e\cdot Z\|_{q/(q-1)}\\
 &\le\frac{e^{-t}}{\sqrt{1-e^{-2t}}}\,(P_t|g|^q(x))^{1/q},
\end{align*}
and the bound does not depend on $D$. Hence $v=\int_0^\infty\nabla P_tg\,dt$ satisfies
$\|v\|_{L^q(\gamma_D)}\le(\pi/2)\|g\|_{L^q(\gamma_D)}$, by the invariance of $\gamma_D$. Since
$\partial_tP_t$ is the Ornstein--Uhlenbeck generator applied to $P_t$, integration by parts
gives $\int\nabla\phi\cdot v\,d\gamma_D=\int\phi g\,d\gamma_D$ for smooth compactly
supported $\phi$. Thus the measures $\mu_s=(1+sg)\gamma_D$, $0\le s<1$, solve the continuity
equation with the velocity field $v/(1+sg)$, whose norm in $L^q(\mu_s)$ is at most
$(1-s)^{-1+1/q}\|v\|_{L^q(\gamma_D)}$. By~\cite[Theorem~8.3.1]{AmbrosioGigliSavare2008},
the metric derivative of $s\mapsto\mu_s$ in $\mathsf W_q$ is bounded by this norm, and
integration over $[0,s_1]$ gives $\mathsf W_q(\gamma_D,\mu_{s_1})\le q\|v\|_{L^q(\gamma_D)}$.
Letting $s_1\uparrow1$ and using the lower semicontinuity of $\mathsf W_q$ proves the
lemma.
\end{proof}

For a finite sequence $z=(z_1,\ldots,z_L)$ of vectors in $\R^d$ put
\[
 \mathsf H(z)=\max_{0\le k\le L}\Bigl\|\sum_{j\le k}z_j\Bigr\|,\qquad
 \mathsf g(z)=L^{-1/2}\sum_{j\le L}z_j ,
\]
where $\mathsf g$ uses the length of its argument, and write
$\operatorname{sym}A=(A+A^\top)/2$.

\begin{lemma}[Joining Gaussian paths]\label{join}
Let $q>2$ and let $K\ge8q$ be an integer. There is $\kappa_K>0$ such that the following
holds for every integer $m\ge1$ and every $\Delta>0$. Let $(Z_i,\xi_i)$, $1\le i\le K$,
be independent, where $Z_i$ consists of $m$ iid $N(0,I_d)$ vectors and $\xi_i$ is an
auxiliary random element, and let $D_i\in\R^d$ be a measurable function of $(Z_i,\xi_i)$
with $\E D_i=0$, $\|D_i\|\le\kappa_K$ and $\|D_i\|_q\le\Delta$. Put $G_i=\mathsf g(Z_i)$,
$Z=(Z_1,\ldots,Z_K)$ and $\mathcal A=\max_i\|\operatorname{sym}\E[G_iD_i^\top]\|$. On an
extension there is an array $Z'$ of $Km$ iid $N(0,I_d)$ vectors, constructed from
$(Z_i,\xi_i)_{i\le K}$ and independent uniform random variables, such that
\begin{align}
 \Bigl\|\sum_{i=1}^K(G_i+D_i)-\sqrt K\,\mathsf g(Z')\Bigr\|_q
   &\le C_{d,q}\bigl(\Delta+\sqrt K\,\mathcal A\bigr),\label{join-end}\\
 \|\mathsf H(Z'-Z)\|_q&\le C_{K,d,q}\sqrt m\,\Delta .\label{join-path}
\end{align}
The constant $C_{d,q}$ in \eqref{join-end} depends neither on $K$ nor on $m$.
\end{lemma}

\begin{proof}
\emph{Step 1 (Shifting one endpoint).} Put $D=\sum_{i<K}D_i$ and add $D/\sqrt m$ to every
increment of the last path, which gives an array $Z^+$ with $\mathsf H(Z^+-Z)=\sqrt m\,\|D\|$.
The last path is independent of $(Z_i,\xi_i)_{i<K}$. Under the product Gaussian measure
$\gamma$ on the array, the density of $Z^+$ is therefore
\[
 f(z)=\E\bigl[\exp\{\mathsf g(z_K)\cdot D-\|D\|^2/2\}\bigm|Z_i=z_i,\ i<K\bigr].
\]
We first impose $K\kappa_K\le1$, so that $\|D\|\le1$. Taylor's formula, the Gaussian
moments of $\mathsf g(z_K)$ and the independence of $z_K$ from $D$ give
\begin{equation}\label{join-taylor}
 \|f-1\|_{L^q(\gamma)}\le C_{K,d,q}\Delta,\qquad
 \|f-1-\E[G_K\cdot D\mid Z]\|_{L^q(\gamma)}\le C_{K,d,q}\kappa_K\Delta .
\end{equation}
Indeed, the remainder is at most $C\|D\|^2(1+\|G_K\|^2)e^{\|G_K\|+1}$, and
$\|\,\|D\|^2\|_q\le K\kappa_K\|D\|_q$. Conditional expectations refer to the unshifted array
unless stated otherwise.

\emph{Step 2 (The density of the total).} Put $W=\mathsf g(Z)=K^{-1/2}\sum_iG_i$ and
$r(w)=\E_\gamma[f(Z)\mid W=w]$, which is the density of $W^+=\mathsf g(Z^+)$ with respect to
$\gamma_d$. For $i<K$ put $U_i=(G_i+G_K)/\sqrt2$ and $F_i(U_i)=\E[G_K\cdot D_i\mid U_i]$. The
remaining $K-2$ endpoints are independent of $(U_i,G_K,D_i)$, so
\begin{gather*}
 \E[G_K\cdot D_i\mid W=w]=Q_{\sqrt{2/K}}F_i(w),\\
 Q_\rho F(w)=\E F\bigl(\rho w+\sqrt{1-\rho^2}\,Z_0\bigr),\quad Z_0\sim\gamma_d .
\end{gather*}

Since $G_K$ is independent of $D_i$ and $\E G_KG_K^\top=I_d$, we have
$\|F_i\|_2\le\|G_K\cdot D_i\|_2=\|D_i\|_2\le\Delta$. The Hermite projections of $F_i$ of
degree zero and one vanish, since $\E[G_K\cdot D_i]=0$ and $\E[U_i(G_K\cdot D_i)]
=\E D_i/\sqrt2=0$. Since $G_K$ is independent of $(G_i,D_i)$, has vanishing odd moments
and satisfies $\E G_KG_K^\top=I_d$, we have
$\E[(G_K\cdot D_i)(U_iU_i^\top-I_d)]=\operatorname{sym}\E[G_iD_i^\top]$. Hence the
projection of $F_i$ of degree two is the function
$y\mapsto\frac12(yy^\top-I_d):\operatorname{sym}\E[G_iD_i^\top]$, where $A:B=\tr(A^\top B)$,
and $Q_{\sqrt{2/K}}$ multiplies it by $2/K$. Hence the component of degree two of
$w\mapsto\E[G_K\cdot D_i\mid W=w]$ is $K^{-1}(ww^\top-I_d):\operatorname{sym}\E[G_iD_i^\top]$.

On Hermite degrees at least three,
\begin{equation}\label{join-hermite}
 \|Q_\rho F\|_{L^q(\gamma_d)}\le C_{d,q}\rho^3\|F\|_{L^2(\gamma_d)}\qquad
 (0\le\rho\le\rho_0),\qquad \rho_0=\frac1{2\sqrt q}.
\end{equation}
In fact the kernel of $Q_{\rho_0}$ relative to $\gamma_d$ has squared $L^2$ norm in its
second argument equal to $(1-\rho_0^4)^{-d/2}\exp\{\rho_0^2\|w\|^2/(1+\rho_0^2)\}$, by
completing the square, so $Q_{\rho_0}$ maps $L^2$ boundedly into $L^q$. Moreover $Q_s$
multiplies the Hermite component of degree $j$ by $s^j$. Writing $Q_\rho=Q_{\rho_0}Q_{\rho/\rho_0}$
and using orthogonality in $L^2$ proves \eqref{join-hermite}. The condition $K\ge8q$
gives $\sqrt{2/K}\le\rho_0$. Summing over $i<K$ and applying \eqref{join-taylor} yields
\[
 \|r-1\|_{L^q(\gamma_d)}\le C_{d,q}\bigl(K^{-1/2}\Delta+\mathcal A\bigr)
 +C_{K,d,q}\kappa_K\Delta .
\]
We choose $\kappa_K$ so small that the last coefficient is at most $K^{-1/2}$. By
\cref{dens}, $W^+$ can be coupled with $W'\sim\gamma_d$ such that
$\sqrt K\|W'-W^+\|_q\le C_{d,q}(\Delta+\sqrt K\mathcal A)$. Since
$\sqrt K\,W^+=\sum_{i\le K}G_i+\sum_{i<K}D_i$, adding the omitted $D_K$ costs at most
$\Delta$ in \eqref{join-end}. The error $D_K$ is the only child error left out of the shift.

\emph{Step 3 (Restoring the bridge).} Use orthogonal coordinates $(w,v)$ of the array,
where $w$ is the normalized total and $v\in\R^{d(Km-1)}$ collects the remaining
coordinates, and write $\gamma=\gamma_d\otimes\gamma_\perp$. Given $W^+=w$, the remaining
coordinates of $Z^+$ have density $f(w,\cdot)/r(w)$ with respect to $\gamma_\perp$. On the
set $\{r\ge1/2\}$ we couple them with $v'\sim\gamma_\perp$ by \cref{dens}, at an integrated
cost of $q$th order at most
\[
 C_q\int_{\{r\ge1/2\}}|f(w,v)-r(w)|^qr(w)^{1-q}\,d\gamma(w,v)\le C_q\|f-1\|_{L^q(\gamma)}^q .
\]

On the set $E=\{w:r(w)<1/2\}$ we draw $v'\sim\gamma_\perp$ independently. A Euclidean
displacement of the array changes $\mathsf H$ by at most $\sqrt{Km}$ times its norm. Let
$J(v)$ denote $\mathsf H$ of the array with coordinates $(0,v)$, divided by $\sqrt{Km}$.
Under $\gamma$, $J$ has bounded moments of every fixed order by Doob's inequality, and it is
independent of $w$. Put $b=\gamma_d(E)\le2^q\|r-1\|_q^q\le2^q\|f-1\|_q^q$. By H\"older's
inequality and this independence, the old coordinates on $E$ cost at most
\[
 \int_{E\times\R^{d(Km-1)}}J(v)^qf(w,v)\,d\gamma(w,v)\le C_{d,q}\bigl\{b+b^{1-1/q}\|f-1\|_q\bigr\}
 \le C_{d,q}\|f-1\|_q^q
\]
in normalized $q$th power, and the new coordinates cost at most $C_{d,q}b$. Since the
moments of $J$ are bounded uniformly in $Km$, these bounds contain no factor that grows with
the number of coordinates.

Conditionally on $W^+$, draw $W'$ independently of $v'$. Since $v'$ has the law
$\gamma_\perp$ given every value of $W^+$, the pair $(W',v')$ has the law $\gamma$, and the
inverse orthogonal transformation of $(W',v')$ is the required array $Z'$. Changing the
normalized total costs at most $\sqrt{Km}\|W'-W^+\|$ in $\mathsf H$. Combining the estimates
of the three steps with $\mathcal A\le\Delta$ proves \eqref{join-path}. All conditional
couplings can be chosen measurably by \cref{cond-coupling}(b), and sampling them
preserves the given variables $(Z_i,\xi_i)$.
\end{proof}

\section{Proof of Theorem~\ref{general} and the uniform upper bound}\label{proof-general}

\subsection{Reductions and the initial coupling}\label{initial}
Let $\Pi$ be the orthogonal projection onto $\ker\Sigma$. By \eqref{proj}, $\Pi M_j=0$
almost surely, so \eqref{residual} gives $\|\Pi S_h\|_p\le Ch^{1/p}w_h$ for $h\in\mathcal D$.
Every prefix of a stretch of length $n$ is a union of aligned dyadic intervals, at most
one of each length. Applying \eqref{maxima} to the norms of the projected increments over
these intervals, with $Y_h=\|\Pi S_h\|$, shows that
\begin{equation}\label{nullbound}
 \Pp\Bigl\{\max_{k\le n}\|\Pi(S_{l+k}-S_l)\|>ta\Bigr\}
 \le C_q\bigl\{t^{-q}\mathsf L_n(Y)^q+t^{-1}\mathsf J_n(Y)\bigr\}
\end{equation}
for a stretch with left endpoint $l$. If $\Sigma\ne0$, let the columns of $Q$ be an
orthonormal basis of the range of $\Sigma$ and $Q^\top\Sigma Q=\Lambda_+$. The process
$\Lambda_+^{-1/2}Q^\top X_i$ has long-run covariance $I$, and its dependence
coefficients are at most $\|\Lambda_+^{-1/2}\|$ times those of $X$. After enlarging all
weights by the factor $\max\{1,\|\Lambda_+^{-1/2}\|\}$ and relabelling the dimension, we may and do assume $\Sigma=I_d$
until the end of \cref{onepath}.

Recall \eqref{parameters} and \eqref{parameters-q}, and let $K$ be a power of two that will
be fixed in \cref{recursion}. For a stretch of length $n=2^r$ set
\[
 b=2^{\lfloor\beta_0r\rfloor},\qquad J=\lfloor(1-\beta_1)\log_Kn\rfloor,\qquad m_0=n/K^J .
\]
Thus $n^{\beta_1}\le m_0<Kn^{\beta_1}$ and $b\mid m_0$ for large $n$. Within a block of
length $m_0$ consider the $N=m_0/b$ independent local totals $T_{B_j}$ of its sub-blocks of
length $b$. By \eqref{localcov}, the eigenvalues of $\Lambda_b=\Cov(T_{B_1})/b$ lie in
$[1/2,2]$ for large $n$. We apply \cref{gz} with equal moments to the vectors $T_{B_j}$.
By \eqref{localmom},
\[
 \frac{(N\E\|T_{B_1}\|^q)^{2/q}}{Nb}\le C\bigl\{N^{2/q-1}+n^{2/p-2/q}m_0^{2/q-1}\mathsf L_n^2\bigr\},
\]
and the second term is at most $Cn^{-(\beta_1-2/p)-2(1-\beta_1)/q}$, a negative power of $N$
since $N\asymp n^{\beta_1-\beta_0}$. \Cref{gz} and \cref{cond-coupling}(a) therefore give
independent $G_j\sim N(0,I_d)$ such that
\[
 \E\max_{l\le N}\Bigl\|\sum_{j\le l}\bigl(T_{B_j}-\sqrt b\,\Lambda_b^{1/2}G_j\bigr)\Bigr\|^q
 \le CN\E\|T_{B_1}\|^q .
\]

Replacing $\sqrt b\,\Lambda_b^{1/2}G_j$ by $\sqrt b\,G_j$ costs at most
$C\sqrt{m_0}\|\Lambda_b-I_d\|$ in maximal $L^q$ norm. We fill the sub-blocks with
independent Gaussian bridges, conditionally on the totals $\sqrt b\,G_j$, and obtain a
standard Gaussian array $Z_B$ on the $m_0$ sites of the block. Within the sub-blocks the
Gaussian maxima cost at most $CN^{1/q}\sqrt b$ in $L^q$, and the data maxima cost at most
$N^{1/q}\|T_{B_1}^*\|_q$. Restoring the cells that straddle the cuts by \eqref{localcross},
with $\Psi_n(b,m_0)\le\mathsf L_n$, and using \eqref{localmom} and \eqref{localcov}, we
obtain
\begin{equation}\label{initial-error}
\begin{split}
 D_0&=\Bigl\|\max_{k\le m_0}\Bigl\|T_B(k)-\sum_{j\le k}Z_{B,j}\Bigr\|\Bigr\|_q\\
 &\le C\bigl\{N^{1/q}\sqrt b+a(m_0/n)^{1/q}\mathsf L_n+\sqrt{m_0}\,(b^{-u}w_b+\eta_n)\bigr\}.
\end{split}
\end{equation}
The first two conditions in \eqref{parameters-q} and the boundedness of $(w_h)$ give, for
some $c>0$,
\begin{equation}\label{initial-norm}
 \frac{(n/m_0)^{1/q}}a\,D_0\le C_K\{n^{-c}+\mathsf L_n+\mathsf Q_n\},
\end{equation}
where the term with $\eta_n$ becomes $(m_0/n)^{1/2-1/q}\mathsf Q_n$. The coupling is made
independently in every block of length $m_0$, using only the innovations of that block and
fresh randomization.

\subsection{Recursive endpoint estimates}\label{recursion}
For $m=m_0,Km_0,\ldots,n$ we construct a standard Gaussian array $Z_B$ for every block $B$ of
length $m$. At a given level the blocks, including their innovations and all auxiliary
variables, are independent and identically distributed. We maintain a decomposition
\begin{equation}\label{rec-dec}
 \begin{gathered}
 T_B-\sqrt m\,\mathsf g(Z_B)=e_B+r_B,\qquad \E e_B=\E r_B=0,\\
 d_m=\|e_B\|_q,\qquad \bar d_m=m^{-1/2}\|r_B\|_2 .
 \end{gathered}
\end{equation}
At $m_0$ we put $r_B=0$, so that $d_{m_0}\le D_0$. The second component records only the
losses from clipping the endpoint corrections. It remains small after summation over the
levels.

\emph{One merger.} Take $K$ consecutive children $B_1,\ldots,B_K$ of length $m$, write
$G_i=\mathsf g(Z_{B_i})$ and let $e_i,r_i$ be their components in \eqref{rec-dec}. For
$0<\kappa\le\kappa_K$ put
\[
 \bar e_i=\mathrm{cl}_{\kappa\sqrt m/2}(e_i)-\E\,\mathrm{cl}_{\kappa\sqrt m/2}(e_i),\qquad
 D_i=\bar e_i/\sqrt m .
\]
Then $\|D_i\|\le\kappa$ and $\|D_i\|_q\le2d_m/\sqrt m$, and restricting $\|e_i\|^2$ to the
event $\{\|e_i\|>\kappa\sqrt m/2\}$ gives
\begin{equation}\label{rec-clip}
 m^{-1/2}\|e_i-\bar e_i\|_2\le C_\kappa(d_m/\sqrt m)^{q/2}=:\tilde d_m .
\end{equation}

Let $\mathcal A_m=\|\operatorname{sym}\E[G_iD_i^\top]\|$. Comparing $G_i+D_i$ with
$T_{B_i}/\sqrt m$, whose $L^2$ distance is at most $\bar d_m+\tilde d_m$, and using
$\Cov(G_i+D_i)=I_d+2\operatorname{sym}\E[G_iD_i^\top]+\E[D_iD_i^\top]$,
$\E\|D_i\|^2\le\kappa\|D_i\|_q$ and \eqref{localcov}, we get
\begin{equation}\label{rec-cov}
 \mathcal A_m\le C\bigl\{m^{-u}w_m+\eta_n+\bar d_m+\tilde d_m+\kappa d_m/\sqrt m\bigr\},
\end{equation}
where $C$ does not depend on $\kappa$. Only the symmetric part is controlled, which is
exactly the matrix occurring in \cref{join}. That lemma, applied with $\Delta=2d_m/\sqrt m$,
gives the parent array $Z_B=Z'$. Let $C_B(k)=C_{B,m}(k)$ be the contribution of the cells
that enter at this merger, and define
\[
 r_B=\sum_{i=1}^K(r_i+e_i-\bar e_i),\qquad
 e_B=C_B(Km)+\sqrt m\Bigl\{\sum_{i=1}^K(G_i+D_i)-\sqrt K\,\mathsf g(Z_B)\Bigr\}.
\]
Both components are centered and their sum is exactly $T_B-\sqrt{Km}\,\mathsf g(Z_B)$. By
independence across children and \eqref{rec-clip},
\begin{equation}\label{rec-r}
 \bar d_{Km}\le\bar d_m+\tilde d_m .
\end{equation}

The parent coupling uses only the children of the parent and fresh randomness, which
preserves independence between different parents. The new cells may depend on all child
couplings inside their parent. By \eqref{localcross},
\begin{equation}\label{rec-new}
 \Bigl\|\max_{k\le Km}\|C_B(k)\|\Bigr\|_q\le C_K\psi_m,\qquad
 \psi_m=m^{1/p}w_m+a(m/n)^{1/q}\Psi_n(m,Km).
\end{equation}
Using \eqref{join-end} and \eqref{rec-cov}, we obtain, for a constant $C_*$ that does not
depend on $K$,
\begin{equation}\label{rec-d}
 d_{Km}\le C_*d_m+C_K\bigl\{\psi_m+\sqrt m\,(\eta_n+\bar d_m+\tilde d_m)\bigr\}.
\end{equation}
The order of the choices is as follows. Before the last term of \eqref{rec-cov} is
absorbed, the coefficient of $d_m$ is $2C_{d,q}+C'_{K,d,q}\kappa$, where $C_{d,q}$ is the
constant in \eqref{join-end}, and \cref{join} remains valid when $\kappa_K$ is decreased.
Put $C_*=2C_{d,q}+1$, choose $K\ge8q$ a power of two with $C_*K^{-1/q}<1/2$, and then
choose $\kappa\le\kappa_K$ with $C'_{K,d,q}\kappa\le1$. All parameters are now fixed
independently of $n$.

\emph{Summing the levels.} For the child lengths $m=m_0,Km_0,\ldots,n/K$, and for $m=n$,
put
\[
 x_m=\frac{(n/m)^{1/q}d_m}a,\qquad s_m=(m/n)^{1/2-1/q},
\]
and
\[
 y_m=\frac{(n/m)^{1/q}\psi_m}a=(m/n)^{1/p-1/q}w_m+\Psi_n(m,Km).
\]
The first term of $y_m$ sums over the levels to at most $Cw_n$ by \eqref{weights}. In the
second, interchanging the sums, the coefficient of $\mathsf f_{n,h}(W)$ is at most
$\sum_{m<n,\,Km\ge h}\min\{1,(h/m)^{1/q}\}\le C_K$, since only a bounded number of levels
satisfy $h/K\le m<h$ and the terms decrease geometrically for $m\ge h$. Hence
\begin{equation}\label{rec-sums}
 \sum_{m<n}y_m\le C_K(w_n+\mathsf L_n),\qquad\sum_{m<n}s_m\le C_K .
\end{equation}
Dividing \eqref{rec-d} by $a(Km/n)^{1/q}$ and using $C_*K^{-1/q}<1/2$ and
$n^u\eta_n=\mathsf Q_n$ gives
\begin{equation}\label{rec-x}
 x_{Km}\le\tfrac12x_m+C_K\bigl\{y_m+s_m\bigl(\mathsf Q_n+n^u(\bar d_m+\tilde d_m)\bigr)\bigr\}.
\end{equation}
Suppose that $x_l\le\Xi$ for all constructed levels $l\le m$, for some $\Xi\ge1$. Then
$d_l\le\Xi a$, and \eqref{rec-r} and \eqref{rec-clip} give
\begin{equation}\label{rec-small}
 \begin{aligned}
 n^u(\bar d_m+\tilde d_m)&\le C_K\Xi^{q/2}n^u\sum_{m_0\le l\le m}(a/\sqrt l)^{q/2}\\
 &\le C_K\Xi^{q/2}n^{u-(\beta_1/2-1/p)q/2}\le C_K\Xi^{q/2}n^{-c}
 \end{aligned}
\end{equation}
by the last condition in \eqref{parameters-q}, since the sum runs over the constructed
levels and has geometric ratio $K^{-q/4}$.

For a fixed law, \eqref{functionals-sum} and \eqref{initial-norm} give $x_{m_0}\to0$, and
$\sup_{m_0\le m<n}y_m\to0$ as $n\to\infty$. By \eqref{rec-x} and \eqref{rec-small} with
$\Xi=1$, the additive term in \eqref{rec-x} is at most $1/2$ for large $n$, so $x_m\le1$ at
all levels by induction. Summing \eqref{rec-x} over the levels yields
\begin{equation}\label{rec-total}
 \sum_mx_m\le C_K\bigl\{n^{-c}+w_n+\mathsf L_n+\mathsf Q_n\bigr\},\qquad
 \sum_mn^u\bar d_m\le C_Kn^{-c'}
\end{equation}
for some $c'>0$, where the number of levels, which is $O(\log n)$, is absorbed in the
second estimate.

\subsection{All prefixes and one Brownian motion}\label{onepath}
For each constructed block $B$ put
\[
 E_B=\max_{0\le k\le|B|}\Bigl\|T_B(k)-\sum_{j\le k}Z_{B,j}\Bigr\| .
\]
At a merger let $Z$ be the concatenated child array. A prefix consists of completed children
and at most one incomplete child. Therefore, pathwise,
\begin{equation}\label{prefix-rec}
 \begin{gathered}
 E_B\le\max_{i\le K}E_{B_i}+V_B+R_B,\qquad R_B=\sum_{i\le K}\|r_i\|,\\
 V_B=\sum_{i\le K}\|e_i\|+\max_{k}\|C_B(k)\|+\mathsf H(Z_B-Z).
 \end{gathered}
\end{equation}
By \eqref{join-path} and \eqref{rec-new}, $\|V_B\|_q\le C_K(d_m+\psi_m)$, and
$\|R_B\|_2\le K\sqrt m\,\bar d_m$. The coefficient of the maximum in \eqref{prefix-rec} is
exactly one, so the larger constant in \eqref{join-path} is harmless.

Iterating \eqref{prefix-rec} up to the block of length $n$ bounds its error by
$\mathcal V+\mathcal R$, where $\mathcal V$ is the maximal initial error plus the sum over
the levels of the maxima of $V_B$, and $\mathcal R$ is the corresponding sum for $R_B$. Taking maxima over the $n/(Km)$ parents at each
level and applying \eqref{initial-norm}, \eqref{rec-sums} and \eqref{rec-total}, we obtain
\begin{equation}\label{shell}
 a^{-1}\|\mathcal V\|_q\le C_K\bigl\{n^{-c}+w_n+\mathsf L_n+\mathsf Q_n\bigr\},\qquad
 a^{-1}\|\mathcal R\|_2\le C_Kn^{-c'} .
\end{equation}

\begin{proof}[Proof of \cref{general}]
We apply the construction on every stretch $(2^r,2^{r+1}]$ with $r$ large, with independent
auxiliary randomization. Only innovations of the stretch enter \eqref{localpath}, so the
Gaussian arrays of different stretches are independent. Together with independent
standard Gaussian vectors on the finite initial segment, they form an iid standard
Gaussian sequence, which serves as the increments of $B$ as in \cref{setting}. Although
the observations use innovations outside the stretch, the probability bounds below hold
on the original space and require no independence between the errors.

By \eqref{shell}, \cref{local-observed} and \eqref{nullbound}, for every fixed $t>0$ the
probability that the error on the stretch of length $n=2^r$, measured from its left
endpoint and including the component in $\ker\Sigma$, exceeds $ta$ is at most
\[
 C_t\bigl\{n^{-c}+w_n^p+(w_n+\mathsf L_n+\mathsf Q_n)^q+\mathsf L_n^q+\mathsf J_n\bigr\},
\]
with the functionals of $W$ and of $(\|\Pi S_h\|)_h$. This bound is summable over dyadic $n$ by
\eqref{functionals-sum}. By the Borel--Cantelli lemma, applied at each positive rational
$t$, the error relative to the start of each stretch is $o(2^{r/p})$ almost surely,
uniformly over its prefixes. Since $\sum_{s\le r}o(2^{s/p})=o(2^{r/p})$, the same sequence of
Gaussian increments works for all times. Undoing the whitening on the range of $\Sigma$ and
adjoining an independent Brownian motion on $\ker\Sigma$ proves the theorem.
\end{proof}

\subsection{Uniform upper bound}\label{sec:uniform-upper}
Let $\mathcal P$ satisfy \cref{A:class} with $\chi>u$, and choose $\omega<\chi-u$ in
addition to the conditions in \cref{scales}. Then
$v_h\le C_\Theta2^\chi h^{u-\chi}$ for $h\ge2$ and $1\le v_1\le1+M+C_\Theta$. Splitting the
sum that defines $w_{2^j}$ at $i=j$ and using $\omega<\chi-u$, we obtain
\begin{equation}\label{uniform-weights}
 h^{-\omega}\le w_h\le C_wh^{-\omega}\qquad(h\in\mathcal D),
\end{equation}
with $C_w$ depending only on $p,\chi,M,C_\Theta,\lambda$ and $\omega$, also after the
enlargement in \cref{initial}. The whitening maps have norms
bounded in terms of $\lambda$ and the convolution bound \eqref{cov-bound}. For each
$P\in\mathcal P$ we use the coupling constructed above, carried out in each of the finitely
many possible ranks, and all constants below depend only on $d,p,\chi,M,C_\Theta,\lambda$.
We write $\Pp$ and $\E$ for $\Pp_P$ and $\E_P$.

\emph{Step 1 (Uniform estimates on each stretch).} By \eqref{functionals-sum},
$\mathsf L_n$, $\mathsf Q_n$ and $\mathsf J_n$ are bounded uniformly in $n$ and $P$, and so
are the terms $y_m$ by \eqref{uniform-weights}. Hence there is a constant $\Xi\ge1$ such
that the right-hand side of \eqref{initial-norm} is at most $\Xi$ and
$C_K(y_m+\mathsf Q_n)\le\Xi/4$, for all $n$, all levels and all $P$. We then choose $n_1$ so
large that $C_K^2\Xi^{q/2}n^{-c}\le\Xi/4$ for $n\ge n_1$ and that the thresholds for
$b\mid m_0$, for the eigenvalues of $\Lambda_b$ and for \cref{gz} are passed. These
thresholds depend only on the constants of the class, and $x_{m_0}\le\Xi$ for $n\ge n_1$.

By \eqref{rec-x} and \eqref{rec-small}, the induction in \cref{recursion} closes with
$\Xi$ in place of $1$ for all $n\ge n_1$. Thus \eqref{rec-total} and \eqref{shell} hold
uniformly for $n\ge n_1$. At time $1$ and on the finitely many stretches with $2^r<n_1$ we
use independent standard Gaussian increments. We write $E_{-1}$ for the error at time $1$,
whose $L^p$ norm is bounded by a constant, and sums over $j\le r$ below include $j=-1$.

For the stretch error $E_r$, measured from the left endpoint of the stretch of length $n=2^r$ and including the component in $\ker\Sigma$,
the components of \eqref{shell} and \cref{local-observed} give, for $n\ge n_1$ and
$0<t\le1$,
\begin{equation}\label{uniform-shell}
 \Pp\{E_r>Cta\}\le Ct^{-q}\varphi_n,\qquad
 \varphi_n=n^{-c}+w_n^p+\mathsf L_n^q+\mathsf Q_n^2+\mathsf J_n ,
\end{equation}
with the functionals of $W$ and of the kernel increments. Moreover $\E E_r\le C2^{r/p}$ for
all $r$. For $n\ge n_1$ this follows from the $L^p$ bound in \cref{local-observed} and from
\eqref{shell}. For $2^r<n_1$, summing \eqref{layer} over $h$ and applying Doob's inequality
to the Gaussian partial sums give $\|E_r\|_p\le C2^{r/2}\le Cn_1^u2^{r/p}$.

\emph{Step 2 (Truncation functionals and uniform integrability).} Let
\[
 \phi_y(x)=x^p\min\{1,(x/y)^{q-p}\},\qquad\text{so that}\qquad
 \bar{\mathcal U}_q(y)=\sup_P\E_P\phi_y(\|X_0\|).
\]
For dyadic $N$ we claim
\begin{equation}\label{uniform-tail}
 \sum_{n\ge N}\varphi_n\le C\bigl\{N^{-c}+\bar{\mathcal U}_q(N^{1/p})^{\theta_0}\bigr\}
\end{equation}
for some $\theta_0>0$. The terms $n^{-c}$ and $w_n^p$ are handled by
\eqref{uniform-weights}. The splitting of the geometric grid used for
\eqref{functionals-sum}, now restricted to $n\ge N$, gives
\[
 \sum_{n\ge N}\mathsf f_{n,h}^q\le Ch^{-1}w_h^{q-p}\E\phi_{w_hN^{1/p}}(Y_h),
\]
and analogous bounds for $\mathsf Q_n$ and $\mathsf J_n$ with $w_h^{2-p}$ and $w_h^{1-p}$ in
place of $w_h^{q-p}$. For large $h$ we bound $\phi_y(x)\le x^p$ and use
$\E Y_h^p\le Chw_h^p$, which gives terms of order $w_h^q$, $w_h^2$ and $w_h$. For small $h$
we use that $Y_h$ is bounded by a sum of at most $2h$ conditional expectations of the
norms of single observations, since
\[
 \|D_{i,h}\|\le\E[\|X_i\|\mid\varepsilon_{i-h+1},\ldots,\varepsilon_{i+h-1}]
 +\E[\|X_i\|\mid\varepsilon_{i-h/2+1},\ldots,\varepsilon_{i+h/2-1}]
\]
and $\|\Pi S_h\|\le\sum_{i\le h}\|X_i\|$, for the whitened process up to the factor
$\lambda^{-1/2}$.

The function $\phi_y$ is comparable to the increasing convex function
\[
 \tilde\phi_y(x)=p\int_0^xs^{p-1}\min\{1,(s/y)^{q-p}\}\,ds ,
\]
and $\phi_y(cx)\le c^q\phi_y(x)$ for
$c\ge1$. Jensen's inequality, used twice, gives $\E\phi_y(Y_h)\le Ch^q\bar{\mathcal U}_q(y)$.
Moreover $\bar{\mathcal U}_q(y/L)\le L^{q-p}\bar{\mathcal U}_q(y)$ for $L\ge1$, and by
\eqref{uniform-weights} the powers of $w_h$ are bounded by powers of $h$. Splitting the
sums over $h$ at $h_0$ and choosing $h_0$ as a negative power of
$\bar{\mathcal U}_q(N^{1/p})$ proves \eqref{uniform-tail}.

\emph{Step 3 (Balancing).} Let $k_0=\lfloor\log_2n_0\rfloor$,
$\varpi=\bar{\mathcal U}_q(2^{k_0/p})$ and $r_*=k_0-j_0$ for an integer $0\le j_0\le k_0/2$. For
$n\ge n_0$ with $2^{r-1}<n\le2^r$, the error at time $n$ is at most $\sum_{j\le r}E_j$. By
Markov's inequality and Step 1,
\[
 \Pp\Bigl\{\sum_{j\le r_*}E_j>t2^{k_0/p}/3\Bigr\}\le Ct^{-1}2^{-j_0/p}.
\]
For the remaining stretches we apply \eqref{uniform-shell} at the levels $c_1t2^{j/p}$,
$j>r_*$, where $c_1>0$ is chosen so that these levels add up to at most
$t2^{(r-1)/p}/3$ through any $r$. By \eqref{uniform-tail} with $N=2^{r_*}$ and
$\bar{\mathcal U}_q(2^{r_*/p})\le2^{j_0(q-p)/p}\varpi$, for $k_0$ large,
\[
 \mathcal E(n_0,t)\le Ct^{-q}\bigl\{2^{-ck_0}+2^{-j_0/p}+2^{j_0(q-p)\theta_0/p}\varpi^{\theta_0}\bigr\}.
\]
For $0<\varpi<1$ we take $j_0=\min\{\lfloor k_0/2\rfloor,\lfloor\theta p\log_2(1/\varpi)\rfloor\}$
with $\theta=\theta_0/(1+(q-p)\theta_0)$, which balances the last two terms. For $\varpi=0$ we
take $j_0=\lfloor k_0/2\rfloor$, and for $\varpi\ge1$ or small $k_0$ we use
$\mathcal E(n_0,t)\le1$. Since $\varpi\le2^{(q-p)/p}\bar{\mathcal U}_q(n_0^{1/p})$, this proves
\eqref{uniform-bound}.

\emph{Larger normalizations.} For the upper bound in \eqref{slack} we note that, for
$n\ge n_1$, all components of $E_r$ except $\mathcal R$ have $L^p$ norms at most $Ca$. For
the component $\mathcal V$ this is \eqref{shell}, and for the comparison with the observed
sums it is the last statement of \cref{local-observed}. For the component in $\ker\Sigma$
it follows in the same way from $\|\Pi S_h\|_p\le Ch^{1/p}w_h$ and the summability of
$(w_h)$. The component $\mathcal R$ has $L^2$ norm at most $Can^{-c'}$, and for $2^r<n_1$
Step 1 gives $\|E_r\|_p\le Cn_1^u2^{r/p}$. Hence
$\Pp\{E_j>z2^{j/p}\}\le Cz^{-p}+Cz^{-2}2^{-2c'j}$ for $z\ge1$. For $2^{r-1}<n\le2^r$ we bound
$\Pp\{\sum_{j\le r}E_j>2^{(r-1)(1/p+\nu)}\}$ by the sum over $j\le r$ of these bounds at
$z=c2^{(r-j)/(2p)}2^{r\nu}$. The resulting sum is at most
$C2^{-rp\nu}+Cr2^{-2r\nu-r\min\{1/p,2c'\}}\le C2^{-rp\nu}$ for
$\nu\le\nu_0=\min\{1/p,2c'\}/(2p)$, and summation over $r\ge\log_2n_0$ proves the upper
bound in \eqref{slack}.

\emph{Path laws.} We prove \cref{path-laws}. By the preceding paragraph,
$E_j\le A_j+\mathcal R_j$ for every stretch, where $\|A_j\|_p\le C2^{j/p}$ uniformly in $P$,
$\|\mathcal R_j\|_2\le C2^{j/p}2^{-c'j}$ if $2^j\ge n_1$, and $\mathcal R_j=0$ otherwise. For
$2^{r-1}<n\le2^r$ we have $R_P(n)\le\sum_{j\le r}E_j$, so Minkowski's inequality gives
$\|R_P(n)\|_2\le Cn^{1/p}$ uniformly in $P$.

By Brownian scaling,
$G_{P,n}(s)=n^{-1/2}\Sigma_P^{1/2}B(ns)$ has the law of $G_P$. At the points $k/n$ the paths
$W_{P,n}$ and $G_{P,n}$ differ by at most $n^{-1/2}R_P(n)$. Between consecutive points the
difference is at most this amount plus $n^{-1/2}\|\Sigma_P\|^{1/2}$ times the largest of
$n$ independent maxima of Brownian bridges on unit intervals, and this largest maximum has
$L^2$ norm $O(\sqrt{\log(en)})$. Since $\|\Sigma_P\|$ is bounded by \eqref{cov-bound},
\[
 \mathsf W_2(W_{P,n},G_P)\le n^{-1/2}\bigl\{\|R_P(n)\|_2+C\sqrt{\log(en)}\bigr\}
 \le Cn^{-u_p}.
\]
If $\mathcal U(y)\to0$, then $\bar{\mathcal U}_q(y)\to0$, and \eqref{uniform-bound} gives
$\sup_P\Pp_P\{R_P(n)>tn^{1/p}\}\to0$ for every $t>0$. The variables
$(n^{-1/p}\sum_{j\le r}A_j)^2$ are uniformly integrable since they are bounded in $L^{p/2}$
with $p>2$, and $n^{-1/p}\|\sum_{j\le r}\mathcal R_j\|_2\to0$ uniformly. Since
$R_P(n)^2\le2(\sum_{j\le r}A_j)^2+2(\sum_{j\le r}\mathcal R_j)^2$, we obtain for every $t>0$
\begin{align*}
 \E_P\{n^{-1/p}R_P(n)\}^2&\le t^2+2\E_P\Bigl[\Bigl(n^{-1/p}\sum_{j\le r}A_j\Bigr)^2;
 R_P(n)>tn^{1/p}\Bigr]\\
 &\quad+2n^{-2/p}\Bigl\|\sum_{j\le r}\mathcal R_j\Bigr\|_2^2 ,
\end{align*}
and the right-hand side is at most $2t^2$ for large $n$, uniformly in $P$. This proves the
second statement.

\subsection{Uniform summability in place of a power gap}\label{sec:uniform-tails}
\begin{proof}[Proof of \cref{uniform-tails}]
Necessity uses only the common bounds on the moments and on $\Theta_{0,p}$, as shown in
\cref{sec:uniform-lower} (see \cref{rem:uniform}(b)). For sufficiency assume
$\mathcal U(y)\to0$ and choose $\omega$ as in \cref{scales}, without the restriction
$\omega<\chi-u$ of \cref{sec:uniform-upper}. We show that the probability of an exceptional
stretch is summable with uniformly vanishing tails.

For each law we use its own sequences $(v_h)$ and $(w_h)$ of \cref{scales}. For dyadic
$H\ge2$, interchanging the sums gives
\[
 \sum_{h\in\mathcal D,\,h\ge H}v_h\le C_p\sum_{|j|\ge H/2}|j|^{u}\delta_{j,p},
\]
which tends to zero uniformly in $P$ by \eqref{uniw}. Together with the bounds on
$\|X_0\|_p$ and $\Theta_{0,p}$, this also shows that $\sup_P\sum_hv_h<\infty$. Splitting the
convolution that defines $w_h$ into the terms with $l\ge\sqrt H$ and $l<\sqrt H$, we find
that the second group contributes at most $CH^{-\omega/2}\sum_lv_l$ to $\sum_{h\ge H}w_h$.
Thus
\[
 \sup_P\sum_{h\in\mathcal D}w_h<\infty,\qquad
 \lim_{H\to\infty}\sup_P\sum_{h\in\mathcal D,\,h\ge H}w_h=0 ,
\]
and $w_h\ge h^{-\omega}$. The enlargement of the weights for whitening in \cref{initial}
preserves these properties.

The constants of \cref{bands,transport,proof-general} depend on the weight sequence only
through $\sup_hw_h$, through $\sum_hw_h$ and through the inequality
\[
 w_h\le w_m\max\{h/m,m/h\}^\omega,
\]
which holds for every sequence defined in \cref{scales}.

Step~1 of \cref{sec:uniform-upper} therefore remains valid. Indeed, \eqref{functionals-sum}
uses only $\sup_P\sum_hw_h<\infty$, the terms $y_m$ are bounded because $w_m\le C$, the
covariance error in \eqref{localcov} is uniformly $O(m^{-u}+n^{-u})$ because $w_m\le C$ and
$\mathsf Q_n\le C$, and the bound $\|E_r\|_p\le C2^{r/2}$ for $2^r<n_1$ holds because
$\sum_h\bar\Theta_h\le\sum_hv_h$ is bounded uniformly in $P$. The choices of $\Xi$ and $n_1$ are therefore uniform.

In Step~2, before
the power bounds on $w_h$ are used, splitting the sums over $h$ at $h_0$ gives, for some
$A,\theta_1>0$,
\[
 \sup_P\sum_{n\ge N}\varphi_n(P)\le C\Bigl\{N^{-c}+h_0^A\bar{\mathcal U}_q(N^{1/p})^{\theta_1}
 +\sup_P\sum_{h>h_0}w_h\Bigr\}.
\]
Here the polynomial cost for $h\le h_0$ uses only $w_h\ge h^{-\omega}$ and $w_h\le C$, and
the terms with $h>h_0$, as well as the term $w_n^p$ of $\varphi_n$ when $N>h_0$, are
bounded by $C\sum_{h>h_0}w_h$. Letting $N\to\infty$ for fixed $h_0$ and then $h_0\to\infty$ gives
$\sup_P\sum_{n\ge N}\varphi_n(P)\to0$. With $k_0=\lfloor\log_2n_0\rfloor$ and a fixed integer
$j_0\ge1$, the estimate for the early stretches in Step~3 and \eqref{uniform-shell} give,
for $0<t\le1$,
\[
 \mathcal E(n_0,t)\le C_t\Bigl\{2^{-j_0/p}+\sup_P\sum_{j>k_0-j_0}\varphi_{2^j}(P)\Bigr\}
\]
for large $n_0$. Letting $n_0\to\infty$ and then $j_0\to\infty$ gives $\mathcal E(n_0,t)\to0$,
and since $\mathcal E(n_0,t)$ decreases in $t$, this holds for every $t>0$.
\end{proof}

\subsection{Dynamical systems}\label{sec:dynamics-proof}
\begin{proof}[Proof of \cref{dynamics}]
\emph{Step 1 (Nonuniformly expanding maps).} Let $T$ be nonuniformly expanding with
exponential tails. By~\cite[Theorem~3.4 and Lemma~4.3]{Korepanov2018}, $(M,T,\nu)$ is a
factor of a Markov Young tower $f\colon\Delta\to\Delta$ with an invariant probability
$P_\Delta$, through a Lipschitz map $\pi$ with $T\circ\pi=\pi\circ f$ and
$\pi_*P_\Delta=\nu$, and the tower can be chosen with geometrically distributed heights on
the multiples of some integer $N\ge1$. Since $\pi$ is Lipschitz, $v\circ\pi$ is H\"older on
$\Delta$.

Suppose first that $N=1$. In~\cite[Section~5.2]{Korepanov2018} a two-sided iid sequence
$(\xi_k)_{k\in\mathbb Z}$ and a measurable map $g$ are constructed such that
$X_k=(v\circ\pi\circ g)(\ldots,\xi_{k-1},\xi_k,\xi_{k+1},\ldots)$ is a stationary shift and
$(X_{k+1})_{k\ge0}$ has the law of $(v\circ T^k)_{k\ge0}$ under $\nu$. The proof of~\cite[Proposition~5.3]{Korepanov2018} uses only the H\"older continuity of $v\circ\pi$ and
applies without change to $\R^d$-valued observables. Korepanov's argument gives
$\delta_{\ell,p}\le C_p\theta_p^{|\ell|}$ for every $p>2$ and some $0<\theta_p<1$. Thus $X$ is
a bounded stationary shift that satisfies \eqref{weighted} for every $p>2$. The class
consisting of its law alone satisfies \cref{A:class} for every $\chi>0$, with $\lambda$ the
smallest positive eigenvalue of $\Sigma$ if $\Sigma\ne0$, and $\mathcal U(y)=0$ for large
$y$. The long-run covariance of $X$ is the matrix $\Sigma$ of \cref{dynamics}, and the
series converges absolutely by \eqref{cov-bound}.

\Cref{general} with $1/p<\epsilon$ and \cref{path-laws} give both conclusions for $X$,
together with $\E R(n)^2=o(n^{2/p})$ for every $p>2$. \Cref{cond-coupling}(a), applied with
the conditional law of $B$ given $(X_{k+1})_{k\ge0}$, transfers the coupling to an extension
of $(M,\nu)$.

\emph{Step 2 (Periodic towers).} Let $N>1$. Following~\cite[Section~5.4]{Korepanov2018}, let $\Delta_N$ be the union of the levels whose index is
divisible by $N$, let $P_N$ be the normalized restriction of $P_\Delta$ to $\Delta_N$, and
put $\pi_N(x,l)=(x,N\lfloor l/N\rfloor)$. Then $(\pi_N)_*P_\Delta=P_N$, and $f^N$ restricted
to $\Delta_N$ is an aperiodic Markov Young tower with geometric heights. The block
observable $w=\sum_{l<N}v\circ\pi\circ f^l$ is H\"older and centered on $\Delta_N$, so by
Step~1 the process $Y_k=w\circ f^{Nk}$ under $P_N$ has the law of a bounded stationary shift
with $\delta_{\ell,p}=O(\theta_p^{|\ell|})$. For $z\in\Delta$ at level index $l$, the point
$\pi_N(z)$ lies $l-N\lfloor l/N\rfloor<N$ steps below $z$ in its column, and therefore
\[
 \Bigl\|\sum_{k<n}v\circ\pi\circ f^k(z)-\sum_{k<\lfloor n/N\rfloor}Y_k(\pi_N(z))\Bigr\|
 \le3N\sup\|v\| .
\]

Dividing the covariance of $S_{mN}$ by $m$ shows that the long-run covariance of $Y$ is
$N\Sigma$. Couple $Y$ under $P_N$ with a standard Brownian motion $B'$ as in Step~1, and put
$B(t)=\sqrt N\,B'(t/N)$. Then $B$ is a standard Brownian motion with
$\Sigma^{1/2}B(Nm)=(N\Sigma)^{1/2}B'(m)$, and its oscillation over windows of length $N$ up
to time $n$ is $O(\sqrt{\log n})$ almost surely and in $L^2$. Hence both conclusions hold
for $(v\circ\pi\circ f^k)_{k\ge0}$ under $P_\Delta$, and \cref{cond-coupling}(a) transfers
them to $(M,\nu)$ as in Step~1.

\emph{Step 3 (Nonuniformly hyperbolic maps).} Let $T$ be nonuniformly hyperbolic with
exponential tails and uniform contraction along stable leaves. By~\cite[Remark~2.3]{Korepanov2018} and~\cite[Section~5]{KKM2018} there are a Young tower
$f\colon\Delta\to\Delta$ with a measure-preserving semiconjugacy $\pi_\Delta\colon\Delta\to M$,
its quotient $\bar f\colon\bar\Delta\to\bar\Delta$ along stable leaves with projection
$\bar\pi$, which is nonuniformly expanding with exponential tails, a H\"older observable
$\bar v$ on $\bar\Delta$ and a bounded function $\varphi$ on $\Delta$ with
$v\circ\pi_\Delta=\bar v\circ\bar\pi+\varphi\circ f-\varphi$. The process
$(v\circ T^k)_{k\ge0}$ under $\nu$ has the law of $(v\circ\pi_\Delta\circ f^k)_{k\ge0}$, and
subtracting the coboundary changes its partial sums by at most $2\sup\|\varphi\|$. Steps~1
and~2 apply to $\bar v$ on the quotient, and two applications of \cref{cond-coupling}(a), from
the quotient to $\Delta$ and from $\Delta$ to $M$, give both conclusions.
\end{proof}

\section{Lower bounds for stationary shifts}\label{lower}
This section proves \cref{optimal}, \cref{exact-cov,rates-exact}, the lower bound in
\cref{rem:rates-positive} and the lower bounds in \cref{uniform}. Except in
\cref{sec:rates-exact}, we continue to write $u=u_p$. All probability bounds below concern the law of the process and the law of the Brownian
motion separately, so they hold for every joint law of the two.

\subsection{A nonlinear obstruction}\label{sec:obstruction}
Let $0<\chi<u$ and fix numbers $\vartheta$ and $s$ with
\begin{equation}\label{obs-parameters}
 p\chi<\vartheta<s-1<p/2-1 ,
\end{equation}
which is possible precisely because $\chi<u$. At each integer time $i$ let the innovation
consist of a Rademacher variable $\eta_i$ and standard normal variables $\varepsilon_{i,h}$,
one for each $h\in\mathcal D$ with $h\ge4$, all independent and independent over time. This
is one iid sequence of random elements of the standard Borel space
$\{-1,1\}\times\R^{\mathbb N}$. Put
\[
 Z_{i,h}=h^{-1/2}\sum_{j=0}^{h-1}\varepsilon_{i-j,h},\qquad
 t_h=(2\vartheta\log h)^{1/2},\qquad g_h(x)=\min\{1,(x-t_h)_+\},
\]
and, with $c_h=h^{-1/2}(\log h)^3$,
\begin{equation}\label{obs-process}
 X_i=\eta_i+\sum_{h\in\mathcal D,\,h\ge4}c_h\bigl\{g_h(Z_{i,h})-\E g_h(Z_{i,h})\bigr\}.
\end{equation}
Since $\sum_hc_h<\infty$ over $\mathcal D$, the series converges uniformly, and $X$ is a
bounded, centered and causal stationary shift. Each layer is a function of one moving
average, and it is switched on only when the moving average exceeds the high level $t_h$.

\begin{proof}[Proof of \cref{optimal}\textup{(a)}]
\emph{Step 1 (Dependence and covariance).} Let $h\ge4$ and $0\le j<h$, and replace
$\varepsilon_{0,h}$ by an independent copy $\varepsilon_{0,h}'$ along the rotation
$\varepsilon_{0,h}\cos z+\varepsilon_{0,h}'\sin z$, $0\le z\le\pi/2$. Write $Z(z)$ for the
corresponding value of $Z_{j,h}$. At each $z$ the derivative of $Z(z)$ equals $h^{-1/2}$ times
a standard normal variable that is independent of $Z(z)$, and $Z(z)$ is standard normal. The
path $z\mapsto Z(z)$ meets the two kinks of $g_h$ at finitely many points, so the
fundamental theorem of calculus applies with $|g_h'|\le\ind_{\{x>t_h\}}$. Minkowski's
integral inequality gives, for a standard normal variable $N$,
\[
 \|g_h(Z_{j,h})-g_h(Z_{j,h}^*)\|_p\le\frac\pi2\,h^{-1/2}\|N\|_p\,\Pp(N>t_h)^{1/p}
 \le C_ph^{-1/2-\vartheta/p},
\]
and the layer is not affected for $j\ge h$. Replacing all coordinates at time zero and
using the triangle inequality, we obtain
\[
 \delta_{j,p}\le C\sum_{h>j}(\log h)^3h^{-1-\vartheta/p}\qquad(j\ge1).
\]
Interchanging the sums over $j\ge k$ and $h>j$ gives, for $k\ge1$,
\[
 \Theta_{k,p}\le C\sum_{h>k}(\log h)^3h^{-\vartheta/p}\le C'k^{-\chi},
\]
since $\vartheta/p>\chi$, so \cref{A:decay} holds.

The variable $\eta$ and the layers are mutually independent, so
\[
 \Cov(X_0,X_j)=\ind_{\{j=0\}}+\sum_hc_h^2\Cov\bigl(g_h(Z_{0,h}),g_h(Z_{j,h})\bigr).
\]
The pair
$(Z_{0,h},Z_{j,h})$ is Gaussian with standard marginals and correlation
$(1-|j|/h)_+\ge0$, so the Hermite expansion of $g_h$ shows that each covariance is
nonnegative. Hence $\Sigma\ge1$. Removing one layer leaves a process whose partial sums
over any interval of length $l$ have variance at most the variance of the full sum, which
is at most $l\Theta_{0,p}^2$ by \eqref{cov-bound}.

\emph{Step 2 (Long runs).} For $h\in\mathcal D$ put $n_h=\lfloor h^s\rfloor$ and
$l_h=\lfloor h/(\log h)^2\rfloor$. Consider the starts $j=h,3h,5h,\ldots$ with $j+l_h\le n_h$,
and at each start the event
\[
 Z_{j,h}>t_h+2,\qquad\max_{0\le r<l_h}|Z_{j+r,h}-Z_{j,h}|\le1 .
\]
For large $h$ the trials at a fixed scale use disjoint innovations. The first event has
probability $h^{-\vartheta-o(1)}$. Each difference $Z_{j+r,h}-Z_{j,h}$ is normal with variance
$2r/h\le2/(\log h)^2$, so the second event fails with probability at most
$2l_h\exp\{-(\log h)^2/4\}$, which is smaller than every negative power of $h$. There are at
least $h^{s-1}/3$ trials, so no trial succeeds with probability at most
$\exp(-h^{s-1-\vartheta-o(1)})$, which is summable over $\mathcal D$ by
\eqref{obs-parameters}. On a successful trial the layer $h$ is switched on throughout
$[j,j+l_h)$, and its centered contribution to $S_{j+l_h-1}-S_{j-1}$ is at least
$c_hl_h(1-\E g_h)\ge\tfrac14\sqrt h\log h$ for large $h$.

The first successful start is determined by the innovations of scale $h$, which are
independent of the remaining components of $X$. By Step 1 and Chebyshev's inequality,
these components cancel more than $\tfrac18\sqrt h\log h$ of the increment with probability
at most $Cl_h/(h\log^2h)\le C(\log h)^{-4}$, which is summable over $\mathcal D$. Hence the
event that $|S_{a+l_h}-S_a|\ge\tfrac18\sqrt h\log h$ for some $0\le a\le n_h-l_h$ fails with
summable probabilities. This event depends only on the law of $X$.

\emph{Step 3 (The Brownian motion).} For every standard Brownian motion, a union bound
over the integer starts gives, almost surely,
\[
 \max_{0\le a\le n_h-l_h}\sqrt\Sigma\,|B(a+l_h)-B(a)|=O\bigl(\sqrt{l_h\log n_h}\bigr)
 =o(\sqrt h\log h).
\]
Under every joint law both almost sure statements hold, and differencing the
approximation errors at the two endpoints of the long run yields
$R_{n_h}\ge c\sqrt h\log h$ eventually, almost surely. Since $s/p<1/2$ by
\eqref{obs-parameters}, this proves $R_{n_h}/n_h^{1/p}\to\infty$. The probability bounds do
not depend on the joint law, which gives the statement about the infimum. Adjoining to the
innovation at time $i$ variables $\eta_i^{(2)},\ldots,\eta_i^{(d)}$ that are iid Rademacher
in $i$ and independent of everything else, and using them as the coordinates
$2,\ldots,d$, gives a bounded stationary shift in $\R^d$ with
$\Sigma=\operatorname{diag}(\Sigma_{11},I_{d-1})\succ0$. The first coordinate of
$\Sigma^{1/2}B$ is $\Sigma_{11}^{1/2}$ times a standard Brownian motion, so the argument
applies to the first coordinate.
\end{proof}

\subsection{Exact Brownian covariances}\label{sec:exact-cov}
\begin{proof}[Proof of \cref{exact-cov}]
Let $\chi<u$, choose $\vartheta$ and $s$ as in \eqref{obs-parameters}, and let
$H_i=X_i-\eta_i$ be the nonlinear part of \eqref{obs-process}. The process $H$ is bounded,
centered, causal and independent of $(\eta_i)$. By Step~1 of the proof of \cref{optimal}(a),
$\delta_{j,p}(H)\le C(1+j)^{-1-\vartheta/p}\ell(j)^3$, so that
$\sum_{j\ge1}(1+j)^\chi\delta_{j,p}(H)<\infty$ since $\vartheta/p>\chi$.

\emph{Step 1 (Cancellation of the covariances).} Let $\gamma_k=\Cov(H_0,H_k)$ for $k\ge1$,
and for real sequences $b=(b_j)_{j\ge1}$ put $\|b\|_\chi=\sum_{j\ge1}(1+j)^\chi|b_j|$. By
\eqref{cov-bound} and causality, $|\gamma_k|\le\sum_{i\ge0}\delta_{i,p}(H)\delta_{i+k,p}(H)$,
hence $\|\gamma\|_\chi\le\Theta_{0,p}(H)\sum_{j\ge1}(1+j)^\chi\delta_{j,p}(H)<\infty$. For
$Q(b,b')_k=\sum_{j\ge1}b_jb'_{j+k}$ we have $\|Q(b,b')\|_\chi\le\|b\|_\chi\|b'\|_\chi$, since
$(1+k)^\chi\le(1+j+k)^\chi$. Choose $\alpha>0$ with $\alpha^2\|\gamma\|_\chi\le1/8$. The map
$b\mapsto-\alpha^2\gamma-Q(b,b)$ sends the closed ball of radius $1/4$ into itself and has
Lipschitz constant at most $1/2$ there, so it has a fixed point $b$. Put
\[
 Y_i=\eta_i+\sum_{j\ge1}b_j\eta_{i-j},\qquad
 U_i=\sigma^{-1}(\alpha H_i+Y_i),\qquad
 \sigma^2=\alpha^2\Var(H_0)+1+\sum_{j\ge1}b_j^2 .
\]
Then $U$ is a bounded, centered and causal stationary shift with variance one, and
\[
 \sigma^2\Cov(U_0,U_k)=\alpha^2\gamma_k+b_k+Q(b,b)_k=0\qquad(k\ge1).
\]
Moreover $\sigma\delta_{j,p}(U)\le\alpha\delta_{j,p}(H)+2|b_j|$ for $j\ge1$, so
$\sum_{j\ge1}j^\chi\delta_{j,p}(U)<\infty$. Let $\nu$ be the law of $U_0$.

\emph{Step 2 (Independent windows).} Write $U_i=F(\xi_i,\xi_{i-1},\ldots)$ with the
innovations $\xi_i=(\eta_i,(\varepsilon_{i,h})_h)$ of \cref{sec:obstruction}, and for a fixed
integer $m\ge1$ put $X_i=F(\xi_i,\xi_{i-m},\xi_{i-2m},\ldots)$. The subsequences of $X$ along
the $m$ residue classes modulo $m$ are independent copies of $U$. Hence every $m$
consecutive observations are independent with law $\nu$, distinct observations are
uncorrelated, and $\Cov(S_j,S_k)=\min(j,k)$. Moreover $\delta_{mj,p}(X)=\delta_{j,p}(U)$ and
$\delta_{r,p}(X)=0$ if $m$ does not divide $r$, so that
$\sum_rr^\chi\delta_{r,p}(X)=m^\chi\sum_jj^\chi\delta_{j,p}(U)<\infty$.

\emph{Step 3 (Long runs).} Consider the copy of $U$ along the multiples of $m$, and let
$l_h$ and $n_h$ be as in Step~2 of the proof of \cref{optimal}(a). That step, applied to $H$
in place of $X$, shows that, except on events whose probabilities are summable over
$\mathcal D$, the $H$ sequence of this copy has an increment of absolute value at least
$\frac18\sqrt h\log h$ over some interval $(a,a+l_h]$ with $0\le a\le n_h-l_h$. Let $a$ be the
least such index. The corresponding terms contribute at least $(\alpha/8\sigma)\sqrt h\log h$
in absolute value to $S_{m(a+l_h)}-S_{ma}$.

The remaining terms of this increment come from
the $Y$ part of the copy and from the other $m-1$ copies of $U$, which are independent of
the $H$ sequence of the copy. They have mean zero and variance at most $(m-1)l_h+Cl_h$, since $b$
is absolutely summable, $U$ is uncorrelated and the copies are independent. By Chebyshev's inequality,
applied conditionally on the $H$ sequence of the copy, they cancel more than half of the
lower bound with probability at most $Cml_h/(h\log^2h)\le Cm(\log h)^{-4}$.

\emph{Step 4 (Conclusion).} With $N_h=mn_h$, the largest absolute increment of $S$ over integer intervals
of length $ml_h$ up to time $N_h$ is at least $c\sqrt h\log h$, except on events with summable
probabilities. For a standard Brownian motion the corresponding maximum is
$O(\sqrt{ml_h\log N_h})=o(\sqrt h\log h)$ almost surely, as in Step~3 of the proof of
\cref{optimal}(a). Both statements concern the marginal laws, so they give
$R_{N_h}\ge c\sqrt h\log h$ eventually, almost surely, under every coupling, and
$R_{N_h}/N_h^{1/p}\to\infty$ because $s/p<1/2$. The bounds on the probabilities do not depend
on the coupling, which gives the statement about the infimum.
\end{proof}

\subsection{Equality with a singular covariance}\label{sec:equality}
\begin{proof}[Proof of \cref{optimal}\textup{(b)}]
Let the innovations be iid standard normal, and let $X_i=\sum_{j\ge0}\tilde a_j\varepsilon_{i-j}$
with $\tilde a_0=-1$ and $\tilde a_j=j^{-u}-(j+1)^{-u}$ for $j\ge1$, which is the filter
\eqref{lin:ex-null} with $\chi=u$ and $\tau=0$. Then
$\Theta_{k,p}=\|\varepsilon_0-\varepsilon_0^*\|_pk^{-u}$ for $k\ge1$, the coefficients sum to
zero and $\Sigma=0$. For $1\le i\le n$ the innovation $\varepsilon_i$ enters $S_n$ with the
coefficient $\sum_{j=0}^{n-i}\tilde a_j=-(n-i+1)^{-u}$. Hence $S_n$ is centered normal with
variance at least $\sum_{k=1}^nk^{-1+2/p}\ge n^{2/p}$. The target vanishes, so
$R_n\ge|S_n|$ under every coupling, and $\Pp(|S_n|\ge n^{1/p}/2)\ge1/2$ for all $n$.
The almost sure statement is the case $h_n=n^{1/p}$ of the necessity part of
\cref{lin:series}(b), whose proof in \cref{lin:sync} uses this filter in the first
coordinate. Indeed, for $\chi=u$ and $\tau=0$ we have $\alpha=1/p$, so the terms of
\eqref{lin:any} equal $e^{-c}$ and the series diverges for every $c>0$. Independent white
noise coordinates embed the example in $\R^d$.
\end{proof}

\subsection{Rates below the critical exponent}\label{sec:rates-exact}
In this subsection $u$ denotes the exponent in \eqref{weighted-sub}, and $u_p$ is written in
full.

\begin{proof}[Proof of \cref{rates-exact}]
Sufficiency follows from \cref{rates}, since $o(n^\alpha)\subseteq o(b_n)$ when the lower
limit is positive. Suppose that $\liminf_nb_n/n^\alpha=0$, and choose strictly increasing
positive integers $N_k$ with $b_{N_k}\le2^{-2k}N_k^\alpha$. With iid standard normal
innovations put
\[
 c_k=2^{-k}N_k^{-u},\qquad X_t=\sum_{k\ge1}c_k(\varepsilon_t-\varepsilon_{t-N_k}).
\]
The coefficients are absolutely summable and sum to zero, so $\Sigma=0$. Replacing
$\varepsilon_0$ changes $X_0$ by $(\sum_kc_k)(\varepsilon_0-\varepsilon_0^*)$ and $X_{N_k}$ by
$-c_k(\varepsilon_0-\varepsilon_0^*)$. The process is causal, so $\delta_{j,p}=0$ for $j<0$,
and with $\kappa_p=\|\varepsilon_0-\varepsilon_0^*\|_p$,
\[
 \sum_{j\in\mathbb Z}|j|^u\delta_{j,p}=\kappa_p\sum_{k\ge1}N_k^uc_k=\kappa_p\sum_{k\ge1}2^{-k}<\infty .
\]

For $1\le i\le N$ the innovation $\varepsilon_i$ enters $S_N$ with the coefficient
$\sum_{k:N_k>N-i}c_k$. At $N=N_m$ each of these coefficients is at least $c_m$, so
\[
 \Var(S_{N_m})^{1/2}\ge\sqrt{N_m}\,c_m=2^{-m}N_m^\alpha .
\]
For every integer $M\ge1$ the bound on the Gaussian density gives
\[
 \Pp\{|S_{N_m}|\le Mb_{N_m}\}\le\sqrt{2/\pi}\,Mb_{N_m}\Var(S_{N_m})^{-1/2}\le M2^{-m}.
\]
The Borel--Cantelli lemma gives $|S_{N_m}|/b_{N_m}\to\infty$ almost surely. Since $\Sigma=0$,
$R_{N_m}\ge|S_{N_m}|$ under every coupling. Independent white noise coordinates embed the
example in $\R^d$.
\end{proof}

\emph{The lower bound in \cref{rem:rates-positive}.} Let $0<u<u_p$ and
$0<\gamma<1/[2(1+pu)]$, and choose $\vartheta$ and $s$ with
\[
 pu<\vartheta<s-1<\min\{p/2-1,\,1/(2\gamma)-1\},
\]
which is possible because $pu<p/2-1$ and $pu<1/(2\gamma)-1$. Define $X$ by
\eqref{obs-process} with these parameters. Step~1 of the proof of \cref{optimal}(a) gives
$\delta_{j,p}\le C\sum_{h>j}(\log h)^3h^{-1-\vartheta/p}$, and interchanging the sums,
\[
 \sum_{j\ge1}j^u\delta_{j,p}\le C\sum_{h\in\mathcal D,\,h\ge4}(\log h)^3h^{u-\vartheta/p}<\infty .
\]
Steps~1 to~3 of that proof use only $\vartheta>0$, $\vartheta<s-1$ and
$s<p/2$, so they apply with these parameters and give $\Sigma\ge1$ and
$R_{n_h}\ge c\sqrt h\log h$
eventually, almost surely under every coupling, where $n_h=\lfloor h^s\rfloor$. Since
$s\gamma<1/2$, this gives $R_{n_h}/n_h^\gamma\to\infty$.

\subsection{Uniform lower bound}\label{sec:uniform-lower}
The lower bound comes from a single large observation, which the Brownian increment
cannot follow by \cref{jump}. The difficulty is to show that such an observation occurs
with probability comparable to $\mathcal U$ in \eqref{U-functions}, although large observations of a dependent sequence
may occur in clusters. We control the clusters by a second moment bound for a smoothed
count.

\begin{proof}[Proof of \cref{uniform}\textup{(b)} and \textup{(c)}]
\emph{Step 1 (A smoothed count).} Fix $P$ and $t>0$, and write $\Pp$ and $\E$ for $\Pp_P$ and $\E_P$. Let $g(s)=\min(1,(s-3)_+)$ and put
\[
 f_i(x)=g\big(\|x\|/(ti^{1/p})\big)^2,\qquad
 \mathcal N=\sum_{i\ge n_0} f_i(X_i),\qquad \mu=\E \mathcal N .
\]
Counting the indices $n_0\le i<(V/(4t))^p$ on the event $\{V>4t(2n_0)^{1/p}\}$ and using
stationarity gives
\begin{equation}\label{count}
 \frac{\E[V^p\ind_{\{V>4t(2n_0)^{1/p}\}}]}{2(4t)^p}
 \le\mu\le\frac{\E V^p}{(3t)^p},\qquad V=\|X_0\|.
\end{equation}

\emph{Step 2 (Variance of the count).} We show that for every integer $m\ge0$,
\begin{equation}\label{countvar}
 \sqrt{\Var \mathcal N}\le
 \sqrt{(2m+1)\mu}+C_p t^{-1}\Theta_{m+1,p}\,\mu^{u_p}.
\end{equation}
We first truncate the sum at a finite index and decompose the centered sum by the
orthogonal projections $\mathsf P_k$ of \cref{layers-sec}. For each $k$, the near part,
consisting of the indices $|i-k|\le m$, has at most $2m+1$ terms. The Cauchy--Schwarz
inequality and orthogonality over $k$ therefore bound its total squared norm by
$(2m+1)\sum_i\Var f_i(X_i)\le(2m+1)\mu$.

For the remaining terms we use Minkowski's inequality over the lag $j=i-k$ and
orthogonality for fixed $j$. After replacing $\varepsilon_{i-j}$ and shifting each pair in
law, the contribution of the lag $j$ to the norm is at most
\[
 \left(\sum_i\|\mathsf P_{i-j}f_i(X_i)\|_2^2\right)^{1/2}
 \le\left(\sum_i\E|f_i(X_j)-f_i(X_j^*)|^2\right)^{1/2}.
\]
With $a_i=\max(f_i(X_j),f_i(X_j^*))\in[0,1]$ we have
\[
 |f_i(X_j)-f_i(X_j^*)|^2\le 4t^{-2}i^{-2/p}\|X_j-X_j^*\|^2 a_i,\quad
 \sum_i i^{-2/p}a_i\le C_p\Bigl(\sum_i a_i\Bigr)^{1-2/p},
\]
where the second bound holds because its left-hand side is largest when the mass of the
$a_i$ is placed on the smallest indices. Since $\E\sum_i a_i\le2\mu$, H\"older's
inequality gives
\[
 \sum_i\E|f_i(X_j)-f_i(X_j^*)|^2
 \le C_p t^{-2}\|X_j-X_j^*\|_p^2
              \Big(\E\sum_i a_i\Big)^{1-2/p}
 \le C'_p t^{-2}\delta_{j,p}^2\mu^{2u_p}.
\]
Summing the square roots over $|j|>m$ and passing to the infinite count by monotone
convergence of the first two moments proves \eqref{countvar}.

\emph{Step 3 (A large observation).} For $0<\mu\le1$ take $m=\lceil\mu^{-\varsigma}\rceil$. By \eqref{countvar} and
\eqref{class},
\[
 \Var\mathcal N\le C_t(m\mu+m^{-2\chi}\mu^{1-2/p})
 \le C_t'\mu^{1-\varsigma},
 \qquad \varsigma(1+2\chi)=2/p .
\]
Thus $\E\mathcal N^2\le C_t\mu^{1-\varsigma}$, which also holds for $\mu>1$ by taking $m=1$ and
using \eqref{count}. The Cauchy--Schwarz inequality gives
$\Pp(\mathcal N>0)\ge(\E\mathcal N)^2/\E\mathcal N^2\ge c_t\mu^{1+\varsigma}$, which is also true
for $\mu=0$.

\emph{Step 4 (Conclusion).} On $\{\mathcal N>0\}$ some $i\ge n_0$ satisfies $\|X_i\|>3ti^{1/p}$. Since
$\|\Sigma_P\|\le\Theta_{0,p}^2\le C_\Theta^2$, \cref{jump} with $x=ti^{1/p}$ and a union bound
over $i\ge n_0$ show that, under every coupling, $R_P(i)>ti^{1/p}$ for such an $i$, except on
an event of probability at most
$2d\sum_{i\ge n_0}e^{-c_ti^{2/p}}\le C_te^{-c'_tn_0^{2/p}}$. Taking the supremum over $P$ and
using \eqref{count} proves \eqref{uniform-lower}. In particular, if $\mathcal E(n_0,t)\to0$
for one $t>0$, then $\mathcal U(y)\to0$. Conversely, if $\mathcal U(y)\to0$, then
$\bar{\mathcal U}_q(y)\le \mathcal U(y/L)+M^pL^{p-q}$ for every $L\ge1$, so \eqref{uniform-bound} gives
$\mathcal E(n_0,t)\to0$ for every $t>0$, which proves part~(c). With only a common bound on
$\Theta_{0,p}$ and on the moments, we take $m=0$ in \eqref{countvar}, and Steps~3 and~4
give the lower bound with $\varsigma=2/p$.
\end{proof}

\begin{proof}[Proof of the lower bound in \eqref{slack}]
The upper bound was proved at the end of \cref{sec:uniform-upper}. For the lower bound,
let $P_x$, $x\ge1$, be the law of a scalar iid sequence with symmetric signs whose
magnitude equals $5x$ with probability $x^{-p}$ and one otherwise. Since
$\E_{P_x}|X_1|^p\le 5^p+1$ and $1\le\Var_{P_x}(X_1)\le26$, the class $\{P_x:x\ge1\}$
satisfies \cref{A:class}. Take $n=n_0$ and $x=n^{1/p+\nu}$. A value of size $5x$ occurs by
time $n$ with probability at least $cnx^{-p}=cn^{-p\nu}$. By \cref{jump} and a union bound
over $i\le n$, the maximal error up to time $n$ then exceeds $x$ under every coupling,
except on an event of probability at most $2n\exp(-cx^2)$.
\end{proof}

\section{Proofs for linear processes}\label{sec:examples}
This section proves \cref{lin:cor,lin:series} and \cref{separation}. Unless stated
otherwise, \cref{A:linear} holds with $0<\chi<1/2$, and we use the notation
\eqref{lin:exponents} and \eqref{lin:scales}. For $\chi>u_p$ the sufficiency in
\cref{lin:cor}(b) also follows from \cref{general}, but the synchronous coupling of
\cref{lin:sync} gives it for every error scale at once. The Gaussian arguments in
\cref{shp:sec,lin:sync,lin:haar} do not use the construction of
\cref{bands,transport,proof-general}. The proof of \eqref{lin:signed} at the end of
\cref{lin:sync} uses only the iid case of \cref{general}, and the transfer to
non-Gaussian innovations in \cref{lin:transfer} uses only this iid case and \cref{gz}.
The identity covariance of the innovations in \cref{A:linear} is a normalization. For a general innovation covariance
$\Gamma\ne0$, write $\Gamma=FF^\top$ with $F$ of full column rank and replace $A_j$ by
$A_jF$ and $\varepsilon_i$ by $F^+\varepsilon_i$, where $F^+$ is the Moore--Penrose inverse.

\subsection{Proofs of Theorem~\ref{lin:cor} and Corollary~\ref{separation}}\label{lin:sec}
Both results follow from \cref{lin:series}, which is proved in the remainder of this
section.

\begin{proof}[Proof of \cref{lin:cor}]
Suppose first that $0<\chi<1/2$. At $h_n=n^{1/p}$ the terms of \eqref{lin:full} are
\[
 2^{r(1-1/(p\rho))}r^{-2\zeta\tau/\rho}.
\]
We have $\rho<1/p$ precisely when $\chi>\chi_*(p)$. At equality, $2\zeta/\rho=p+2$, and the
series converges precisely when $\tau>1/(p+2)$. Thus \eqref{lin:full} holds if and only if
\eqref{lin:cond-full} holds. In \eqref{lin:any} the terms become
$\exp\{-c\,2^{2r(1/p-\alpha)}r^{2\tau}\}$, so that \eqref{lin:any} holds if and only if
\eqref{lin:cond-any} holds. When \eqref{lin:cond-any} fails, the series in \eqref{lin:any}
diverges for every $c>0$, and \cref{lin:series}(b) gives an infinite limit superior. Since
\eqref{lin:moment} holds for $h_n=n^{1/p}$, \cref{lin:series}(c) gives sufficiency for
innovations with a finite $p$th moment, and the Gaussian counterexamples belong to the
classes $\mathcal L^p_{\succ0}$ and $\mathcal L^p$. For $\chi\ge1/2$ the classes are contained
in the corresponding classes for any smaller exponent in $(u_p,1/2)$, to which the first
case applies.
\end{proof}

\begin{proof}[Proof of \cref{separation}]
At $\chi=\chi_*(p)$ we have $\rho=1/p$. For part~(a), \cref{lin:horizon}(a) applies with
$z=(\log n)^{\kappa_0}$ for some $0<\kappa_0<\zeta\tau/\rho$. Then
\[
 r_nz^{2\rho}\le Cn^{1/p}(\log n)^{2\rho\kappa_0-2\zeta\tau}=o(n^{1/p}),
\]
and the exceptional probability $C/z$ tends to zero. For part~(b), at $h_n=n^{1/p}$ the terms of
\eqref{lin:full} are of order $r^{-(p+2)\tau}$, so the series diverges for
$\tau\le1/(p+2)$. The proof of the necessity in \cref{lin:series}(a) in \cref{lin:haar}
uses the process of \cref{shp:ex}, so this process satisfies
$\limsup_nR_n/n^{1/p}=\infty$ almost surely under every coupling.
\end{proof}

Two examples illustrate the logarithmic boundaries in \cref{lin:series}. First, for
$\mathcal L^{\rm G}_{\succ0}$ the scale
\[
 h_n=n^\rho(\log n)^{\rho-2\zeta\tau}(\log\log n)^{(1+\epsilon)\rho}
\]
gives terms of order $1/[r(\log r)^{1+\epsilon}]$ in \eqref{lin:full}, so it is admissible
exactly when $\epsilon>0$. Second, at $\chi=u_p$ and $\tau=0$, the class $\mathcal L^p$
admits
\[
 h_n=n^{1/p}(\log\log n)^a
\]
exactly when $a>1/2$. Indeed, \eqref{lin:any} reduces to the summability of
$\exp\{-c(\log r)^{2a}\}$ for every $c>0$. For $a=1/2$ this series converges
for large $c$ and diverges for small $c$, so the quantifier over $c$ in \eqref{lin:any}
cannot be dropped.

\subsection{Fixed horizons}\label{shp:sec}
The following proposition gives the optimal error at a fixed horizon and a fixed
quantile for the nonsingular Gaussian class.

\begin{proposition}[One horizon]\label{lin:horizon}
Let $0<\chi<1/2$ and $\tau\ge0$, and put $r_n=n^\rho\ell(n)^{-2\zeta\tau}$.
\begin{enumerate}[label=\textup{(\alph*)}]
\item Let $X\in\mathcal L^{\rm G}_{\succ0}$. There is a constant $C$, depending on the filter,
such that for each $n\ge3$ and $1\le z\le n^\chi$ there is a coupling, which may depend on
$n$ and $z$, satisfying $\Pp\{R_n>C r_n z^{2\rho}\}\le C/z$.
\item Let $X$ be the process of \cref{shp:ex}. For every $0<\epsilon<1$ there exist
$c_\epsilon>0$ and $n_\epsilon$ such that, for every $n\ge n_\epsilon$, every coupling and every
deterministic matrix $\Sigma_0\succeq0$, which may depend on $n$,
\begin{equation}\label{shp:eq}
 \Pp\left\{\max_{k\le n}\|S_k-\Sigma_0^{1/2}B(k)\|<c_\epsilon r_n\right\}
 \le\epsilon .
\end{equation}
\end{enumerate}
\end{proposition}

For $\chi<\chi_*(p)$, or for $\chi=\chi_*(p)$ and $\tau=0$, the bound \eqref{shp:eq} rules
out $o_{\Pp}(n^{1/p})$ even for couplings chosen separately at each horizon. Part~(a) is
proved in \cref{lin:haar}. For part~(b) we use the variance deficit of the first coordinate
of \cref{shp:ex} on a block of length $L$,
\begin{equation}\label{shp:deficit}
 \Delta_L=L\sigma^2-\Var(S_L^{(1)})
          =2\sum_{k\ge1}\min(k,L)\gamma(k)\asymp Ls_L .
\end{equation}
For the upper bound we split the sum at $L$ and group the terms on each side into dyadic
intervals. The resulting sums converge geometrically, since $0<\chi<1$ and the ratios of
the logarithmic factors grow at most polynomially in the dyadic index. Keeping only the
terms with $L\le k\le2L$ gives the lower bound and also
\begin{equation}\label{shp:diff}
 \frac{\Delta_L}{L}-\frac{\Delta_{4L}}{4L}
       \ge \sum_{k=L}^{2L}\gamma(k)\ge c s_L .
\end{equation}
The deficit is detected by comparing quadratic variations of the process and of the
Brownian motion over blocks. The next lemma is used here at one horizon and in
\cref{lin:haar} on disjoint intervals of different lengths.

\begin{lemma}\label{lin:qv}
Let $X$ be the process of \cref{shp:ex}, consider a coupling with a standard Brownian motion
$B$, and let $\Sigma_0\succeq0$ be deterministic, $\sigma_*^2=(\Sigma_0)_{11}$ and
$D_*^2=\sigma^2+\sigma_*^2$. For disjoint intervals $I_1,\ldots,I_J\subset(0,n]$ of integer
lengths $l_j$, let $U_j$ and $V_j$ be the increments over $I_j$ of the first coordinates of
$S$ and of $\Sigma_0^{1/2}B$, divided by $D_*\sqrt{l_j}$, and let $w_1,\ldots,w_J$ be real
numbers. Then $\E U_j^2\le1$, $\E V_j^2\le1$ and
\begin{gather}
 \E(V_j^2-U_j^2)=\frac{\sigma_*^2-\sigma^2+\Delta_{l_j}/l_j}{D_*^2},\label{qv-mean}\\
 \begin{aligned}
 \Var\Bigl(\sum_jw_jU_j^2\Bigr)+\Var\Bigl(\sum_jw_jV_j^2\Bigr)&\le4\sum_jw_j^2,\\
 \Var\Bigl(\sum_jw_j(V_j^2-U_j^2)\Bigr)&\le8\sum_jw_j^2,
 \end{aligned}\label{qv-var}\\
 \Bigl|\sum_jw_j(V_j^2-U_j^2)\Bigr|\le\frac{2\sqrt2\,R_n(\Sigma_0)}{D_*}
 \Bigl(\sum_j\frac{w_j^2}{l_j}\Bigr)^{1/2}\Bigl(\sum_j(U_j^2+V_j^2)\Bigr)^{1/2},\label{qv-pathwise}
\end{gather}
where $R_n(\Sigma_0)=\max_{k\le n}\|S_k-\Sigma_0^{1/2}B(k)\|$. The bounds \eqref{qv-var} hold for
every joint law of the process and the Brownian motion.
\end{lemma}

\begin{proof}
We have $\E U_j^2=(\sigma^2-\Delta_{l_j}/l_j)/D_*^2\le1$ and
$\E V_j^2=\sigma_*^2/D_*^2\le1$, and \eqref{qv-mean} follows. The vectors $U$ and $V$ are centered Gaussian, and their
covariance matrices have operator norm at most one. For $U$ this follows by compressing
the covariance of the observations to the orthonormal vectors $\ind_{I_j}/\sqrt{l_j}$ and
using $\sum_{k\in\mathbb Z}|\gamma(k)|=\sigma^2$, and for $V$ it follows from the independence
of the increments. For a centered Gaussian vector $G$ with covariance $K$ and a real
diagonal matrix $W$,
\begin{equation}\label{lin:quadratic}
 \Var(G^\top WG)=2\|K^{1/2}WK^{1/2}\|_F^2
 \le2\|K\|^2\|W\|_F^2 ,
\end{equation}
which gives the first bound in \eqref{qv-var}. The second follows by the triangle
inequality, without any assumption on the joint law. Finally,
$|V_j-U_j|\le2R_n(\Sigma_0)/(D_*\sqrt{l_j})$, and \eqref{qv-pathwise} follows from
$|V_j^2-U_j^2|=|V_j-U_j|\,|V_j+U_j|$ and the Cauchy--Schwarz inequality.
\end{proof}

\begin{proof}[Proof of \cref{lin:horizon}(b)]
For at least one $l\in\{L,4L\}$ the normalized mean difference
$d_l=(\sigma_*^2-\sigma^2+\Delta_l/l)/D_*^2$ satisfies $|d_l|\ge c s_L$. Indeed, if
$\sigma_*^2\le2\sigma^2$ we subtract the two mean differences and use \eqref{shp:diff}, and if
$\sigma_*^2>2\sigma^2$ both are at least $1/3$. At the selected length we use
$J=\lfloor n/l\rfloor$ consecutive blocks and apply \cref{lin:qv} with $w_j=1/J$. Put
$Q_U=J^{-1}\sum_jU_j^2$ and $Q_V=J^{-1}\sum_jV_j^2$. By \cref{lin:qv},
$\E(Q_V-Q_U)=d_l$, $\max(\E Q_U,\E Q_V)\le1$ and $\Var Q_U+\Var Q_V\le4/J$, so that both
statistics are within $|d_l|/4$ of their means outside an event of probability at most
$C/(Js_L^2)$. Outside this event, \eqref{qv-pathwise} gives
\[
 c s_L\le |Q_V-Q_U|\le\frac{2\sqrt2\,R_n(\Sigma_0)}{D_*\sqrt l}\,(Q_U+Q_V)^{1/2}
 \le\frac{C R_n(\Sigma_0)}{\sqrt l},
\]
and hence $R_n(\Sigma_0)\ge c\sqrt L\,s_L$. For fixed $\vartheta\ge1$ take
$L=\lfloor(n\ell(n)^{-2\tau}/\vartheta)^\zeta\rfloor$. Then, for all sufficiently large $n$,
\[
 (Js_L^2)^{-1}\le C L^{1+2\chi}\ell(L)^{2\tau}/n\le C/\vartheta,
 \qquad \sqrt L\,s_L\asymp_{\vartheta} r_n ,
\]
where we used $1+2\rho=2\zeta$. We choose $\vartheta$ so large that the exceptional
probability is at most $\epsilon$, and then $c_\epsilon$ smaller than the resulting lower
constant.
\end{proof}

\subsection{Synchronous coupling and signed coefficient tails}\label{lin:sync}
The simplest coupling drives the Brownian motion with the same innovations as the process.
For standard Gaussian innovations the vectors $\xi_i^\circ=A\varepsilon_i$ are iid
$N(0,\Sigma)$, and they can be realized as $\Sigma^{1/2}(B(i)-B(i-1))$ by whitening on the
range of $\Sigma$ and adding independent standard Gaussian coordinates on the kernel, see
\cref{setting}. The error of this coupling is governed by
the coefficient tails.

\begin{lemma}\label{lin:sync-lemma}
Let \cref{A:linear} hold with $0<\chi<1/2$ and standard Gaussian innovations. For the
synchronous error $E_{s,t}=\sum_{i=s+1}^t(X_i-\xi_i^\circ)$ and $h=t-s\ge1$,
\begin{equation}\label{lin:cob}
 \|\Cov(E_{s,t})\|\le 2\sum_{v=0}^{h-1}\bar A_v^2\le C h s_h^2 .
\end{equation}
For $r\ge1$ and $x\ge1$,
\begin{equation}\label{lin:sync-tail}
 \Pp\left\{\max_{k\le2^r}\|E_{0,k}\|>Cxt_r\right\}
 \le C\exp(-c x^2).
\end{equation}
\end{lemma}

\begin{proof}
Collecting the coefficients of each innovation as in the decomposition of
Phillips and Solo~\cite{PhillipsSolo1992} gives
\begin{equation}\label{lin:sync-id}
 E_{s,t}=\sum_{i\le s}(A_{>s-i}-A_{>t-i})\varepsilon_i
           -\sum_{s<i\le t}A_{>t-i}\varepsilon_i .
\end{equation}
Since $\|A_{>v}-A_{>v+h}\|^2\le(\bar A_v-\bar A_{v+h})^2\le\bar A_v^2-\bar A_{v+h}^2$,
telescoping shows that the first sum has a covariance of norm at most
$\sum_{v<h}\bar A_v^2$. The second sum is independent of the first and obeys the same
bound, and dyadic summation with $2\chi<1$ proves \eqref{lin:cob}. The process
$(E_{0,k})_{k\ge0}$ has stationary increments, so \cref{dyadic} applies with the thresholds
$u_j=Kx\,2^{j\alpha}(1+j)^{-\tau}\sqrt{1+r-j}$. By \eqref{lin:cob} and Gaussian tails, the
resulting bound is at most
\[
 C\sum_{j=0}^r 2^{r-j}\exp\{-cK^2x^2(1+r-j)\}
 \le C'\exp(-c'x^2)
\]
for a fixed large $K$, and $\sum_ju_j\le Cxt_r$ since
$\sum_{i\ge0}2^{-i\alpha}(1+i)^{\tau+1/2}<\infty$.
\end{proof}

\begin{proof}[Proof of \cref{lin:series}(b)]
\emph{Sufficiency.} Under \eqref{lin:any} we have $\underline h_r/t_r\to\infty$. Fix
$\epsilon>0$ and apply \eqref{lin:sync-tail} at $r+1$ with the threshold
$\epsilon\underline h_r$. Since $t_{r+1}\asymp t_r$, the resulting probabilities are summable.
For $2^r\le n<2^{r+1}$ we use $R_n\le R_{2^{r+1}}$ and $\underline h_r\le h_n$. The
Borel--Cantelli lemma and a sequence $\epsilon\downarrow0$ give $R_n=o_{\as}(h_n)$ for the
synchronous coupling.

\emph{Necessity.} We use the following filter in the first coordinate, with independent
Gaussian white noise in the other coordinates,
\begin{equation}\label{lin:ex-null}
 \beta_v=(1+v)^{-\chi}\ell(v)^{-\tau},\qquad
 \tilde a_0=-\beta_0,\qquad \tilde a_j=\beta_{j-1}-\beta_j\quad(j\ge1).
\end{equation}
In this coordinate both tails $|A_{>v}|$ and $\bar A_v$ equal $\beta_v$, and the coefficients
sum to zero. Thus $\Sigma=\operatorname{diag}(0,I_{d-1})$, and the first coordinate is a null
direction.

By \eqref{lin:sync-id}, conditionally on
$\mathcal F_{2^{r-1}}=\sigma(\varepsilon_i:i\le 2^{r-1})$, the variable $S_{2^r}^{(1)}$ is
Gaussian with a possibly random mean and with variance
\begin{equation}\label{null-var}
 \sum_{v=0}^{2^{r-1}-1}\beta_v^2\ge c t_r^2 .
\end{equation}
Among all translates of a symmetric interval, a centered normal distribution gives the
largest mass to the symmetric one. Integrating the standard normal density over $[x,x+1]$
for $x\ge0$ therefore gives
\[
 \Pp\{|S_{2^r}^{(1)}|>\epsilon\underline h_r\mid\mathcal F_{2^{r-1}}\}
 \ge c_0\exp\{-C_0\epsilon^2(\underline h_r/t_r)^2\}=:p_r .
\]
If \eqref{lin:any} fails, we choose $\epsilon>0$ so small that $\sum_r p_r=\infty$. By iterated
conditioning, the probability that none of these events occurs for $m\le r\le N$ is at
most $\prod_{r=m}^N(1-p_r)$, so they occur infinitely often almost surely. Let $n_r$
attain $\underline h_r$ in its defining interval. Since the target vanishes in the first
coordinate, $R_{n_r}\ge|S_{2^r}^{(1)}|$ under every coupling, and therefore
$\limsup_nR_n/h_n\ge\epsilon$. If the series in \eqref{lin:any} diverges for every $c>0$,
then $\sum_rp_r=\infty$ for every $\epsilon>0$, and hence $\limsup_nR_n/h_n=\infty$.
\end{proof}

\begin{proof}[Proof of \eqref{lin:signed}]
Let $\varepsilon_i\in\R^m$ be centered iid with covariance $\Gamma$ and a finite $p$th moment,
and suppose that $A$ converges and $\sum_{j\ge0}\|A_{>j}\|^2<\infty$. Since
$A_j=A_{>j-1}-A_{>j}$ for $j\ge1$, the coefficients are square summable. By Rosenthal's
inequality for independent vectors, the series for $X_i$ and for
$\Upsilon_i=\sum_{j\ge0}A_{>j}\varepsilon_{i-j}$ converge in $L^p$, and subtracting partial
sums gives the coboundary identity $X_i=A\varepsilon_i+\Upsilon_{i-1}-\Upsilon_i$. Hence
\[
 S_k=\sum_{i=1}^k A\varepsilon_i+\Upsilon_0-\Upsilon_k ,
\]
and $n^{-1}\Var(S_n)\to A\Gamma A^\top$ since $\Upsilon_0\in L^2$. Moreover
$\sum_{k\ge1}\Pp(\|\Upsilon_k\|>\epsilon k^{1/p})<\infty$ for every $\epsilon>0$ because
$\Upsilon_0\in L^p$, so the Borel--Cantelli lemma gives
$\max_{k\le n}\|\Upsilon_k\|=o_{\as}(n^{1/p})$. It remains to apply \cref{general} to the
iid vectors $A\varepsilon_i$, whose covariance is $A\Gamma A^\top$.
\end{proof}

\subsection{Gaussian coupling in Haar coordinates}\label{lin:haar}
Throughout this subsection \cref{A:linear} holds with $0<\chi<1/2$, standard Gaussian
innovations and $\Sigma\succ0$. Dyadic
constructions of strong approximations go back to Bretagnolle and Massart~\cite{BretagnolleMassart1989} and
Rio~\cite{Rio1997}, and Bonnerjee and Karmakar~\cite{BonnerjeeKarmakar2026} use tensor Haar coordinates in a local Gaussian coupling
for random fields. The synchronous error is small on the
scale of a long block sum but too large inside the blocks. To control the maximum within
blocks, we correct the large errors in the Haar coefficients by a smooth change of
variables, whose effect on the joint law is bounded first.

\subsubsection{A Gaussian change of variables}
Write $\gamma_N$ for the standard Gaussian measure on $\R^N$ and
$\TV(\mu,\nu)=\sup_E|\mu(E)-\nu(E)|$ for the total variation distance.

\begin{lemma}\label{lin:entropy}
Let $Z\sim\gamma_N$ and let $w$ be a random vector independent of $Z$. For each $w$ let
$F_w\colon\R^N\to\R^N$ be continuously differentiable with
$\sup_z\|DF_w(z)\|\le1/2$, and assume joint measurability. Then
\[
 \TV(\mathcal L(Z+F_w(Z)),\gamma_N)^2
 \le C\,\E\big(\|F_w(Z)\|^2+\|DF_w(Z)\|_F^2\big)
\]
with an absolute constant $C$.
\end{lemma}

\begin{proof}
Fix $w$ and write $F=F_w$. The map $T=I+F$ is a diffeomorphism. Indeed, for every $y$ the
equation $z=y-F(z)$ has a unique solution by contraction, $I+DF$ is invertible, and its
determinant is positive by continuity along $I+tDF$, $0\le t\le1$. Changing variables
and integrating by parts against $\gamma_N$ gives the relative entropy
\[
 D(T_\#\gamma_N\Vert\gamma_N)=
 \E_Z\left[\tfrac12\|F(Z)\|^2+\tr DF(Z)-\log\det(I+DF(Z))\right],
\]
where we used $\E_Z[Z^\top F(Z)]=\E_Z\tr DF(Z)$, which holds since $DF$ is bounded. For
$\|M\|\le1/2$ the difference $\tr M-\log\det(I+M)$ equals
$\int_0^1t\tr((I+tM)^{-1}M^2)\,dt$, whose absolute value is at most $\|M\|_F^2$ by the
Cauchy--Schwarz inequality for the Frobenius inner product. We apply Pinsker's inequality~\cite[Lemma~2.5]{Tsybakov2009} conditionally on $w$ and average, using the convexity of
the squared total variation distance.
\end{proof}

\subsubsection{Correction of Haar coefficients}
We write the synchronous error in whitened coordinates. Put $Q=\Sigma^{-1/2}A$, so that
$QQ^\top=I_d$, and
\[
 Z_i^\circ=Q\varepsilon_i,\qquad
 e_i=\Sigma^{-1/2}(X_i-\xi_i^\circ).
\]
The vectors $Z_i^\circ$ are iid standard Gaussian. On square-summable deterministic
innovation sequences, the operator that maps the innovations to the error sequence $e$
is
\[
 \mathcal T=\sum_{j\ge0}\Sigma^{-1/2}A_j(\mathcal S^j-I),
 \qquad (\mathcal Sx)_i=x_{i-1}.
\]
Its rows are the square-summable coefficient sequences of the Gaussian series that
define the $e_i$.

The correction below acts only on Haar coefficients at lengths larger than a fixed
dyadic number $H_0$, and it relies on the fact that the error is small after averaging
over intervals of length $H_0$. Let $P_{H_0}$ be the operator that averages a sequence,
coordinate by coordinate, over the intervals $(kH_0,(k+1)H_0]$, $k\in\mathbb Z$. For
dyadic $H_0$,
\begin{equation}\label{lin:contraction}
 \|P_{H_0}\mathcal T\|
 \le 2\sum_{j\ge0}\|\Sigma^{-1/2}A_j\|
                 \min(1,\sqrt{j/H_0})\longrightarrow0
 \qquad(H_0\to\infty).
\end{equation}
Indeed, $\|P_{H_0}(\mathcal S^j-I)\|=\|(\mathcal S^{-j}-I)P_{H_0}\|$. For $j\le H_0$, shifting a
sequence that is constant on the intervals, with values $x_k$, by $j$ places moves it a
squared distance $j\sum_k\|x_{k+1}-x_k\|^2\le4j\sum_k\|x_k\|^2$. For $j>H_0$ we use the
bound two, and the convergence follows from the absolute summability of the
coefficients. We fix a dyadic $H_0\ge2$ for which the right-hand side of
\eqref{lin:contraction} is at most $1/2$.

Consider a finite collection of disjoint blocks $I=(kL,(k+1)L]$ with $k\in\mathbb Z$ and
dyadic lengths $L\ge 2H_0$, which may differ from block to block. In each block we use
the orthonormal Haar basis consisting of $L^{-1/2}\ind_I$ and of the differences of the
two half indicators, divided by $\sqrt h$, of the dyadic subintervals of length
$h=2,4,\ldots,L$, applied separately in each coordinate. Write $Z$ and $E$ for the
resulting coefficient vectors of $Z^\circ$ and $e$. Then $Z$ is standard Gaussian. By
\eqref{lin:cob}, a scalar detail coefficient $E_i$ at length $h$ has variance at most
$C s_h^2$, and a constant coefficient has variance at most $Cs_L^2$.

Large detail coefficients of $E$ are removed by a smooth change of the Gaussian
coefficients. Let $\psi$ be continuous and even, with $0\le\psi\le1$, $\psi=0$ on
$[-1,1]$ and $\psi=1$ outside $[-2,2]$. For $t>0$ put $\varphi_t(x)=\int_0^x\psi(y/t)\,dy$,
so that $|x-\varphi_t(x)|\le2t$ and $|\varphi_t(x)|\le |x|\ind_{\{|x|>t\}}$. We modify
$Z$ to $Y=Z+F$ as follows. In a constant coordinate we put $F_i=E_i$. In a detail
coordinate at length $h=L2^{-j}$ we put
\[
 F_i=
 \begin{cases}
 \varphi_{K_0 s_h\sqrt{1+j}}(E_i),& h>H_0,\\
 0,& h\le H_0 ,
 \end{cases}
\]
where $K_0$ is a sufficiently large fixed constant. Let $E_I^*$ be the largest absolute
detail coefficient of $E$ in $I$ at lengths $h\le H_0$. There are at most $d|I|$ such
coefficients, each with bounded variance, so a Gaussian union bound gives
\begin{equation}\label{fine-tail}
 \Pp\{E_I^*>x\}\le C|I|\exp(-cx^2),\qquad x>0 .
\end{equation} The modified coefficients of a
block are functions of its own coefficients $Z$ and $E$, but the coefficients $E$ may
involve innovations outside the block.

\begin{proposition}[Joint correction of the blocks]\label{lin:joint}
Let \cref{A:linear} hold with $0<\chi<1/2$, standard Gaussian innovations and $\Sigma\succ0$.
For every finite collection of
disjoint blocks $I=(kL,(k+1)L]$ with dyadic lengths $L\ge2H_0$, the coefficient vectors
$Y$ and $Z$ defined above satisfy
\begin{equation}\label{lin:tv}
 \TV(\mathcal L(Y),\mathcal L(Z))^2\le C\sum_I s_{|I|}^2 .
\end{equation}
Let $(\xi_i^\dagger)$ be obtained by inverting the Haar transform of $Y$ and multiplying
by $\Sigma^{1/2}$. Then the sum of the $\xi_i^\dagger$ over each block $I$ equals the sum of
the $X_i$ over $I$, and, for $L=|I|$,
\begin{equation}\label{lin:haarerror}
 \max_{k\in I}\left\|\sum_{i\in I,\,i\le k}(X_i-\xi_i^\dagger)\right\|
 \le C(\sqrt L\,s_L+E_I^*).
\end{equation}
\end{proposition}

\begin{proof}
\emph{The Jacobian.} Write the Gaussian regression of $E$ on $Z$ as $E=MZ+w$. By joint
Gaussianity the residual $w$ is independent of $Z$, and each row of $M$ satisfies
$\|M_i\|^2\le\Var E_i$. Let $U$ be the row operator that defines $Z$ in terms of the
innovations, and let $\mathcal R$ consist of the Haar rows for the constant coefficients
and for the details with $h>H_0$, with their coordinate indices. The rows of $U$ are
orthonormal since $QQ^\top=I_d$, and the rows of $\mathcal R$ are orthonormal and
constant on the intervals of length $H_0$. Thus $UU^\top=I$ and
$\mathcal R=\mathcal R P_{H_0}$. Taking inner products of coefficient rows gives the
selected rows of $M$,
\[
 M_{\rm sel}=\mathcal R P_{H_0}\mathcal T U^\top,\qquad
 \|M_{\rm sel}\|\le\|P_{H_0}\mathcal T\|\le\tfrac12 .
\]
For fixed $w$, the Jacobian of $F$ as a function of $Z$ is obtained from $M_{\rm sel}$ by
multiplying its rows by numbers in $[0,1]$ and inserting zero rows. Hence
\cref{lin:entropy} applies to all blocks jointly.

\emph{The size of the correction.} For a corrected detail, the Gaussian tail and the
fourth moment of $E_i$ give
\[
 \E\big(|F_i|^2+\|\nabla_Z F_i\|^2\big)
 \le C s_h^2\exp\{-cK_0^2(1+j)\},
\]
since both terms vanish below the threshold and the gradient has norm at most
$\|M_i\|$. Each block has $2^j$ such details per coordinate at length $h=L2^{-j}$, and
$s_h/s_L\le C2^{j\chi}(1+j)^\tau$. The constant coordinates contribute $O(s_L^2)$. For
sufficiently large $K_0$ the sum over $j$ is at most $Cs_L^2$, since
$\sum_{j\ge0}2^{j(1+2\chi)}(1+j)^{2\tau}e^{-cK_0^2(1+j)}<\infty$. Summing over the blocks
and applying \cref{lin:entropy} proves \eqref{lin:tv}.

\emph{The error within a block.} The correction of the constant coefficients makes the
block sums equal. On a prefix of a block, at most one Haar detail of each length has a
nonzero partial sum, and this partial sum has absolute value at most $\sqrt h$. Since the
corrected details differ from $E_i$ by at most $2K_0s_h\sqrt{1+j}$, the contribution of
the lengths $h>H_0$ is at most
\[
 C\sum_{\substack{j\ge0\\ L2^{-j}>H_0}}
 \sqrt{L2^{-j}}\,s_{L2^{-j}}\sqrt{1+j}
 \le C\sqrt L\,s_L\sum_{j\ge0}2^{-j\alpha}(1+j)^{\tau+1/2},
\]
and the last series converges. The details of lengths $h\le H_0$ contribute at most a
fixed multiple of $E_I^*$, which proves \eqref{lin:haarerror}.
\end{proof}

\subsubsection{Proofs of the upper bounds}
At one horizon, \cref{lin:joint} and a maximal coupling give \cref{lin:horizon}(a). For one
path the corrected and the Gaussian coefficients have to agree on all sufficiently late
dyadic intervals simultaneously, which is provided by the eventual coupling of
\cref{lin:tail}.

\begin{proof}[Proof of \cref{lin:horizon}(a)]
\emph{Step 1 (Block length).} For large $n$ we take blocks of the dyadic length
\[
 L=\min\{2^m:2^m\ge(nz^2\ell(n)^{-2\tau})^\zeta\}.
\]
Then $\ell(L)\asymp\ell(n)$ uniformly for $1\le z\le n^\chi$, and $2H_0\le L\le 2n$. We use
$\lceil n/L\rceil$ complete blocks and retain the first $n$ observations. By
\cref{lin:joint}, the squared total variation distance between $Y$ and a standard Gaussian
vector is at most $C(n/L)s_L^2\le C/z^2$.

\emph{Step 2 (Maximal coupling).} We couple $Y$ maximally with a standard Gaussian vector $Y^*$, attached by
\cref{cond-coupling}(a), so that $Y=Y^*$ except on an event of probability at most $C/z$.
The inverse Haar transform of $Y^*$ consists of iid standard Gaussian vectors, which,
followed by independent ones after the last block, serve as the increments of $B$
(\cref{setting}). Multiplication by $\Sigma^{1/2}$ gives the increments of $\Sigma^{1/2}B$.

\emph{Step 3 (Error bound).} By \eqref{fine-tail} and a union bound over the blocks, the
maximum of the fine errors $E_I^*$ is
$O(\sqrt{\ell(n)})$ except on an event of probability at most $1/n$. Outside the two
exceptional events the block sums agree, and by \eqref{lin:haarerror} the maximal error is
at most
\[
 C(\sqrt L\,s_L+\sqrt{\ell(n)})
 \le C n^\rho\ell(n)^{-2\zeta\tau}z^{2\rho},
\]
where we used $1+2\rho=2\zeta$. Increasing $C$ covers the bounded values of $n$.
\end{proof}

\begin{proof}[Proof of \cref{lin:series}(a), sufficiency]
\emph{Step 1 (A regular scale).} Assume \eqref{lin:full}. We first replace $(h_n)$ by a
nondecreasing scale adapted to the running maximum. For $r\ge2$ put
\[
 v_r=\min\{f_r r^{2\rho},\,\inf_{s\ge r}\underline h_{s-1}\},
 \qquad g_r=(v_r/f_r)^{1/\rho},\qquad a_*=2\zeta\tau/\rho .
\]
Since $\underline h_r/f_r\to\infty$, the numbers $v_r$ are positive and eventually
nondecreasing. By definition,
$g_r^{-1}=f_r^{1/\rho}v_r^{-1/\rho}\le r^{-2}+f_r^{1/\rho}\sum_{s\ge r}\underline
h_{s-1}^{-1/\rho}$ and $f_r^{1/\rho}=2^rr^{-a_*}$. Exchanging the order of summation and
using $s/r\le1+s-r$ for $s\ge r\ge1$, we obtain
\begin{align*}
 \sum_{r\ge2}g_r^{-1}
 &\le \sum_{r\ge2}r^{-2}
  +\sum_{s\ge2}\underline h_{s-1}^{-1/\rho}
                 \sum_{r=2}^s 2^r r^{-a_*}\\
 &\le C+C_{a_*}\sum_{s\ge2} 2^s s^{-a_*}\underline h_{s-1}^{-1/\rho}
 <\infty .
\end{align*}
Thus $g_r\to\infty$ and $g_r\le r^2$. It suffices to construct a path with
$R_{2^r}=o_{\as}(v_r)$, since $R_n\le R_{2^{r+1}}$ and $v_{r+1}\le\underline h_r\le h_n$
for $2^r\le n<2^{r+1}$.

\emph{Step 2 (Block lengths).} Choose $\varpi_r\uparrow\infty$ so slowly that $\log \varpi_r=o(r)$
and $\sum_r \varpi_r/g_r<\infty$. For instance, let $\varpi_r$ increase to the value $k$ at
successive indices $r_k\ge k$ with $\sum_{r\ge r_k}g_r^{-1}\le2^{-k}$. In the interval
$I_r=(2^{r-1},2^r]$ we take dyadic blocks of length
\[
 L_r\asymp(2^r r^{-2\tau}g_r/\varpi_r)^\zeta ,
\]
obtained by rounding up. Since $\log_2 L_r\sim\zeta r$, these lengths divide $2^{r-1}$
and exceed $H_0$ for $r\ge r_0$ sufficiently large. Since $\ell(L_r)\asymp r$,
\[
 (2^r/L_r)s_{L_r}^2\le C \varpi_r/g_r,\qquad
 \sqrt{L_r}\,s_{L_r}\le C v_r/\varpi_r^\rho .
\]

\emph{Step 3 (Eventual agreement).} Let $Y_r$ collect the modified Haar coefficients in
$I_r$, let $\mu$ be the law of $(Y_r)_{r\ge r_0}$ and let $\nu$ be the product of the
corresponding standard Gaussian laws. Applying \eqref{lin:tv} to all blocks in
$I_R,\ldots,I_M$ gives
\[
 \TV(\mu_{[R,M]},\nu_{[R,M]})^2\le C\sum_{r\ge R}\varpi_r/g_r=o(1)
 \quad(R\to\infty)
\]
uniformly in $M$, and the same bound holds for the infinite tail $[R,\infty)$ by
approximation with cylinder events under the finite measure $\mu+\nu$. By
\cref{lin:tail} and \cref{cond-coupling}(a), there is a sequence $(Y_r^*)$ with
law $\nu$ such that $Y_r^*=Y_r$ for all $r\ge r_1$, where $r_1$ is almost surely finite.
We reconstruct increments $\xi_i^*$ from $(Y_r^*)$ by inverting the Haar transform and
multiplying by $\Sigma^{1/2}$, and use fresh independent $N(0,\Sigma)$ increments on the
initial segment. The vectors $\Sigma^{-1/2}\xi_i^*$ are then iid standard Gaussian, and they serve as the
increments of $B$ (\cref{setting}).

\emph{Step 4 (Pathwise error).} For $r\ge r_1$ we have $Y_r^*=Y_r$, so by \cref{lin:joint} the partial sums
of $X_i$ and of $\xi_i^*$ have equal increments over every block in $I_r$. By \eqref{fine-tail} and the Borel--Cantelli lemma, all fine errors in $I_r$ are eventually
$O(\sqrt r)$. By \eqref{lin:haarerror}, the error within
a block, relative to its left endpoint, is therefore at most
$C v_r/\varpi_r^\rho+O(\sqrt r)=o(v_r)$ almost surely. Since $v_r$ is eventually nondecreasing
and tends to infinity, the maximum of these errors over all preceding intervals is also
$o(v_r)$, and so is the finite initial discrepancy.
\end{proof}

\subsubsection{Proof of the lower bound}
The converse in \cref{lin:series}(a) combines the quadratic variations of
\cref{lin:qv} over many dyadic intervals. A single interval detects an error of order
$f_r$ only with positive probability. To obtain an almost sure statement we sum weighted
quadratic variations over the intervals in which the scale $\underline h_r$ is small.

\begin{proof}[Proof of \cref{lin:series}(a), necessity]
\emph{Step 1 (Selection of intervals).} We use \cref{shp:ex} with its prescribed target
$\Sigma$ and suppose that \eqref{lin:full} diverges. Put
\[
 G_r=\max\{1,(\underline h_r/f_r)^{1/\rho}\},\qquad
 \mathcal J=\{r\ge1:G_r\le r^2\}.
\]
Truncating the summands of \eqref{lin:full} at one preserves divergence, and the indices
outside $\mathcal J$ contribute at most $\sum_r r^{-2}$, so
$\sum_{r\in\mathcal J}1/G_r=\infty$. We accumulate the deficits only over the intervals
with $r\in\mathcal J$.

\emph{Step 2 (Block lengths and weights).} Fix a positive integer $\varkappa$. For sufficiently
large $r\in\mathcal J$ we divide $(2^{r-1},2^r]$ into $J_r=\lfloor2^{r-1}/L_r\rfloor$
disjoint blocks of length $L_r=\lfloor(2^r r^{-2\tau}\varkappa G_r)^\zeta\rfloor$. With
$w_r=(\varkappa G_r)^{-1/2}$,
\begin{equation}\label{lin:balance}
 \sqrt{J_r}\,s_{L_r}\asymp w_r,\qquad
 \sqrt{J_r/L_r}\, \varkappa^\rho f_r G_r^\rho\asymp w_r .
\end{equation}
Indeed $\log_2 L_r\sim\zeta r$ on $\mathcal J$ and $\rho=\zeta-1/2$. The comparison
constants do not depend on $\varkappa$ once $r\ge r_0(\varkappa)$, since then
$\zeta r/2\le\log_2 L_r\le(1+\zeta)r/2$ and rounding costs at most a fixed factor.

\emph{Step 3 (Weighted quadratic variations).} We apply \cref{lin:qv} with $\Sigma_0=\Sigma$, so that $\sigma_*=\sigma$, to the
blocks of all intervals $r\in\mathcal J\cap[r_0(\varkappa),M]$, with the weight
$w_r/\sqrt{J_r}$ on each block of the interval $r$. By \eqref{qv-mean} and
\eqref{shp:deficit}, the mean of $V_{rj}^2-U_{rj}^2$ is $\Delta_{L_r}/(2\sigma^2L_r)\ge cs_{L_r}$.
For $M\ge r_0(\varkappa)$ put
\[
 T_M=\sum_r\frac{w_r}{\sqrt{J_r}}\sum_{j=1}^{J_r}(V_{rj}^2-U_{rj}^2),
 \qquad W_M=\sum_r w_r^2 ,
\]
where both sums run over $r\in\mathcal J\cap[r_0(\varkappa),M]$. By \eqref{lin:balance},
$\E T_M\ge c W_M$, and $W_M\to\infty$ by Step 1, while \eqref{qv-var} gives
$\Var T_M\le8 W_M$ under every coupling. Let $M_k$ be the first index with
$W_{M_k}\ge k^2$. Chebyshev's inequality and the Borel--Cantelli lemma give
$T_{M_k}\ge cW_{M_k}/2$ for all large $k$, almost surely.

\emph{Step 4 (Comparison with the error).} Since $J_r$ grows exponentially on
$\mathcal J$, the first bound in \eqref{qv-var} and the Borel--Cantelli lemma give
\[
 J_r^{-1}\sum_j(U_{rj}^2+V_{rj}^2)\le3
       \qquad\text{for all large }r\in\mathcal J,\ \text{almost surely}.
\]
By \eqref{qv-pathwise} and \eqref{lin:balance}, the contribution of the interval $r$ to
$T_M$ is therefore at most
\[
 Cw_r\sqrt{J_r/L_r}\,R_{2^r}
  \le C w_r^2\,R_{2^r}/(\varkappa^\rho\underline h_r).
\]
Summing up to $M_k$, dividing by $W_{M_k}$ and using that each finite initial segment has
vanishing weight, we obtain $\limsup_r R_{2^r}/\underline h_r\ge c' \varkappa^\rho$ almost
surely, with $c'$ independent of $\varkappa$. Intersecting these events over
$\varkappa\in\mathbb N$ and choosing $n_r$ that attains $\underline h_r$ gives
$\limsup_nR_n/h_n=\infty$, since $R_{n_r}\ge R_{2^r}$.
\end{proof}

\subsection{Non-Gaussian innovations}\label{lin:transfer}
The Gaussian constructions transfer to innovations with a finite moment through a
coupling of the innovations themselves. The innovations at positive times are handled
by the iid case of \cref{general}. The innovations in the past enter the partial sums
through sums over intervals ending at each lag $j$, weighted by $A_j$, and these sums
have to be controlled simultaneously for all lags. In the proof of \cref{lin:series}(c)
the lemma is applied with a moment index $p'\le p$ chosen according to $\chi$.

\begin{lemma}[Innovation coupling]\label{lin:transfer-lemma}
Let $p>2$, and let the centered iid innovations have covariance $I_m$ and a finite $p$th
moment. On an extension there are iid $N(0,I_m)$ vectors
$(\widetilde\varepsilon_i)_{i\in\mathbb Z}$ with the following property. For each fixed filter satisfying \cref{A:linear} with $\chi>\chi_\dagger(p)=(p-2)/[p(p+2)]$, the partial sums
$S_k$ and $\widetilde S_k$ driven by the two innovation sequences satisfy
\[
 \max_{k\le n}\|S_k-\widetilde S_k\|=o_{\as}(n^{1/p}).
\]
\end{lemma}

\begin{proof}
\emph{Step 1 (Coupling the innovations).} Write $\eta_i=\varepsilon_i-\widetilde\varepsilon_i$. On the
positive half-line, the iid case of \cref{general} gives a coupling with
\[
 F_k=\sum_{i=1}^k\eta_i,\qquad
 \max_{k\le n}\|F_k\|=o_{\as}(n^{1/p}).
\]
For the past, put $\vartheta=p/(p+2)$, so that
$\chi_\dagger(p)=(1-\vartheta)u_p=2\vartheta u_p/p$.
We partition the indices $s\ge0$ of $\varepsilon_{-s}$ into the singleton $\{0\}$ and,
for each $r\ge0$, blocks of length $2^{\lfloor\vartheta r\rfloor}$ that tile $[2^r,2^{r+1})$. On
each block $I$ we apply \cref{gz} with $q=p$, $b=1$ and covariance $I_m$. For $N=|I|$ the
first ratio in \cref{gz} is $O(N^{2/p-1})$. Hence
\[
 M_I=\max_{v\in I}\Big\|\sum_{s\in I,\,s\le v}\eta_{-s}\Big\|,
 \qquad \|M_I\|_2\le\|M_I\|_p\le C|I|^{1/p}.
\]
By \cref{cond-coupling}(a), all these couplings can be realized on one extension, which
keeps the innovations unchanged and makes the coupled blocks and the coupled positive
half-line mutually independent.

\emph{Step 2 (Sums ending at a fixed lag).} For $1\le t\le j$ put
\[
 \mathcal V_{j,t}=\max_{1\le l\le t}\Big\|\sum_{s=j-l}^{j-1}\eta_{-s}\Big\|,
 \qquad \mathcal B_{j,t}=\{I:I\cap[j-t,j)\ne\varnothing\}.
\]
We read the intersections $I\cap[j-t,j)$ from right to left. Their error sums are
independent and centered, and every partial sum within one intersection has norm at most
$2M_I$. Doob's $L^2$ inequality at the endpoints of the intersections, together with
$\max_I M_I^2\le\sum_I M_I^2$ within the intersections, gives
\[
 \|\mathcal V_{j,t}\|_2^2\le C\sum_{I\in\mathcal B_{j,t}}|I|^{2/p}
 \le C\big(j^{2\vartheta/p}+t j^{-2\vartheta u_p}\big).
\]
Indeed, for $t<j/2$ at most $C(1+t/j^\vartheta)$ blocks meet the interval, each of length
comparable to $j^\vartheta$, and for $t\ge j/2$ the sum is at most
$1+C\sum_{0\le r\le\log_2 j}2^{r(1-2\vartheta u_p)}\le Cj^{1-2\vartheta u_p}$. Applying Doob's inequality
separately to the two iid sequences also gives $\|\mathcal V_{j,t}\|_2\le C\sqrt t$.
Hence
\[
 \|\mathcal V_{j,t}\|_2
 \le C\big(\sqrt t\,j^{-\vartheta u_p}+\min\{\sqrt t,j^{\vartheta/p}\}\big)
 \le C t^{1/p}j^{\chi_\dagger(p)} ,
\]
since $t^{u_p} j^{-\vartheta u_p}\le j^{(1-\vartheta)u_p}$ for $t\le j$ and
$\min\{x,y\}\le x^{2/p}y^{1-2/p}$. Grouping the lengths $l$ into dyadic intervals and
using the last bound at each upper endpoint, capped at $j$, we obtain
\[
 Z_j=\max_{1\le l\le j} l^{-1/p}\Big\|\sum_{s=j-l}^{j-1}\eta_{-s}\Big\|,
 \qquad \E Z_j\le Cj^{\chi_\dagger(p)}\log(2j).
\]
By the coefficient bound \eqref{lin:ass} and $\chi>\chi_\dagger(p)$,
\[
 \sum_{j\ge1}\|A_j\|\E Z_j\le C\sum_{r\ge0}(1+r)2^{-r(\chi-\chi_\dagger(p))}<\infty .
\]

\emph{Step 3 (Partial sums).} Absolute summability of the coefficients and finite
first moments allow us to group the terms by lag, which gives
\[
 S_k-\widetilde S_k
 =\sum_{j=0}^{k-1}A_j F_{k-j}
  +\sum_{j\ge1}A_j\sum_{s=(j-k)_+}^{j-1}\eta_{-s}.
\]
The maximum over $k\le n$ of the norm of the first term is $o_{\as}(n^{1/p})$ by Step 1.
For the second term, the corresponding maximum divided by $n^{1/p}$ is at most
\[
 \sum_{j\ge1}\|A_j\| Z_j
       \big((j\wedge n)/n\big)^{1/p},
\]
which tends to zero almost surely by dominated convergence, since the series
$\sum_{j\ge1}\|A_j\| Z_j$ converges almost surely by Step 2.
\end{proof}

\begin{proof}[Proof of \cref{lin:series}(c)]
\emph{Sufficiency.} Assume \eqref{lin:moment} and the relevant Gaussian test. Write
$\gamma_0=\rho$ in the nonsingular case and $\gamma_0=\alpha$ in the case of arbitrary
rank, so that $\gamma_0$ is the exponent of the scale $f_r$ or $t_r$. We first choose a
moment index
\begin{equation}\label{pprime}
 2<p'\le p\qquad\text{with}\qquad\chi>\chi_\dagger(p')\quad\text{and}\quad n^{1/p'}=O(h_n).
\end{equation}
If $\gamma_0\le1/p$, then $\chi\ge\chi_*(p)$ in the first case and $\chi\ge u_p$ in the second.
Since $\chi_\dagger(p)<\chi_*(p)<u_p$, the choice $p'=p$ satisfies \eqref{pprime} by
\eqref{lin:moment}. If $\gamma_0>1/p$, put $p_0=1/\gamma_0\in(2,p)$. Then $\chi=\chi_*(p_0)$ or
$\chi=u_{p_0}$, respectively, and since $\chi_\dagger(p_0)<\chi_*(p_0)$, continuity gives
$p'\in(p_0,p)$ with $\chi_\dagger(p')<\chi$. The corresponding series test gives $\underline h_r/f_r\to\infty$ or
$\underline h_r/t_r\to\infty$, and since $1/p'<\gamma_0$ we obtain $2^{r/p'}=o(\underline h_r)$.

We apply \cref{lin:transfer-lemma} with the moment index $p'$. On a further extension we
apply the Gaussian construction of part~(a) or~(b) to $\widetilde S_k$, conditionally on
its innovations. The long-run covariance is $\Sigma$ in both cases, so the triangle
inequality proves sufficiency.

\emph{Necessity.} The Gaussian examples of parts~(a) and~(b) show that the corresponding
series test is necessary. If
\eqref{lin:moment} fails, let $Y$ be as in \cref{lin:sparse}. Take white noise whose
first coordinate consists of independent copies of $Y$ and whose remaining $d-1$
coordinates are independent standard normal variables, and use the identity filter
$A_0=I_d$, $A_j=0$ for $j\ge1$. This process belongs to both classes and has $\Sigma=I_d$.
Since $R_n$ dominates the error in the first coordinate, \cref{lin:sparse} gives
$\limsup_nR_n/h_n=\infty$ almost surely under every coupling.
\end{proof}

\section{Proofs for flows and the Lorentz gas}\label{sec:flows-proof}
The notation of \cref{sec:flows} is in force, and constants may depend on the law of the
excursions.

\subsection{Proof of Theorem~\ref{transfer}}\label{sec:transfer-proof}
Since $\|Z_0\|\le\varrho_0^\star+\mu$ and $\E\mathcal C_0(\varrho_0)=0$, under the base start
$(Z_i)$ is a centered stationary shift in $\R^{d+1}$ with $\E\|Z_0\|^p<\infty$ that satisfies
\eqref{weighted}. Write $Y_k=\sum_{i=1}^k\mathcal C_i(\varrho_i)$, so that
$\sum_{i=1}^kZ_i=(Y_k,\mathcal T_k-k\mu)$.

\emph{Step 1 (Coupling the two laws).} We construct $\varepsilon\sim\Pp$ and
$\tilde\varepsilon\sim\widetilde\Pp$ on one probability space such that, with $\widetilde
Y_k$ and $\widetilde{\mathcal T}_k$ computed from $\tilde\varepsilon$,
\begin{equation}\label{tilt-bound}
 E_0(n)=\max_{k\le n}\bigl(\|\widetilde Y_k-Y_k\|+|\widetilde{\mathcal T}_k-\mathcal T_k|\bigr)
 =o(n^{1/p})\qquad\text{almost surely}.
\end{equation}
Group the innovations into the shells $\varepsilon_1$ and $(\varepsilon_{1-r},\varepsilon_{1+r})$,
$r\ge1$, and let $\mathcal O_r$ be generated by the shells beyond $r$. The density of
$\widetilde\Pp$ on $\mathcal O_r$ is $\E(\varrho_1/\mu\mid\mathcal O_r)$, which tends to one
in $L^1(\Pp)$ by reverse martingale convergence and the triviality of the tail
$\sigma$-field. Hence the total variation distance between the laws of the shells beyond
$r$ under $\Pp$ and $\widetilde\Pp$ tends to zero. \Cref{lin:tail} gives a coupling and an
almost surely finite $r_1$ such that $\varepsilon_i=\tilde\varepsilon_i$ whenever $|i-1|>r_1$.

For dyadic $b\ge8$ and $b<i\le2b$, let $Z_i^{(b)}$ be the conditional mean of $Z_i$ under
$\Pp$ given the innovations within distance $b/4-1$ of $i$, and let $\widetilde Z_i^{(b)}$
be the same function evaluated at $\tilde\varepsilon$. These innovations have indices $i'$
with $|i'-1|>b/2$, so $Z_i^{(b)}=\widetilde Z_i^{(b)}$ whenever $b>2r_1$. Let $V_b$ and
$\widetilde V_b$ be the largest norms of $\sum_{i=b+1}^k(Z_i-Z_i^{(b)})$ and
$\sum_{i=b+1}^k(\widetilde Z_i-\widetilde Z_i^{(b)})$ over $b<k\le2b$. Since $Z_i^{(b)}$ is the
conditional mean $P_{i,b/4}$ of \cref{layers-sec} for the process $(Z_i)$, and
$\E\widetilde V_b=\E[(\varrho_1/\mu)V_b]$ with $\|\varrho_1/\mu\|_p\le\|\varrho_0^\star\|_p/\mu$,
\eqref{mem} and H\"older's inequality give
\[
 \E V_b+\E\widetilde V_b\le\bigl(1+\|\varrho_1/\mu\|_p\bigr)\|V_b\|_p
 \le C\sqrt b\,\Theta_{b/4,p}(Z).
\]

Summing over dyadic $b$ and interchanging the sums gives
\[
 \E\sum_{b\in\mathcal D,\,b\ge8}b^{-1/p}(V_b+\widetilde V_b)
 \le C\sum_{b\in\mathcal D,\,b\ge8}b^{u_p}\Theta_{b/4,p}(Z)
 \le C\sum_{j\in\mathbb Z}|j|^{u_p}\delta_{j,p}(Z)<\infty .
\]
Let $b_1$ be the least dyadic number with $b_1\ge8$ and $b_1>2r_1$. For $k>b_1$, the
differences of the window means vanish on every block $(b,2b]$ with $b\ge b_1$, and
therefore
\[
 \Bigl\|\sum_{i=1}^k(\widetilde Z_i-Z_i)\Bigr\|\le
 \Bigl\|\sum_{i=1}^{b_1}(\widetilde Z_i-Z_i)\Bigr\|+\sum_{b_1\le b<k}(V_b+\widetilde V_b).
\]
Kronecker's lemma and the summability above prove \eqref{tilt-bound}.

\emph{Step 2 (Matching the clocks).} Let $B$ be a standard $(d+1)$-dimensional Brownian
motion and $L(t)=(\Sigma_Z/\mu)^{1/2}B(t)=(L_1(t),L_2(t))$ with $L_1(t)\in\R^d$. Put
$\sigma_0=0$ and
\begin{equation}\label{passage}
 \sigma_k=\inf\{t\ge0:t-L_2(t)=k\mu\},\qquad H_k=L(\sigma_k)-L(\sigma_{k-1})\qquad(k\ge1).
\end{equation}
Since $t-L_2(t)$ is a Brownian motion with drift one, possibly with zero diffusion
coefficient, in which case $\sigma_k=k\mu$, the $\sigma_k$ are finite stopping times, and the
$H_k$ are iid by the strong Markov property. For $t\ge2\mu$,
$\Pp\{\sigma_1>t\}\le\Pp\{L_2(t)>t-\mu\}\le e^{-ct}$, so $\sigma_1$ and
$\sup_{t\le\sigma_1}\|L(t)\|$ have moments of all orders. Optional stopping gives
$\E L(\sigma_1)=0$, hence $\E\sigma_1=\mu$, and
$\E L(\sigma_1)L(\sigma_1)^\top=(\Sigma_Z/\mu)\E\sigma_1=\Sigma_Z$. Since
$L_2(\sigma_k)=\sigma_k-k\mu$,
\[
 \sum_{i=1}^kH_i=\bigl(L_1(\sigma_k),\,\sigma_k-k\mu\bigr).
\]

Apply \cref{general} in dimension $d+1$ to $(Z_i)$ under $\Pp$, and to the iid sequence
$(H_k)$, which is a stationary shift with $\delta_{j,p}=0$ for $j\ne0$ and covariance
$\Sigma_Z$. This gives two couplings in which, uniformly over $k\le n$, the partial sums
$\sum_{i=1}^kZ_i$ and $\sum_{i=1}^kH_i$ stay within $o(n^{1/p})$ of Gaussian walks $\mathcal G$ and
$\mathcal G'$ with covariance $\Sigma_Z$ per step, and $\mathcal G$ and $\mathcal G'$ have the same law.

By \cref{cond-coupling}(a), applied to $\mathcal G$ and to the conditional law of $B$ given
$\mathcal G'$ in the second coupling, we attach $B$ to the first coupling so that $(\mathcal G,B)$
has the law of $(\mathcal G',B)$. The bound for $\sum_{i=1}^kH_i-\mathcal G'_k$ concerns only
$(\mathcal G',B)$, so it holds for $\sum_{i=1}^kH_i-\mathcal G_k$ on this extension. Hence
\begin{equation}\label{clock-bound}
 E_1(n)=\max_{k\le n}\bigl(\|Y_k-L_1(\sigma_k)\|+|\mathcal T_k-\sigma_k|\bigr)=o(n^{1/p})
 \qquad\text{almost surely}.
\end{equation}
For the stationary start we first attach $\varepsilon$ to $(\tilde\varepsilon,\vartheta)$
through the conditional law from Step~1, and then the walk $\mathcal G$ of the first coupling and
$B$, so that \eqref{tilt-bound} and \eqref{clock-bound} hold together.

\emph{Step 3 (Interpolation).} Three facts hold almost surely. First,
$\max_{i\le n}\varrho_i^\star=o(n^{1/p})$, since $\sum_i\Pp\{\varrho_i^\star>\eta
i^{1/p}\}<\infty$ for every $\eta>0$. Second, $\mathcal T_k/k\to\mu$ by the ergodic theorem
and $\sigma_k/k\to\mu$ by the strong law of large numbers. The statements about the
excursions also hold under the stationary start, whose law is absolutely continuous with
respect to the base law. Third, by~\cite[Theorem~1.2.1]{CsorgoRevesz1981}, for every
$c>0$,
\[
 \sup\bigl\{\|L(t)-L(s)\|:0\le s,t\le cn,\ |t-s|\le n^{1/p}\bigr\}
 =O\bigl(n^{1/(2p)}\sqrt{\log n}\bigr)=o(n^{1/p}).
\]

Under the base start let $t\le n$ and $k=\mathcal K(t)$, so that
$\mathcal T_k\le t<\mathcal T_{k+1}$ and $\mathcal A(t)=Y_k+\mathcal C_{k+1}(t-\mathcal T_k)$.
Hence $\|\mathcal A(t)-Y_k\|\le\varrho_{k+1}^\star$ and
$|t-\sigma_k|\le\varrho_{k+1}+|\mathcal T_k-\sigma_k|$. By the second fact, $k\le2n/\mu$ and
$\sigma_k\le3n$ for all large $n$, uniformly in $t\le n$, so the first fact and
\eqref{clock-bound} give $|t-\sigma_k|=o(n^{1/p})$ uniformly. Since
$L_2(\sigma_k)=\sigma_k-k\mu$,
\[
 \begin{aligned}
 \|\mathcal A(t)-L_1(t)\|&\le\varrho_{k+1}^\star+\|Y_k-L_1(\sigma_k)\|+\|L_1(\sigma_k)-L_1(t)\|,\\
 |t-\mu k-L_2(t)|&\le|t-\sigma_k|+|L_2(\sigma_k)-L_2(t)|,
 \end{aligned}
\]
and all terms are $o(n^{1/p})$ uniformly in $t\le n$ by the three facts and
\eqref{clock-bound}. This proves \eqref{transfer-bound} under the base start.

Under the stationary start let $k=\mathcal K(t)$, so that $\widetilde{\mathcal T}_k\le
t+\vartheta<\widetilde{\mathcal T}_{k+1}$ and, also for $k=0$,
\[
 \mathcal A(t)=\widetilde Y_k-\widetilde{\mathcal C}_1(\vartheta)
 +\widetilde{\mathcal C}_{k+1}(t+\vartheta-\widetilde{\mathcal T}_k).
\]
Thus
$\|\mathcal A(t)-\widetilde Y_k\|\le\tilde\varrho_1^\star+\tilde\varrho_{k+1}^\star$ and
$|t-\widetilde{\mathcal T}_k|\le\tilde\varrho_1+\tilde\varrho_{k+1}$. After replacing
$\widetilde Y_k$ and $\widetilde{\mathcal T}_k$ by $Y_k$ and $\mathcal T_k$ at the cost
$E_0(k)$ from \eqref{tilt-bound}, the same estimates apply. They use only
$0\le\vartheta<\tilde\varrho_1$, so they also hold for integer phases. Finally, the first $d$ coordinates of
$(\Sigma_Z/\mu)^{1/2}B$ form a Brownian motion with covariance $\Sigma_{\mathcal C}/\mu$ per
unit time, which equals $(\Sigma_{\mathcal C}/\mu)^{1/2}B'$ for a standard Brownian motion
$B'$ on a further extension. \qed

\subsection{Proof of Corollary~\ref{flows-cor} and Remark~\ref{rem:flows}(a)}\label{sec:flows-cor-proof}
The letters $a_i$ serve as innovations. Let $x=(a_i)_{i\in\mathbb Z}$, and write $h_i=h(a_i)$
and $z_{i,l}=\pi(\sigma^ix,l)$ for $0\le l<h_i$, the points of column $i$. Since $\pi_*P_\Delta=\nu$, the definition of
$P_\Delta$ gives, for bounded measurable $\varphi$ on $M$,
\begin{equation}\label{tower-mean}
 \E\sum_{l<h_0}\varphi(z_{0,l})=\E h_0\int\varphi\,d\nu .
\end{equation}
In case (a), excursion $i$ is column $i$, with $\varrho_i=h_i$ and
$\mathcal C_i(u)=\sum_{l<u}g(z_{i,l})$ at integers $u$. In case (b),
$\varrho_i=\sum_{l<h_i}r(z_{i,l})$, and $\mathcal C_i(u)$ is the integral of $J$ over the
first $u$ units of time along the flow line that starts at $(z_{i,0},0)$. Since
$T\circ\pi=\pi\circ f$, this flow line passes through the points of column $i$ and then
reaches $(z_{i+1,0},0)$, so the concatenated path follows the orbit of $z_{1,0}$.

Under the stationary start the point $(\sigma x,\vartheta)$ has law $P_\Delta$ in case (a),
so the process $(\mathcal A(n))_{n\ge0}$ has the law of $(S_n)_{n\ge0}$ under $\nu$. In case
(b), \eqref{tower-mean} shows that the stationary start produces a point of $M^r$ with law
$\nu^r$, and $\mathcal A$ is the integral in \cref{flows-cor}(b). In both cases
$\varrho_i^\star\le Ch_i$, so $\E(\varrho_0^\star)^p<\infty$. For
$g_J(y)=\int_0^{r(y)}J(y,u)\,du$, \eqref{tower-mean} gives $\E\mathcal C_0(\varrho_0)=\E
h_0\int g\,d\nu=0$ in case (a) and $\E\mathcal C_0(\varrho_0)=\E h_0\int g_J\,d\nu=0$ in case
(b), since $\int g_J\,d\nu$ is a positive multiple of $\int J\,d\nu^r$.

Replace $a_0$ by an independent copy and mark the results with a star. For $i\ne0$ the
height $h_i$ is unchanged, and $\sigma^ix$ and $\sigma^ix^*$ agree at all positions $m$
with $|m|<|i|$. Hence corresponding points of column $i$ are within distance
$C\xi^{|i|}$ in $M$. If $g$, $r$ and $g_J$ are $\eta$-H\"older, then
$\|Z_i-Z_i^*\|\le Ch_i\xi^{\eta|i|}$, so $\delta_{i,p}(Z)\le C\|h_0\|_p\xi^{\eta|i|}$ and
$(Z_i)$ satisfies \eqref{weighted}. \Cref{transfer} under the stationary start gives the
approximations with $\Sigma_*=\Sigma_{\mathcal C}/\mu$. Since the error is $o(\sqrt n)$,
$\mathcal A(t)/\sqrt t$ converges in law to a centered Gaussian vector with covariance
$\Sigma_{\mathcal C}/\mu$, which identifies $\Sigma_*$. \Cref{cond-coupling}(a) transfers
the coupling to an extension of $(M,\nu)$ or of $(M^r,\nu^r)$, as in the proof of
\cref{dynamics}. Under exponential moments every $p>2$ is allowed, and $p>1/\epsilon$ gives
the rate $o(n^\epsilon)$.

For \cref{rem:flows}(a), let the letters be pairs $a_i=(h_i,e_i)$, with $h$ the first
component, independent coordinates, $\Pp\{h_i=k\}=c_pk^{-p-1}(\log(k+1))^{-2}$ and $e_i=\pm1$
with probability $1/2$ each. Take $M=\Delta$, $T=f$, $\pi$ the identity, and let $g(x,l)$
be the second component of $x_0$. Then $g$ is bounded,
Lipschitz and centered, and $\E h_0^p<\infty$. Fix $\gamma<\beta<1/p$. Under the stationary
start the letters $a_j$ with $j\ge2$ are still iid with the original law. Since $\beta
p<1$, the second Borel--Cantelli lemma gives $h_j\ge j^\beta$ for infinitely many $j$.

Column $j$ starts at an integer time $k_j\le2j\E h_0$ for all large $j$, and along it $S$
changes by $e_j$ at each step. Thus $|S_{k_j+m_j}-S_{k_j}|=m_j$ for $m_j=\lfloor
j^\beta/2\rfloor$ whenever $h_j\ge j^\beta$. For a Brownian motion $B$ and a constant $c_g$,
Gaussian tails, a union bound over integer windows and the Borel--Cantelli lemma give
$\max_{k\le4j\E h_0}|c_gB(k+m_j)-c_gB(k)|\le C\sqrt{m_j\log j}$ for all large $j$, almost
surely, with $C$ depending on $c_g$. If the errors at the times $k_j$ and $k_j+m_j$ were both
at most $m_j/3$, then $m_j\le2m_j/3+C\sqrt{m_j\log j}$, which fails for large $j$. Hence
$R_n\ge m_j/3\ge cn^\beta$ for $n=\lceil3j\E h_0\rceil$ and infinitely many $j$, and the
error is not $O(n^\gamma)$. The argument uses only the law of
the Brownian motion, so it applies to every coupling and also under the base start.

\subsection{Proof of Theorem~\ref{lorentz}}\label{sec:lorentz-proof}
\emph{Step 1 (Coding the collision map).} Let $M$ be the collision space of unit velocity
vectors leaving the boundaries of the scatterers, modulo $\mathbb Z^2$, with coordinates
given by arclength $r$ and the angle $\phi$ with the outward normal, and let $T$ be the
collision map. It preserves $d\nu=(2|\partial Q|)^{-1}\cos\phi\,dr\,d\phi$, where
$|\partial Q|$ is the total length of the boundaries modulo $\mathbb Z^2$, and $\mu_{\rm L}$
is the suspension of $\nu$ under the free flight time~\cite[Chapter~2]{ChernovMarkarian2006}.

We measure the distance between collision vectors $(x_0,v)$ and $(x_0',v')$, lifted to the
plane, by $\|x_0-x_0'\|+\|v-v'\|$, which is at most a constant multiple of their distance in
the coordinates $(r,\phi)$. By~\cite[Section~8]{Young1998}, $T$ is modelled by a Young tower
with exponential return tails over a set with hyperbolic product structure. Its return
structure, its separation time and the Gibbs--Markov property of its quotient along stable
curves are the properties (P1)--(P5) in~\cite[Sections~1.1 and~1.2]{Young1998}.

Unstable vectors are expanded and stable vectors are contracted uniformly in the Euclidean
norm~\cite[Chapter~4]{ChernovMarkarian2006}, unstable and stable curves meet at angles
bounded away from zero, and the unstable curve between two points of one partition element
remains a smooth unstable curve until their return~\cite[Section~8]{Young1998}. Joining $y$
and $z$ through the point where the unstable curve of $y$ meets the stable curve of $z$,
these facts give the assumptions (2.1) and (2.2)
of~\cite{CunyDedeckerKorepanovMerlevede2024} for the distance above. Hence,
by~\cite[Theorem~2.4]{CunyDedeckerKorepanovMerlevede2024}, $T$ is modelled by a two-sided
tower with $\E e^{c_0h_0}<\infty$ for some $c_0>0$. In the notation of
\cref{sec:flows-cor-proof}, if $a_0$ is replaced and $i\ne0$, then corresponding points of
column $i$ are within distance $\rho_i=C\xi^{|i|}$.

\emph{Step 2 (Excursions).} For a collision vector $y$ let $\psi(y)\in\R^2$ be the
displacement of the particle until the next collision, so that $|\psi(y)|$ is the free
flight time. The finite horizon and the disjointness of the scatterers give
$0<\psi_-\le|\psi|\le\psi_+<\infty$. Excursion $i$ is column $i$, with
$\varrho_i=\sum_{l<h_i}|\psi(z_{i,l})|$ and $\mathcal C_i(u)$ the lifted displacement after
time $u$ of the particle that starts at $z_{i,0}$. Then
$\mathcal C_i(\varrho_i)=\sum_{l<h_i}\psi(z_{i,l})$ and $\varrho_i^\star\le2\psi_+h_i$, so
all moments of $\varrho_0^\star$ are finite. The velocity $V$ is uniformly distributed on
the unit circle under $\mu_{\rm L}$, so the suspension structure gives
$\int\psi\,d\nu=(\int|\psi|\,d\nu)\int V\,d\mu_{\rm L}=0$, and \eqref{tower-mean} gives
$\E\mathcal C_0(\varrho_0)=0$. As in \cref{sec:flows-cor-proof}, the stationary start
produces $\mu_{\rm L}$, and then $\mathcal A(t)=q(t)-q(0)$.

\emph{Step 3 (Near-tangential collisions).} For a collision vector $y$ let $\kappa(y)\in(0,1]$
be the cosine of the angle between the velocity and the normal at the next collision, so
that $\kappa=\cos\phi\circ T$. The set of angles with $\cos\phi<u$ has length at most $\pi u$, and
the density of $\nu$ is at most $u/(2|\partial Q|)$ there. Invariance of $\nu$ therefore
gives
\begin{equation}\label{tangency}
 \nu\{\kappa<u\}=\nu\{\cos\phi<u\}\le Cu^2\qquad(0<u\le1).
\end{equation}

We claim that there are $K$ and $\rho_*>0$ such that
\begin{equation}\label{flight-diff}
 \bigl||\psi(y)|-|\psi(y')|\bigr|\le\sqrt\rho,\qquad
 \|\psi(y)-\psi(y')\|\le(1+\psi_+)\sqrt\rho,
\end{equation}
whenever lifts of $y$ and $y'$ are within distance $\rho\le\rho_*$ and
$\kappa(y),\kappa(y')\ge K\sqrt\rho$. Let $y=(x_0,v)$ and $y'=(x_0',v')$ with positions and unit
velocities, let $t_1=|\psi(y)|$, and let $O$ be the lifted scatterer that the ray
$x_0+tv$ hits at time $t_1$. For $t\le\psi_++1$ the two rays are within $C_1\rho$, where
$C_1=\psi_++2$. The signed distance to $O$, negative inside, has second derivatives bounded
by $2C_2$ in a fixed neighborhood of $\partial O$, and its derivative along $v$ at
$x_0+t_1v$ equals $-\kappa(y)$.

Hence at time $t_1+\sqrt\rho$ the first ray lies at depth at least
$\kappa(y)\sqrt\rho-C_2\rho\ge(K-C_2)\rho$ inside $O$. If $K>C_1+C_2$, the second ray is
inside $O$ at that time as well, so it has hit a scatterer before, and
$|\psi(y')|\le|\psi(y)|+\sqrt\rho$. Exchanging the two rays gives the converse
inequality. Finally,
$\|\psi(y)-\psi(y')\|\le\bigl||\psi(y)|-|\psi(y')|\bigr|+\psi_+\|v-v'\|$, which gives
\eqref{flight-diff} for $\rho\le1$.

\emph{Step 4 (Dependence).} Fix $j\ne0$, replace $a_0$ by an independent copy, and let
$G_j$ be the event that $\kappa\ge K\sqrt{\rho_j}$ at all points of column $j$ in both
sequences. Both sequences have the iid law and their columns are stationary, so
\eqref{tower-mean} and \eqref{tangency} give
$\Pp(G_j^c)\le2\E h_0\,\nu\{\kappa<K\sqrt{\rho_j}\}\le C\rho_j$. If $\rho_j\le\rho_*$, then
\eqref{flight-diff} gives $\|Z_j-Z_j^*\|\le Ch_j\sqrt{\rho_j}$ on $G_j$, while
$\|Z_j-Z_j^*\|\le4\psi_+h_j$ always. By H\"older's inequality, for every $q\ge2$,
\[
 \delta_{j,q}(Z)\le C\|h_0\|_q\sqrt{\rho_j}+C\|h_0\|_{2q}\,\Pp(G_j^c)^{1/(2q)}
 \le C_q\xi^{|j|/(2q)} .
\]
Hence $(Z_i)$ satisfies \eqref{weighted} for every $p>2$.

\emph{Step 5 (Conclusion).} Let $p>\max\{2,1/\epsilon\}$. \Cref{transfer} under the
stationary start gives $\sup_{0\le s\le t}\|q(s)-q(0)-(\Sigma_{\mathcal
C}/\mu)^{1/2}B(s)\|=o(t^{1/p})$ almost surely. Consequently $(q(t)-q(0))/\sqrt t$ converges
in law to a centered Gaussian vector with covariance $\Sigma_{\mathcal C}/\mu$, so
$\Sigma_{\mathcal C}/\mu=D$. \Cref{cond-coupling}(a) transfers the coupling to an extension
of the phase space. \qed

\section{Discussion}\label{discussion}
\Cref{general,optimal} identify $u_p=1/2-1/p$ as the critical exponent for stationary
shifts, and \cref{lin:cor} shows that linear structure lowers it only when the long-run
covariance is nonsingular. Several questions remain open. First, write
$\Theta_{k,p}=O(k^{-u_p}(\log k)^{-\tau})$ at the critical exponent. Then \cref{general} covers $\tau>1$ for every rank. For arbitrary rank,
$\tau=0$ fails by \cref{optimal}(b), linear processes need only $\tau>0$, and the range
$0<\tau\le1$ is open for general shifts. For nonsingular covariances the whole range
$0\le\tau\le1$ is open, since the obstruction in \cref{optimal}(a) needs the strict
inequality $\chi<u_p$ in \eqref{obs-parameters}.

Second, \cref{dynamics,flows-cor,lorentz} concern systems coded by towers whose return
times have finite moments, and \cref{lorentz} requires a finite horizon. In the
infinite-horizon Lorentz gas the displacement is superdiffusive, and a Brownian
approximation needs a different normalization. Logarithmic rates for vector-valued
observables, uniformity over the geometry of the scatterers and rates in Wasserstein
distance for the path laws of flows also remain open.

For rates below the critical exponent, \cref{rates-exact} settles the case of possibly
singular covariances. For nonsingular covariances the exact exponent over the linear
classes $\mathcal L^p_{\succ0}$ with tail exponent $\chi$ is
$\max\{1/p,(1/2-\chi)/(1+2\chi)\}$ by \cref{lin:series}(c), and for general shifts that
satisfy \eqref{weighted-sub} it lies between $1/[2(1+pu)]$ and $1/2-u$ by
\cref{rem:rates-positive}.

The constants depend on the dimension through \cref{gz-thm} and through the constant in
\cref{join}, which determines $K$. Tracking this dependence would allow the dimension to grow with
$n$, as in Gaussian approximations for high-dimensional time series~\cite{ZhangWu2017,MiesSteland2023}. For nonstationary sequences the Brownian motion has to
be replaced by a Gaussian process with independent but not identically distributed
increments, as in~\cite{KarmakarWu2020,BonnerjeeKarmakarWu2024}. The
construction of \cref{transport,proof-general} uses neither couplings conditional on
boundary innovations nor a time change, and \cref{join} does not require identically distributed blocks. These two properties
suggest that the construction may extend to nonstationary sequences and to random fields.

\begin{appendix}
\section{Auxiliary results}\label{app:aux}

\subsection{Grouped Gaussian coupling}\label{app:gz}
The initial coupling in \cref{initial} and the transfer in \cref{lin:transfer} rest on the
following result of G\"otze and Zaitsev~\cite{GoetzeZaitsev2009}, stated in the form needed here. For
independent random vectors $Y_1,\ldots,Y_n$ and $\gamma\ge2$ put
$L_\gamma=\sum_{j=1}^n\E\|Y_j\|^\gamma$, and let $\log^*s=\max\{1,\log s\}$.

\begin{theorem}[{G\"otze and Zaitsev~\cite[Theorem~4]{GoetzeZaitsev2009}}]\label{gz-thm}
Let $Y_1,\ldots,Y_n$ be independent centered random vectors in $\R^d$, let $\gamma\ge2$ and
$L_\gamma<\infty$. Suppose that there are integers $0=m_0<m_1<\dots<m_s=n$ such that the
group sums $Y^{(k)}=\sum_{m_{k-1}<j\le m_k}Y_j$ satisfy
\begin{equation}\label{gz-cov}
 w^2I\preceq\Cov(Y^{(k)})\preceq C_1w^2I,\qquad w=C_2L_\gamma^{1/\gamma}/\log^*s,
 \qquad k=1,\ldots,s,
\end{equation}
and that the group moments $L_{k,\gamma}=\sum_{m_{k-1}<j\le m_k}\E\|Y_j\|^\gamma$ satisfy, for
some $0<\epsilon<1$,
\begin{equation}\label{gz-moment}
 C_3\,d^{\gamma/2}s^\epsilon(\log^*s)^{\gamma+3}\max_{1\le k\le s}L_{k,\gamma}\le L_\gamma .
\end{equation}
Then there are independent random vectors $Y_j'$ with the laws of $Y_j$ and independent
centered Gaussian vectors $G_j$ with $\Cov(G_j)=\Cov(Y_j)$, $j=1,\ldots,n$, on a common
probability space, such that
\[
 \E\max_{1\le k\le n}\Bigl\|\sum_{j=1}^k(Y_j'-G_j)\Bigr\|^\gamma\le C_4L_\gamma ,
\]
where $C_4$ depends only on $d,\gamma,\epsilon,C_1,C_2,C_3$.
\end{theorem}

\Cref{gz-thm} is the case $\alpha=1$ of the bound (1.19) in~\cite{GoetzeZaitsev2009}, whose
conditions (1.11)--(1.15) are \eqref{gz-cov} and \eqref{gz-moment} with the same constants
$C_1,C_2,C_3$ and $\epsilon$. The maximum ranges over all prefixes $k\le n$, including those
that end inside a group, so no interpolation within groups is needed. We apply
\cref{gz-thm} to independent block sums whose $q$th moments are of the same size.

\begin{lemma}\label{gz}
Let $q>2$ and let $Y_1,\ldots,Y_N$ be independent centered random vectors in $\R^d$ with
$cbI\preceq\Cov(Y_j)\preceq CbI$ for some $b>0$. Put $m_j=\E\|Y_j\|^q$ and
$\mathcal M_q=\sum_{j=1}^N m_j<\infty$. Assume that, for some fixed $c_0>0$,
\[
 \frac{\mathcal M_q^{2/q}}{Nb}\le C N^{-c_0},\qquad
 m_j\le C \mathcal M_q/N\quad(1\le j\le N).
\]
Then there is a coupling with independent $G_j\sim N(0,\Cov(Y_j))$ such that
\begin{equation}\label{gz-bound}
 \E\max_{k\le N}\Big\|\sum_{j\le k}(Y_j-G_j)\Big\|^q\le C' \mathcal M_q ,
\end{equation}
where $C'$ depends only on $d,q,c,C,c_0$.
\end{lemma}

\begin{proof}
We apply \cref{gz-thm} with $\gamma=q$ and $L_q=\mathcal M_q$. By Jensen's inequality
$m_j\ge(\E\|Y_j\|^2)^{q/2}\ge c'b^{q/2}$, so $\mathcal M_q\ge c'Nb^{q/2}$, and
$\mathfrak t=\mathcal M_q^{2/q}/b$ lies between $c''N^{2/q}$ and $CN^{1-c_0}$. For large $N$
put $g=\lfloor\mathfrak t/(\log N)^2\rfloor$ and divide the indices into
$s=\lfloor N/g\rfloor$ consecutive groups of size $g$, absorbing the remainder into the
last group. Each group then has between $g$ and $2g$ members, and $N^{c_0}\le s\le N$ for
$N$ larger than a constant depending only on $d,q,c,C,c_0$, so that
$c_0\log N\le\log s\le\log N$.

The covariance of each group sum lies between fixed positive multiples of
$gbI\asymp\mathcal M_q^{2/q}(\log s)^{-2}I$, which gives \eqref{gz-cov} with constants
$C_1,C_2$ depending only on $d,q,c,C,c_0$. The moment sum of any group is at most
$2gC\mathcal M_q/N\le C\mathcal M_q/s$. With $\epsilon=1/2$,
\[
 d^{q/2}s^{\epsilon}(\log s)^{q+3}s^{-1}\longrightarrow0 ,
\]
so \eqref{gz-moment} holds with $C_3=1$ for all large $N$, and \cref{gz-thm} gives
\eqref{gz-bound}. For the finitely many remaining values of $N$, we take the Gaussian
vectors independent of the data, and the triangle inequality and
$\E\|G_j\|^q\le C(\tr\Cov(Y_j))^{q/2}\le Cm_j$ give \eqref{gz-bound} with a larger constant.
\end{proof}

\subsection{Conditional couplings}\label{app:gluing}
All couplings in this paper are constructed on extensions in the following way.

\begin{lemma}\label{cond-coupling}
\begin{enumerate}[label=\textup{(\alph*)}]
\item Let $\xi$ be a random element of a standard Borel space $\mathsf S$, defined on a
probability space $(\Omega_0,\mathcal F_0,\Pp_0)$, which may itself be an extension of
$(\Omega,\mathcal F,\Pp)$, and let $\kappa$ be a probability kernel from $\mathsf S$ to a
standard Borel space $\mathsf T$. On an extension of $(\Omega_0,\mathcal F_0,\Pp_0)$ there is
a random element $\eta$ of $\mathsf T$ whose conditional law given $\mathcal F_0$ is
$\kappa(\xi,\cdot)$. If
$\xi_1,\xi_2,\ldots$ are independent and $\eta_k$ is constructed in this way from $\xi_k$
with independent auxiliary randomization, then the pairs $(\xi_k,\eta_k)$ are
independent.
\item Let $\Xi$ be a standard Borel space, let $q\ge1$, and let $x\mapsto\mu_x$ and
$x\mapsto\nu_x$ be probability kernels from $\Xi$ to $\R^D$ with finite $q$th moments. Then
there is a probability kernel $x\mapsto\pi_x$ from $\Xi$ to $\R^D\times\R^D$ such that, for
every $x$, $\pi_x$ is a coupling of $\mu_x$ and $\nu_x$ with
$\int\|y-z\|^q\,d\pi_x(y,z)=\mathsf W_q(\mu_x,\nu_x)^q$.
\end{enumerate}
\end{lemma}

\begin{proof}
(a) Since $\mathsf T$ is standard Borel, there is a measurable map $\varphi$ with
$\varphi(s,U)\sim\kappa(s,\cdot)$ for $U$ uniform on $[0,1]$~\cite{Kallenberg2002}. Put
$\eta=\varphi(\xi,U)$ with $U$ uniform and independent of $\mathcal F_0$ on the extension
$\Omega_0\times[0,1]$. Independence of the pairs follows from the independence of the inputs
and of the auxiliary variables.

(b) For fixed $x$ the couplings of $\mu_x$ and $\nu_x$ form a weakly compact set, on which
the cost is lower semicontinuous, so optimal couplings exist. A measurable choice is given
by~\cite[Corollary~5.22]{Villani2009}.
\end{proof}

Combining (b) with (a), applied to the kernel obtained by disintegrating $\pi_x$ with
respect to its first coordinate, we can attach to a given random vector with conditional
law $\mu_x$ a random vector with law $\nu_x$ at the optimal cost.

\subsection{Dyadic decompositions}\label{app:dyadic}
\begin{lemma}\label{dyadic}
Let $(Y_k)_{k\ge0}$ be random vectors with $Y_0=0$ and stationary increments, that is, the
law of $(Y_{m+k}-Y_m)_{k\ge0}$ does not depend on $m\in\mathbb N$. Then for $r\ge0$, numbers
$u_0,\ldots,u_r\ge0$ and $s\ge1$,
\[
 \Pp\Bigl\{\max_{k\le2^r}\|Y_k\|>\sum_{j=0}^ru_j\Bigr\}
 \le\sum_{j=0}^r2^{r-j}\Pp\{\|Y_{2^j}\|>u_j\}
\]
and
\[
 \Bigl\|\max_{k\le2^r}\|Y_k\|\Bigr\|_s\le\sum_{j=0}^r2^{(r-j)/s}\|Y_{2^j}\|_s .
\]
\end{lemma}

\begin{proof}
By the binary expansion of $k$, every prefix $(0,k]$ of $(0,2^r]$ is a union of at most one
aligned dyadic interval of each length $2^j$, $j\le r$, and $(0,2^r]$ contains $2^{r-j}$
aligned intervals of length $2^j$. The first bound follows from a union bound over these
intervals and stationarity. For the second, the maximum of the norms of the increments over
the aligned intervals of length $2^j$ has $L^s$ norm at most $2^{(r-j)/s}\|Y_{2^j}\|_s$.
\end{proof}

\subsection{Eventual coupling}\label{app:tail}
The following form of the maximal coupling of Goldstein~\cite{Goldstein1979}, see also~\cite{Thorisson2000}, is
used for one path in \cref{lin:haar} and in the proof of \cref{transfer}. For a product
$\prod_{r\ge r_0}\mathsf S_r$ of standard Borel spaces and a probability measure $\mu$ on it,
write $\mu_{[R,\infty)}$ for the marginal of the coordinates $r\ge R$.

\begin{lemma}\label{lin:tail}
Let $\mu$ and $\nu$ be probability measures on $\prod_{r\ge r_0}\mathsf S_r$ such that the
total variation distance between $\mu_{[R,\infty)}$ and $\nu_{[R,\infty)}$ tends to zero as
$R\to\infty$. Then there are random
sequences $(Y_r)$ and $(Y_r^*)$ with laws $\mu$ and $\nu$ and an almost surely finite
random index $r_1$ such that $Y_r=Y_r^*$ for all $r\ge r_1$.
\end{lemma}

\begin{proof}
We match common parts of the tail marginals successively. First take the common part of
$\mu_{[r_0,\infty)}$ and $\nu_{[r_0,\infty)}$, couple it identically, and remove the matched
mass from both measures. At step $R>r_0$ we project the two residual subprobabilities onto
the coordinates $r\ge R$ and again match their common part identically. In each step the
matched tails are lifted to full sequences by drawing conditionally independent prefixes
from the residual laws given the common tail, and the lifted measures are dominated by the
residual measures, so they may be subtracted. Each matched pair agrees from its matching
index on, so earlier matches do not change the difference of the remaining tail marginals,
and after each subtraction the two residual tail marginals are mutually singular. Hence
the mass remaining after step $R$ on each side equals $\TV(\mu_{[R,\infty)},\nu_{[R,\infty)})$,
which tends to zero, and summing the matched measures gives the required coupling.
\end{proof}

\subsection{Single large values}\label{app:jump}
\begin{lemma}\label{jump}
Let $(X_i)$ be random vectors in $\R^d$ with partial sums $S_k$, let $\Sigma\succeq0$, let $B$
be a standard $d$-dimensional Brownian motion on the same space, and put
$R_n=\max_{k\le n}\|S_k-\Sigma^{1/2}B(k)\|$.
\begin{enumerate}[label=\textup{(\alph*)}]
\item If $\|X_i\|>3x$ and $\|\Sigma^{1/2}(B(i)-B(i-1))\|\le x$ for some $i\ge1$ and $x>0$,
then $R_i>x$.
\item For $x>0$ and $i\ge1$,
$\Pp\{\|\Sigma^{1/2}(B(i)-B(i-1))\|>x\}\le2d\exp\{-x^2/(2d\|\Sigma\|)\}$.
\end{enumerate}
\end{lemma}

\begin{proof}
(a) The errors $e_k=S_k-\Sigma^{1/2}B(k)$ satisfy
$\|e_i-e_{i-1}\|=\|X_i-\Sigma^{1/2}(B(i)-B(i-1))\|>2x$, so $\|e_i\|>x$ or $\|e_{i-1}\|>x$.
(b) Each coordinate of $\Sigma^{1/2}(B(i)-B(i-1))$ is centered normal with variance at most
$\|\Sigma\|$, and the norm exceeds $x$ only if some coordinate exceeds $x/\sqrt d$ in
absolute value, and a union bound over the $d$ coordinates proves~(b).
\end{proof}

The next lemma shows that the moment condition \eqref{lin:moment} in
\cref{lin:series}(c) is necessary already for white noise, and that the exponent $1/p$ in
\cref{general} cannot be improved.

\begin{lemma}[Sparse large values]\label{lin:sparse}
Let $p>2$ and let $(h_n)$ be positive numbers with $\liminf_nh_n/n^{1/p}=0$. There is a
symmetric random variable $Y$ with $\E Y^2=1$ and $\E|Y|^p<\infty$ such that, for iid
copies $Y_1,Y_2,\ldots$ of $Y$ and every coupling with a standard Brownian motion $B$,
\[
 \limsup_{n\to\infty}\frac1{h_n}\max_{k\le n}\Bigl|\sum_{i=1}^kY_i-B(k)\Bigr|=\infty
 \qquad\text{almost surely}.
\]
\end{lemma}

\begin{proof}
Choose strictly increasing integers $r_j$ with $r_1\ge2$ and integers
$2^{r_j}\le n_j<2^{r_j+1}$ such that
\[
 h_{n_j}\le 2^{-2j}2^{r_j/p},\qquad
 x_j=2^{-j}2^{r_j/p},\qquad x_j/\sqrt{r_j}\longrightarrow\infty ,
\]
and such that $x_j>1$ increases strictly. Let $Y_0$ be symmetric with
$\Pp(|Y_0|=x_j)=2^{-r_j}$ for each $j$ and $|Y_0|=1$ otherwise. Then
$\E|Y_0|^p\le1+\sum_j2^{-pj}<\infty$, and we put $Y=Y_0/\|Y_0\|_2$, where
$1\le\|Y_0\|_2\le C$.

Among the indices $2^{r_j-1}<i\le2^{r_j}$, the probability that $|Y_i|=x_j/\|Y_0\|_2$
for at least one $i$ is at least $1-(1-2^{-r_j})^{2^{r_j-1}}\ge1-e^{-1/2}$. These events
are independent over $j$, so they occur for infinitely many $j$ almost surely. By
\cref{jump}(b) with $x=4\sqrt{r_j}$, a union bound over $i\le2^{r_j}$ and the
Borel--Cantelli lemma, $\max_{i\le2^{r_j}}|B(i)-B(i-1)|\le4\sqrt{r_j}$ for all large $j$,
almost surely. Both
statements concern one marginal law each, so they hold under every coupling. Since
$x_j/\sqrt{r_j}\to\infty$, \cref{jump}(a) with $x=x_j/(4\|Y_0\|_2)$ shows that the maximal
error up to $n_j$ exceeds $x_j/(4\|Y_0\|_2)\ge c2^jh_{n_j}$ for infinitely many $j$.
\end{proof}
\end{appendix}
\bibliographystyle{spr-ims-number}
\bibliography{references}
\end{document}